\documentclass[11pt]{article}

\usepackage[letterpaper,margin=1in]{geometry}
\usepackage{lmodern}
\usepackage{amsmath,amssymb,amsthm,mathtools}
\usepackage{graphicx}
\usepackage{titling}
\usepackage{booktabs}
\usepackage{longtable}
\usepackage{array}
\usepackage[numbers,sort&compress]{natbib}
\usepackage{microtype}
\usepackage{xcolor}
\usepackage[font=small,labelfont=bf]{caption}
\usepackage{enumitem}
\usepackage{placeins}
\usepackage[colorlinks=true,linkcolor=blue!45!black,citecolor=blue!45!black,urlcolor=blue!45!black]{hyperref}
\hypersetup{bookmarksnumbered=true,bookmarksopen=true,bookmarksopenlevel=1,pdftitle={Linear and KAM stability of spatial three-body orbits, and their continuation to unequal masses},pdfauthor={Yixiong Chen, Yixian Chen, Kangkai Liang, Alan Yuille},pdfsubject={math.DS; astro-ph.EP; physics.class-ph},pdfkeywords={three-body problem, spatial periodic orbits, linear stability, KAM tori, unequal masses, continuation, computer-assisted proof}}

\newcommand{\CRCoordDiff}{1.13\times10^{-13}}
\newcommand{\CRHi}{1.000239}
\newcommand{\CRLo}{1.000233}
\newcommand{\CRPeriodDiff}{3.21\times10^{-11}}
\newcommand{\CRQHi}{-2.468\times10^{-10}}
\newcommand{\CRQLo}{-2.574\times10^{-10}}
\newcommand{\CRSigns}{-+--+}
\newcommand{\CapdOrderMax}{26}
\newcommand{\CapdOrderMin}{17}
\newcommand{\CapdVersion}{6.1.0}
\newcommand{\CatEntryA}{47}
\newcommand{\CatEntryB}{48}
\newcommand{\CatGap}{5.5\times10^{-7}}
\newcommand{\CatGapAll}{5.5\times10^{-7}}
\newcommand{\CatOtherCount}{46}
\newcommand{\CatRowA}{3}
\newcommand{\CatRowB}{9}
\newcommand{\CentreDegree}{30}
\newcommand{\CertUnitExp}{192}
\newcommand{\CheckerBoxSteps}{55{,}991}
\newcommand{\CheckerPointSteps}{117{,}167}
\newcommand{\CheckerSteps}{173{,}158}

\newcommand{\ChorDet}{11134.915619}
\newcommand{\ChorEntry}{5}
\newcommand{\ChorGap}{0.0058866}
\newcommand{\ChorGapK}{(1,0,-3)}
\newcommand{\ChorH}{-1.5175335793}
\newcommand{\ChorJ}{0.2701119007}

\newcommand{\ChorNneg}{2}

\newcommand{\ChorNpos}{1}
\newcommand{\ChorOmegaA}{0.2026204560}
\newcommand{\ChorOmegaB}{0.1604004893}
\newcommand{\ChorOmegaC}{0.0695023683}

\newcommand{\ChorSigns}{(-,+,+)}
\newcommand{\ChorSymK}{3}
\newcommand{\ChorSymM}{6}
\newcommand{\ChorSymP}{231}
\newcommand{\ChorT}{34.4657786467}
\newcommand{\ChorTauAA}{-3.7290}
\newcommand{\ChorTauAB}{24.3674}
\newcommand{\ChorTauAC}{-15.7763}
\newcommand{\ChorTauBA}{24.3674}
\newcommand{\ChorTauBB}{-29.1966}
\newcommand{\ChorTauBC}{-4.0503}
\newcommand{\ChorTauCA}{-15.7763}
\newcommand{\ChorTauCB}{-4.0503}
\newcommand{\ChorTauCC}{-1.4288}
\newcommand{\ClearanceMin}{0.1052}

\newcommand{\ClosureMaxAll}{2\times10^{-12}}
\newcommand{\DeepDegree}{48}
\newcommand{\DeepRadiusExp}{150}
\newcommand{\DeepRootWidth}{3.3\times10^{-35}}

\newcommand{\FamFamilies}{6}
\newcommand{\FamOrbits}{24}

\newcommand{\GammaTwoChain}{1, 2, 4 and 3}

\newcommand{\IntOrder}{28}
\newcommand{\IntTolExp}{17}
\newcommand{\JnormMin}{0.1778}

\newcommand{\KamFixBits}{256}
\newcommand{\KamFixUnitExp}{192}
\newcommand{\KamJetWords}{84}
\newcommand{\KamLatticeExp}{256}
\newcommand{\KamNonresVectors}{128}

\newcommand{\KamProdBits}{512}
\newcommand{\KamShootRadiusExp}{140}

\newcommand{\LLChor}{21}
\newcommand{\LLChorS}{12}
\newcommand{\LLDigits}{fifteen}
\newcommand{\LLEqual}{1{,}504}
\newcommand{\LLEqualS}{185}
\newcommand{\LLTotal}{10{,}059}
\newcommand{\MpBits}{117}
\newcommand{\NodesMax}{96}
\newcommand{\NodesMin}{20}
\newcommand{\NodesTotal}{2{,}584}

\newcommand{\NumCheckOmegaDev}{4\times10^{-7}}

\newcommand{\NumOrbits}{48}

\newcommand{\OpusDigitsHigh}{60}
\newcommand{\OpusDigitsLow}{40}

\newcommand{\OpusOmegaDigits}{32}
\newcommand{\OpusSymResidual}{8.5\times10^{-31}}
\newcommand{\OpusTauDigits}{25}
\newcommand{\PanelBEntry}{3}

\newcommand{\PanelBM}{39}
\newcommand{\PanelBT}{40.037}
\newcommand{\PanelCEntry}{47}

\newcommand{\PanelCT}{7.042}
\newcommand{\PoincareOrbits}{7}
\newcommand{\PoincareReturns}{1500}

\newcommand{\RArcExcess}{6.2\times10^{-9}}
\newcommand{\RClear}{0.4754}
\newcommand{\RCutSigns}{-,+,-}
\newcommand{\RCuts}{$1.5$, $1.7$, $1.95$}
\newcommand{\RDigits}{145}
\newcommand{\RExcess}{2.36\times10^{-4}}
\newcommand{\RHi}{1.000235561752}

\newcommand{\RLitEig}{1.000472}
\newcommand{\RLitRet}{1.3\times10^{-12}}
\newcommand{\RLo}{1.000235561750}
\newcommand{\RMatch}{6.8\times10^{-55}}
\newcommand{\RParamDiff}{3.8\times10^{-14}}

\newcommand{\RPeriodDiff}{3.3\times10^{-11}}
\newcommand{\RPeriodTight}{101.5117776329795}

\newcommand{\RPrintedTFull}{203.023555265927}
\newcommand{\RQoneY}{-0.996}
\newcommand{\RQtwo}{-2.52\times10^{-10}}
\newcommand{\RRadiusExp}{48}
\newcommand{\RRow}{1497}
\newcommand{\RStateOrder}{88}
\newcommand{\RSteps}{938}
\newcommand{\RVarOrder}{60}

\newcommand{\SecondBits}{256}
\newcommand{\SecondDegree}{34}

\newcommand{\SecondImplKrawczykMax}{3.60\times10^{-6}}
\newcommand{\SecondImplPass}{48}
\newcommand{\ShapeMin}{0.4108}
\newcommand{\SymInvCount}{28}
\newcommand{\SymMmax}{57}
\newcommand{\SymMmin}{2}
\newcommand{\ThumbClosureMax}{2\times10^{-12}}

\newcommand{\TripleMin}{0.1668}

\newcommand{\WeightUnitExp}{16}
\newcommand{\WideDegree}{34}
\newcommand{\WideGridExp}{104}

\newcommand{\FloatAllDirs}{96}
\newcommand{\FloatAllMaxClosure}{1\times10^{-9}}
\newcommand{\FloatAllPoints}{284}
\newcommand{\FloatChorPlusOne}{0.998003}
\newcommand{\FloatChorStar}{0.998156970629713}
\newcommand{\FloatChorStarErr}{2\times10^{-14}}
\newcommand{\FloatChorUp}{1.0023633828646}
\newcommand{\FloatChorUpErr}{2\times10^{-13}}
\newcommand{\FloatFortyFourHi}{1.17}
\newcommand{\FloatFortyFourLo}{0.83}
\newcommand{\FloatMaxClosure}{2\times10^{-12}}
\newcommand{\FloatNinetyNine}{92}
\newcommand{\FloatOmegaDiff}{3\times10^{-13}}
\newcommand{\FloatSeventeenLo}{0.742}
\newcommand{\FloatUpA}{1.2325}
\newcommand{\FloatUpB}{1.465}
\newcommand{\MassAboveEleven}{4}
\newcommand{\MassAxisCells}{747}
\newcommand{\MassAxisDirs}{52}
\newcommand{\MassAxisEntries}{30}
\newcommand{\MassAxisMaxWidth}{2\times10^{-11}}
\newcommand{\MassAxisMinus}{8}
\newcommand{\MassAxisNarrow}{47}
\newcommand{\MassAxisPairs}{36}
\newcommand{\MassAxisPlus}{8}
\newcommand{\MassBelowNinety}{6}
\newcommand{\MassBracketCount}{143}
\newcommand{\MassBracketDirs}{95}
\newcommand{\MassBracketGap}{0.1}
\newcommand{\MassBracketPct}{99.901}
\newcommand{\MassCells}{23{,}633}
\newcommand{\MassCellsAlt}{56}

\newcommand{\MassChorDeltaPct}{0.0922}
\newcommand{\MassChorDownPct}{0.184}

\newcommand{\MassChorKHi}{1.00184643239943074}
\newcommand{\MassChorKLo}{1.00184643239943070}

\newcommand{\MassChorRPct}{0.113}
\newcommand{\MassChorRStarHi}{0.001130178234639275937}
\newcommand{\MassChorRStarLo}{0.001130178234639275851}

\newcommand{\MassChorStarHi}{0.99815697062971169598}
\newcommand{\MassChorStarLo}{0.99815697062971167067}
\newcommand{\MassChorStarPower}{2}

\newcommand{\MassCornerCells}{4{,}034}
\newcommand{\MassCornerEntries}{8}
\newcommand{\MassCornerJoins}{14{,}642}
\newcommand{\MassCoverA}{16}

\newcommand{\MassCoverB}{44}
\newcommand{\MassDirs}{96}
\newcommand{\MassDownEntry}{20}
\newcommand{\MassDownHi}{1.01798}
\newcommand{\MassDownLo}{0.741041}

\newcommand{\MassJoins}{74{,}509}

\newcommand{\MassMethodCyclic}{26}
\newcommand{\MassMethodRev}{14}
\newcommand{\MassMethodTrace}{8}

\newcommand{\MassSqDelta}{4.02}
\newcommand{\MassSqEntry}{44}
\newcommand{\MassSqHi}{1.17125}
\newcommand{\MassSqLo}{0.82991}
\newcommand{\MassSqMinEntry}{14}
\newcommand{\MassSqMinR}{0.000102}
\newcommand{\MassSqOnePct}{15}
\newcommand{\MassSqPct}{8.39}
\newcommand{\MassSqR}{0.0839}
\newcommand{\MassSqRatio}{1.0839}
\newcommand{\MassSqSecond}{16}

\newcommand{\MassSqTenthPct}{36}
\newcommand{\MassSqThird}{39}

\newcommand{\MassTraceQInHi}{2.11247}
\newcommand{\MassTraceQInLo}{2.10262}
\newcommand{\MassTraceQOutHi}{-2.62108}
\newcommand{\MassTraceQOutLo}{-2.63092}
\newcommand{\MassUpEntry}{47}
\newcommand{\MassUpHi}{1.93}
\newcommand{\MassUpLo}{0.99264}

\newcommand{\MassWitCollide}{54}

\newcommand{\MassWitOff}{29}

\newcommand{\MassWitProj}{12}

\newcommand{\MassCapdMinutes}{335}
\newcommand{\MassCapdCores}{sixteen}
\newcommand{\MassMpfrBits}{128}
\newcommand{\LLRCheckMinutes}{81}

\newcommand{\LLRRows}{185}
\newcommand{\LLRStableRows}{109}
\newcommand{\LLRStableOrbits}{108}

\newcommand{\LLRUnstableRows}{74}
\newcommand{\LLRUnstableReal}{73}

\newcommand{\LLRQuartetRow}{1098}

\newcommand{\LLRFlagsOK}{110}
\newcommand{\LLRFlagsBad}{75}

\newcommand{\LLRStateErr}{$2.8\times10^{-11}$}

\newcommand{\LLRBitsMin}{256}
\newcommand{\LLRBitsMax}{640}
\newcommand{\LLROrderMin}{77}
\newcommand{\LLROrderMax}{206}
\newcommand{\LLRWeakEps}{28}
\newcommand{\LLRPerErr}{$9.1\times10^{-10}$}

\newcommand{\LLRDoubleRows}{254, 721 and 1497}
\newcommand{\LLRMirrorA}{1009}
\newcommand{\LLRMirrorB}{1027}

\newcommand{\LLRStableMinOmegaRow}{560}
\newcommand{\LLRStableMinOmega}{$5.3\times10^{-28}$}
\newcommand{\LLRStableOmegaFive}{33}


\newcommand*{\doi}[1]{doi: \href{https://doi.org/#1}{\begingroup\urlstyle{rm}\nolinkurl{#1}\endgroup}}
\newtheorem{theorem}{Theorem}
\newtheorem{proposition}{Proposition}
\newtheorem{corollary}{Corollary}
\newtheorem{lemma}{Lemma}
\newtheorem{slemma}{Lemma}

\theoremstyle{definition}
\newtheorem{definition}{Definition}
\newtheorem{remark}{Remark}

\newcommand{\R}{\mathbb{R}}
\newcommand{\Z}{\mathbb{Z}}
\newcommand{\T}{\mathbb{T}}

\newcommand{\dd}{\mathrm{d}}
\newcommand{\ii}{\mathrm{i}}
\newcommand{\tr}{\operatorname{tr}}
\newcommand{\dist}{\operatorname{dist}}
\newcommand{\Span}{\operatorname{span}}

\setlist{itemsep=0.15em,topsep=0.3em}

\title{\textbf{Linear and KAM stability of spatial three-body orbits,\\
and their continuation to unequal masses}}

\author{Yixiong Chen\thanks{\href{ychen646@jh.edu}{ychen646@jh.edu}}\\[-0.2em]{\small Johns Hopkins University}
\and Yixian Chen\thanks{\href{yixian.chen@flatironinstitute.org}{yixian.chen@flatironinstitute.org}}\\[-0.2em]
{\small Flatiron Institute \& Princeton University}
\and Kangkai Liang\\[-0.2em]{\small University of California San Diego}
\and Alan Yuille\\[-0.2em]{\small Johns Hopkins University}}
\date{}
\begin{document}
\maketitle
\noindent\begin{minipage}{\linewidth}
\captionsetup{type=figure}
\centering
\includegraphics[width=0.68\textwidth]{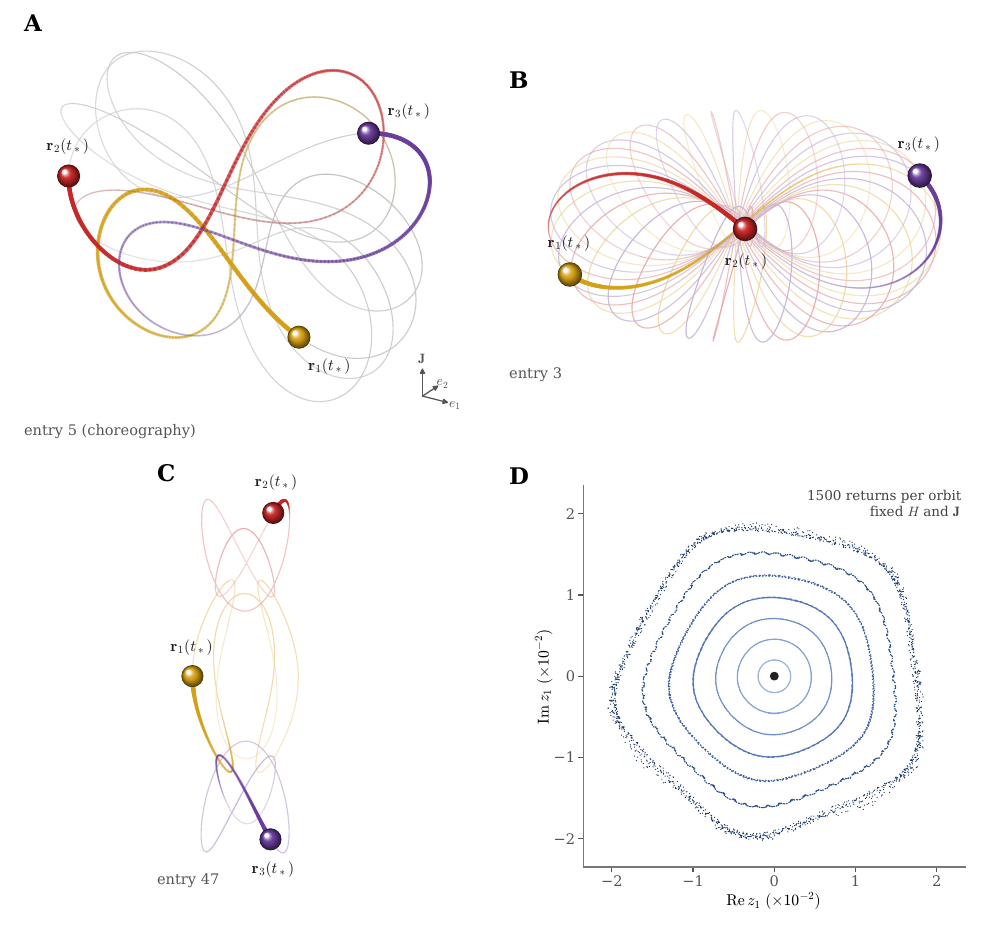}
\caption{\textbf{Three spatial orbits and a numerical section near entry~\ChorEntry{}.}
\textbf{(A)}~Entry~\ChorEntry, the spatial choreography: the three bodies (gold, red, purple) follow one closed curve in space, each a third of a period behind the next ($T\approx\ChorT$, $H\approx\ChorH$, $|J|\approx\ChorJ$).
\textbf{(B)}~Entry~\PanelBEntry{} ($T\approx\PanelBT$), whose state after time $T/\PanelBM$ is a rotated and relabelled copy of the initial state.
\textbf{(C)}~Entry~\PanelCEntry{} ($T\approx\PanelCT$), the orbit with the smallest scale-invariant quantity $K=T^2(-H)^3$ among all 154 orbits.
In A to C, spheres mark the bodies at one instant $t_*$, fading trails show their motion over the preceding part of the period, and thin lines show the complete closed orbits. Each orbit is drawn in a frame whose vertical axis is its angular momentum $J$ (arrows in A) and is seen from the same direction.
\textbf{(D)}~Poincar\'e section of the reduced return map of entry~\ChorEntry{} at the energy and angular momentum of the choreography. Each of \PoincareOrbits{} nearby orbits is followed for \PoincareReturns{} returns and projected to the complex coordinate $z_1$ of the first normal mode (darker blue for larger amplitude). Each fills a thin closed band around the fixed point (black dot) given by the choreography, as the projection of an invariant three-torus does. Panel D is a floating-point illustration of Theorem~\ref{thm:kam}.}
\label{fig:orbits}
\end{minipage}\par
\clearpage

\begin{abstract}
\noindent
Since Lagrange and Poincaré, periodic orbits have provided a window into the intricate dynamics of the Newtonian three-body problem (3BP), with stable orbits revealing islands of regular motion amid chaos. We report a systematic, computer-assisted framework for rigorously establishing the existence, linear stability, and Kolmogorov–Arnold–Moser (KAM) stability of periodic solutions to the spatial 3BP. Applying this framework to the equal-mass problem, we establish three principal results: A) we prove linear and KAM stability for 4 representative orbits numerically identified with the well-known spatial rotating figure-eight family, whose existence had previously been established but not its KAM stability. B) we independently discover and certify 42 linear-and-KAM-stable spatial periodic orbits. C) we reassess 185 additional spatial periodic solutions suggested to exist and be numerically stable in the recent catalogue of Li \& Liao 2026, rigorously establish existence in every case, yet finding that 75 are linearly unstable “false positives”, with some instabilities so weak that their characteristic growth times exceed trillions of orbital periods. The remaining solutions yield 108 inequivalent linearly-and-KAM-stable orbits. Together, these results yield a catalog of 154 inequivalent stable spatial periodic orbits. Among those are five remarkable inertial choreographies in which all three bodies follow a single closed curve. To our knowledge, these are the first unconditional computer-assisted proofs of KAM stability for genuinely spatial periodic orbits of the equal-mass 3BP. We further develop a continuation method that establishes the persistence of linear stability of a subset of 48 orbits under independent mass variations over explicit parameter domains and tightly constrains their stability boundaries. Remarkably, one family remains linearly stable even when one body is about twice as massive as either companion, highlighting the possibility that such configurations might arise and persist in astrophysical systems.

Combining AI-accelerated discovery, rigorous numerical certification and KAM theory, our open-source framework and catalogue provide a foundation for the systematic exploration of orbital families, morphology, bifurcations, and astrophysical realizability in the spatial 3BP. More broadly, our results demonstrate the feasibility and importance of integrating rigorous mathematical certification into the discovery and classification of periodic orbits in celestial mechanics.
\end{abstract}

\section{Introduction}

Periodic orbits have been the organising centres of the three-body problem since Poincar\'e~\cite{poincare1890probleme}: the motion near a periodic orbit is governed by its multipliers, and stable periodic orbits are where bounded, regular motion persists. For three equal masses the modern era began with the figure-eight choreography, found numerically by Moore~\cite{moore1993braids} and proved to exist by Chenciner and Montgomery~\cite{chenciner2000remarkable}, in which the three bodies chase each other along one planar curve. Its linear stability was established by Roberts~\cite{roberts2007linear} and proved with computer assistance by Kapela and Sim\'o~\cite{kapela2007computer}, who later proved that it is surrounded by KAM tori~\cite{kapela2017rigorous}. Numerical searches have since found a dozen and then hundreds of new families of planar periodic orbits~\cite{suvakov2013three,li2017more}, and hundreds of linearly stable ones at zero angular momentum~\cite{hristov2026extensive}. Li and Liao recently carried the search into three dimensions and report \LLTotal{} spatial periodic orbits over a range of mass ratios, \LLEqual{} of them with equal masses, of which \LLEqualS{} are classified as linearly stable~\cite{li2026discovery,li2025initial}.

Stability in space is a harder problem than in the plane. Once the energy, the angular momentum and the rotation about it are factored out, the return map of a spatial orbit acts on a six-dimensional space instead of a four-dimensional one, its three rotation numbers can carry different Krein signs, and the KAM step requires a three-by-three twist matrix computed from the cubic jet of a map that is itself defined through a symmetry reduction. Spatial periodic orbits of the equal-mass problem are known to exist: near the Lagrange equilateral solution~\cite{chenciner2008flow}, by variational methods~\cite{arioli2006new}, and by computer-assisted continuation and shooting~\cite{arioli2006new,calleja2026lagrange,yu2026existence}. The spatial isosceles orbits of Ouyang and Yan are unstable in the full phase space~\cite{ouyang2017variational}.

In this paper we prove that 154 pairwise inequivalent spatial periodic orbits of the equal-mass Newtonian three-body problem are linearly stable (Corollary~\ref{cor:count}). To our knowledge, these are the first rigorous proofs of linear stability for genuinely spatial periodic orbits of the equal-mass problem. The orbits fall into three categories. \textbf{A)} we establish both linear and KAM stability for 4 representative orbits numerically identified with the well-known $\Gamma_2$ family of spatial rotating figure eights, whose linear stability was previously observed numerically by Chenciner, F\'ejoz and Montgomery. \textbf{B)} we independently discover and certify 42 additional linearly and KAM-stable spatial periodic orbits, including a remarkable inertial choreography in which all three bodies trace the same closed curve (Figure~\ref{fig:orbits}A). \textbf{C)} we systematically reassess all 185 entries classified as linearly stable in the equal-mass table of Li and Liao~\cite{li2026discovery,li2025initial} and (after confirming non-overlap with \textbf{A) B)} ) rigorously establish the existence of a periodic orbit near each of the reported initial conditions (Theorem~\ref{thm:ll}). We confirm the stability classification for 110 entries. The remaining 75 are linearly unstable, but in most cases so weakly that the instability builds up only over very many orbital periods, with expanding Floquet multipliers satisfying $|\lambda|-1$ as small as $2\times10^{-54}$. Such extraordinarily weak instabilities illustrate the importance of rigorous mathematical certification in distinguishing stable orbits from their apparently stable counterparts. The 110 confirmed entries yield 108 inequivalent linearly stable orbits, for all of which we additionally establish KAM stability. Altogether, our catalogue contains 154 KAM-stable spatial periodic orbits, including five inertial choreographies. Each of these orbits is accumulated, on its energy and angular-momentum level, by a positive-measure family of invariant quasiperiodic tori (Theorem~\ref{thm:kam}). Every neighbourhood of each orbit in the full phase space contains a positive-measure set of quasiperiodic motions (Corollary~\ref{cor:fullkam}). To our knowledge, these are the first unconditional computer-assisted proofs of KAM stability for genuinely spatial periodic orbits of the equal-mass problem. We further establish that each of the 154 orbits is accumulated by infinitely many pairwise inequivalent linearly stable spatial periodic orbits of arbitrarily long period (Corollary~\ref{cor:continuation}).

Masses in nature are unequal, so the decisive question for a stable equal-mass orbit is how far it survives when the masses separate. Numerical continuation in the masses has a long history. Markellos and coworkers computed spatial families of three massive bodies and the mass ratios that allow stable low-inclination motion~\cite{papadakis1992basic,perdios1992mass}; Sim\'o~\cite{simo2002dynamical} and Gal\'an, Mu\~noz-Almaraz, Freire, Doedel and Vanderbauwhede~\cite{galan2002stability} found that the figure eight stays stable over a mass range of width about $10^{-5}$, and Doedel and coworkers continued it, as one mass varies, to a periodic solution of the restricted problem~\cite{doedel2003computation}; numerical catalogues now list stable orbits over wide ranges of mass ratios~\cite{li2021one,li2026discovery,ozgen2026linearly}. We prove 48 orbits retain linear stability under changes of mass (Theorem~\ref{thm:mass}). With $m_1=1$, each orbit lies on a continuous, locally unique branch of linearly stable spatial periodic orbits over an explicit interval $I\ni1$ of the third mass $m_3$, with $m_2=1$, and over an explicit square of independent changes of $m_2$ and $m_3$ (Table~\ref{tab:mass}, Figure~\ref{fig:mass}). Orbit~\MassUpEntry{} persists from $m_3=\MassUpLo$ to $m_3=\MassUpHi$, orbit~\MassSqEntry{} from $\MassSqLo$ to $\MassSqHi$ and under independent changes of $m_2$ and $m_3$ by \MassSqPct{} percent, and orbit~\MassDownEntry{} down to $m_3=\MassDownLo$. The intervals are close to optimal: at \MassBracketDirs{} of their \MassDirs{} ends a certified obstruction, most often a collision of multipliers on the unit circle, lies within \MassBracketGap{} percent of the certified end. For the choreography we locate the first collision to fifteen decimal places (Proposition~\ref{prop:chor}). Theorem~\ref{thm:mass} is the first rigorous result of its kind for spatial orbits: it gives the first explicit intervals of masses on which spatial periodic orbits of the three-body problem with three positive masses exist and are linearly stable.

The proofs combine four ingredients: validated multiple shooting in which conservation laws close the system; reduction of the linearised return map to a six-dimensional symplectic quotient, whose spectrum is certified by a sign test on a real cubic; a validated Birkhoff normal form that feeds a KAM criterion for elliptic fixed points, which we derive from Shang's KAM theorem for symplectic maps~\cite{shang1996note,shang2000note}; and multiple shooting with polynomial models in the masses, which certifies existence and the reduced spectrum uniformly on every cell of a finite cover of each mass interval and square. Section~\ref{sec:verification} of the Supplementary Information describes how we replayed the certificates and which results we independently recomputed.

\section{A framework for rigorous orbital certification}\label{sec:results}\label{sec:how}

\begin{figure}[htbp]
\centering
\includegraphics[width=\linewidth]{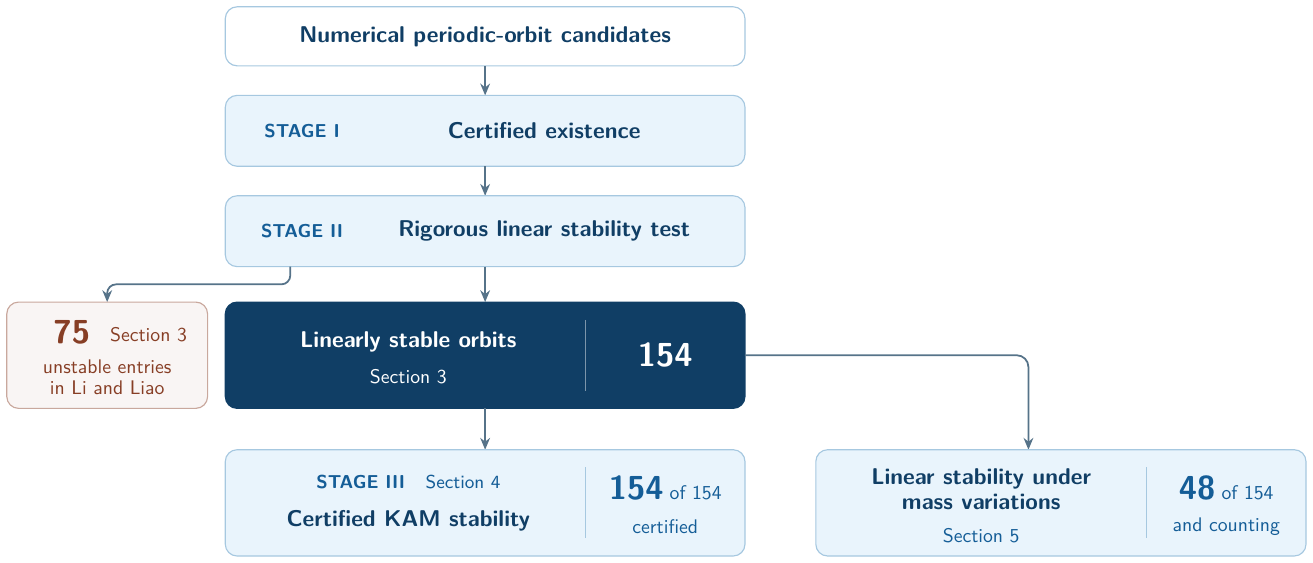}
\caption{\textbf{Certification of spatial periodic orbits.} The 75 unstable entries are rows in the Li--Liao catalogue. The 154 linearly stable orbits are inequivalent representatives from both searches (Table~\ref{tab:coverage}). Solid arrows show the certification steps. The mass-continuation branch starts from the linearly stable orbits independently of the KAM test. The remaining cases are open at the corresponding stage.}
\label{fig:framework}
\end{figure}

We certify 154 inequivalent, linearly stable spatial periodic orbits of the equal-mass problem. For all 154 of these orbits we also prove KAM stability. For 48 of the 154 we continue the periodic solutions to unequal masses and certify linear stability throughout explicit domains of the two mass ratios. Figure~\ref{fig:framework} shows how the three sets fit together.

The proof starts with an approximate return. First we locate an exact periodic orbit near the numerical candidate. We then enclose the derivative of its return map to decide linear stability. For the KAM test we compute the return map through third order to determine how the frequencies vary with amplitude. Mass continuation poses a separate question, namely whether the orbit and its linear stability persist as the masses change. An inconclusive bound at any stage leaves the corresponding question open.

\subsection{Stage I. From an approximate return to a periodic orbit}

Three unit masses at $r_1,r_2,r_3\in\R^3$ move under Newtonian gravity with $G=1$, and the centre of mass is at rest at the origin. In relative coordinates $q_i=r_i-r_3$, $w_i=\dot q_i$ ($i=1,2$) the state is $x=(q_1,q_2,w_1,w_2)\in\R^{12}$, the canonical momenta are $p=Mw$ with $M=\frac13\left(\begin{smallmatrix}2I&-I\\-I&2I\end{smallmatrix}\right)$, the symplectic form is $\Omega=\sum_i \dd q_i\wedge \dd p_i$, and the energy and angular momentum are
\begin{equation}\label{eq:HJ}
H=\tfrac12\, w^{\mathsf T}Mw-\frac{1}{|q_1|}-\frac{1}{|q_2|}-\frac{1}{|q_1-q_2|},\qquad
J=q_1\times p_1+q_2\times p_2 .
\end{equation}
We write $\Phi_t$ for the flow, $X$ for the Hamiltonian vector field, and, for a unit vector $a$, $R_a(\varphi)$ for the rotation by the angle $\varphi$ about $a$, acting on all four vectors of $x$; its generator is $\xi_a(x)=(a\times q_1,a\times q_2,a\times w_1,a\times w_2)$.

An approximate return gives a starting point for a search. To prove periodicity we enclose a zero of a square system of shooting equations. For a residual $G$, a box with centre $b$ and radii $r$, and a numerical inverse $C$ of the central Jacobian, the componentwise test is
\[
 |CG(b)|+|I-C[DG]|r<r ,
\]
where $[DG]$ encloses the Jacobian throughout the box. This strict Krawczyk inclusion~\cite{krawczyk1969newton} gives a contraction in a weighted maximum norm. The zero is unique in the box, and its shooting Jacobian is invertible.

We use two forms of the same inclusion test. Full-period shooting matches short arcs around the entire orbit, using conservation of $B=(H,J)$ to recover four closing equations (Methods~\ref{sec:m-shooting}). When the initial state lies in the fixed set of a time-reversing involution $\mathcal R$, it suffices to prove a second intersection with that set at time $\tau$. Reversibility then closes the orbit at $2\tau$ (Methods~\ref{sec:m-llre}). In either case we check collision clearance, exclude shorter labelled periods and verify that the motion spans three dimensions. We write $T$ for the least labelled period.

\subsection{Stage II. Certifying the reduced Floquet spectrum}

For every certified orbit we remove the neutral directions associated with time translation and rotational symmetry. The resulting six-dimensional map describes the perturbations relevant to linear stability at fixed energy and angular momentum.

\begin{definition}[Reduced return map, linear stability]\label{def:reduced}
Let $x(t)=\Phi_t(x_0)$ be a collision-free periodic solution with least period $T$, energy $H_0$ and angular momentum $J_0\neq0$, put $a=J_0/|J_0|$, and assume that $X(x_0)$ and $\xi_a(x_0)$ are linearly independent; this excludes exactly the relative equilibria, the rigidly rotating configurations. Near the orbit the level set $\Sigma=\{H=H_0,\ J=J_0\}$ is an eight-dimensional analytic submanifold, and the restriction of $\Omega$ to $\Sigma$ has the two-dimensional kernel spanned by $X$ and $\xi_a$. Let $S\subset\Sigma$ be a six-dimensional analytic section through $x_0$ transverse to this kernel, so that $\Omega|_S$ is symplectic. For $x\in S$ near $x_0$ there are unique $t(x)$ near $T$ and $\varphi(x)$ near $0$ with
\[
P(x):=R_a(\varphi(x))\,\Phi_{t(x)}(x)\in S .
\]
The map $P$ is the \emph{reduced return map}. It is analytic and symplectic, fixes $x_0$, and is determined by the orbit up to symplectic conjugacy. The orbit is \emph{linearly stable} if the six eigenvalues of $DP(x_0)$ are simple, nonreal and of modulus one.
\end{definition}

The six eigenvalues of $DP(x_0)$ are the nontrivial Floquet multipliers of the orbit. The monodromy matrix $D\Phi_T(x_0)$ on $\R^{12}$ has these six eigenvalues together with the eigenvalue $1$ of algebraic multiplicity six, which comes from the four integrals and the two symmetry directions $X$, $\xi_a$ and carries a Jordan block generated by the scaling symmetry (Lemma~\ref{lem:reduction}); linear stability therefore refers to the reduced map. Six simple unimodular nonreal eigenvalues form a robust condition: it persists under all sufficiently small real symplectic perturbations of $DP(x_0)$.

The monodromy matrix $D\Phi_T(x_0)$ preserves $W=\ker D(H,J)(x_0)$ and fixes the two null directions $X(x_0)$ and $\xi_a(x_0)$; on the six-dimensional symplectic quotient it is a real symplectic $6\times6$ matrix $A$ conjugate to $DP(x_0)$. Its eigenvalues come in pairs $\lambda,\lambda^{-1}$, and the sums $\lambda+\lambda^{-1}$ are the roots of the cubic
\begin{equation}\label{eq:cubic}
\mathcal P(y)=y^3-s_1y^2+\tfrac12(s_1^2-s_2)\,y-\tfrac16(s_1^3-3s_1s_2+2s_3),\qquad s_1=\tr A,\ s_2=\tr A^2+6,\ s_3=\tr A^3+3s_1 ,
\end{equation}
with $\det(\lambda I-A)=\lambda^3\mathcal P(\lambda+\lambda^{-1})$. For a stable orbit we certify alternating signs at $-2$, two interior cuts and $2$. The cubic then has three distinct roots $y$ in $(-2,2)$. For each root,
\[
 \lambda_\pm=\tfrac12\bigl(y\pm\ii\sqrt{4-y^2}\bigr),\qquad |\lambda_\pm|=1 .
\]
Thus finitely many strict interval inequalities imply exact equality of the six moduli to one. Conversely, a real root outside $[-2,2]$ or a nonreal root gives an expanding multiplier. For the 48 census orbits a second test isolates the eigenvalues in disjoint Gershgorin discs and uses the symmetry $\lambda\mapsto1/\bar\lambda$ (Methods~\ref{sec:m-spectrum}).

\subsection{Stage III. From ellipticity to invariant tori}

Write the reduced multipliers as $e^{\pm2\pi\ii\omega_j}$, $j=1,2,3$. Their locations determine the linear dynamics. To test how the rotation numbers change with amplitude, we propagate cubic Taylor expansions in six variables along the orbit. At each local section we solve for the return time and rotation corrections order by order. When $\Phi_{T/m}(x_0)=Gx_0$ with $G^m=1$, the full return is the $m$-th power of a shorter map after undoing $G$. All tests below refer to the full return. Section~\ref{sec:si-twist} explains why the resonant coefficients determining the twist can be recovered in these local coordinates.

In angles measured in turns and signed actions $I$, the Birkhoff normal form gives

\begin{equation}\label{eq:normalform}
\theta\mapsto\theta+\omega+\tau I+O(|I|^{3/2}),\qquad I\mapsto I+O(|I|^{5/2}),
\end{equation}
with remainders uniform on each sector $|I_j|\ge\kappa|I|$, $\kappa>0$.

\begin{lemma}[KAM tori at an elliptic fixed point]\label{lem:kam}
Let $F$ be a real-analytic symplectic map defined near a fixed point $x_*$ of a six-dimensional real-analytic symplectic manifold. Assume that
\begin{enumerate}[label=\textup{(\alph*)}]
\item $DF(x_*)$ has six simple eigenvalues $e^{\pm2\pi\ii\omega_j}$, $j=1,2,3$, on the unit circle;
\item $k\cdot\omega\notin\Z$ for every $k\in\Z^3$ with $0<|k|_1\le4$;
\item the twist matrix $\tau$ of the Birkhoff normal form \eqref{eq:normalform} of $F$ is nonsingular.
\end{enumerate}
Then every neighbourhood of $x_*$ contains $F$-invariant Lagrangian three-tori on each of which $F$ is conjugate, by a conjugacy of class $C^{12}$, to the translation by a vector $v$ with $|e^{2\pi\ii k\cdot v}-1|\ge\gamma|k|_1^{-5}$ for all $0\ne k\in\Z^3$, where $\gamma>0$ depends on the torus. The union of these tori has positive measure in every neighbourhood of $x_*$ and Lebesgue density one at $x_*$.
\end{lemma}

Lemma~\ref{lem:kam} follows from Shang's KAM theorem for exact symplectic maps~\cite{shang1996note,shang2000note}, whose smallness condition depends explicitly on the Lipschitz constants of the frequency map. Writing the actions as $I=\rho^2p$ with $p$ in a fixed compact set, the map near $x_*$ is a perturbation of size $O(\rho^3)$ of an integrable map whose twist is of size $\rho^2$, and Shang's estimate accommodates exactly this small-twist regime, which his paper names among its motivations. The proof in Section~\ref{sec:si-kam} also counts the excluded resonances directly and obtains the density statement. Condition (b) is a finite nonresonance condition at the fixed point: the tori carry Diophantine frequencies near $\omega$, so finitely many conditions on $\omega$ suffice.

The lemma is a sufficient criterion. A failed enclosure of a small divisor or a twist determinant gives no evidence by itself of nonlinear instability. We report successful applications in Section~\ref{sec:kam-results} and treat changes of mass separately in Section~\ref{sec:mass}.
\FloatBarrier

\section{A catalogue of 154 linearly stable spatial periodic orbits}\label{sec:catalogue}

We divide the 154 orbits into three disjoint groups (Table~\ref{tab:coverage}). Four are numerically identified with the rotating figure-eight family, 42 are further discoveries outside the equal-mass table of Li and Liao, and 108 are represented in that table. We use \emph{entry} for an index in our census and \emph{row} for an index in the published table.

\begin{table}[htbp]
\centering
\caption{\textbf{Coverage of the certificates in this version.} Each orbit appears in one group. The last column counts orbits for which linear stability is certified on explicit unequal-mass domains.}\label{tab:coverage}
\small
\begin{tabular}{@{}lrrr@{}}
\toprule
Group & Linearly stable & KAM stable & Mass continuation\\
\midrule
A. Rotating figure eights & 4 & 4 & 4\\
B. Further discoveries & 42 & 42 & 42\\
C. Li and Liao & 108 & 108 & 2\\
\midrule
Total & 154 & 154 & 48 and counting\\
\bottomrule
\end{tabular}
\end{table}

\begin{theorem}[Existence and linear stability of 154 spatial periodic orbits]\label{thm:linear}
The equal-mass Newtonian three-body problem admits at least 154 periodic solutions with the following properties.
\begin{enumerate}[label=\textup{(\roman*)}]
\item Each solution is collision-free and has nonzero angular momentum. Its least labelled period $T$ is certified at the scale used in Table~\ref{tab:census} or Table~\ref{tab:llre}.
\item Each is genuinely spatial, that is, the positions of the bodies along the orbit span $\R^3$; moreover, the shape of the triangle formed by the bodies changes along the orbit.
\item Each is linearly stable.
\item They are pairwise inequivalent under rotations and reflections of space, the scaling $(q,w,t)\mapsto(\lambda q,\lambda^{-1/2}w,\lambda^{3/2}t)$, relabellings of the bodies, time shifts and time reversal.
\item At least five are inertial choreographies, namely census entry~\ChorEntry{} and Li--Liao rows $O_{231}$, $O_{574}$, $O_{1062}$ and $O_{1414}$. For each, a labelling exists such that $r_{i+1}(t)=r_i(t+T/3)$ for all $t$, with indices modulo three.
\end{enumerate}
\end{theorem}

A single scale invariant distinguishes all 154 orbits. Under Newtonian scaling the period $T$ changes by a factor $\lambda^{3/2}$ and the energy $H$ by $\lambda^{-1}$, so $K=T^2(-H)^3$ is unchanged. Its smallest value is approximately $220.596$ (entry~47, also row~$O_3$) and its largest is approximately $397{,}672.868$ (row~$O_{1494}$). In increasing order, consecutive values satisfy $K_{j+1}/K_j>1+1.5\times10^{-8}$ (Methods~\ref{sec:m-distinct}). The closest pair in relative terms consists of rows $O_{1026}$ and $O_{1001}$.

Table~\ref{tab:census} lists all 154 orbits, Table~\ref{tab:kam} gives the KAM data for all 154, and Figure~\ref{fig:thumbs} shows the 48 selected for mass continuation in Section~\ref{sec:mass}.

We describe the three groups in turn and complete the proof of Theorem~\ref{thm:linear} in Section~\ref{sec:ll-results}, where we account for the two orbits common to the two searches.

\subsection{Group A. Four representatives of the rotating figure eight}

Numerical continuation places entries~\GammaTwoChain{} on the spatial rotating figure-eight family $\Gamma_2$ studied by Chenciner, F\'ejoz and Montgomery~\cite{chenciner2005rotating}. The identification uses the rotation axis, the approach to the planar figure eight and the observed loss of stability along the branch (Section~\ref{sec:si-continuation}). The stability proofs apply to the four individual periodic orbits independently of this numerical identification. Figure~\ref{fig:orbits}B shows entry~3. Section~\ref{sec:mass} compares the response of the four orbits to mass changes.

\subsection{Group B. Forty-two further orbits outside the published table}

Our search combined continuation from catalogue rows, perturbations of the planar figure eight and random initial data (Methods~\ref{sec:m-certificates}). After setting aside the four representatives in group A and the two catalogue matches, 42 inequivalent solutions remain. The comparison in Methods~\ref{sec:m-catalogue} excludes coincidence with every printed equal-mass row, including repeated traversals. Several solutions may belong to the same continuous family. Numerical continuation connects at least \FamOrbits{} of the 48 orbits with mass continuation along \FamFamilies{} families.

Entry~\ChorEntry{} illustrates the distinction between a relative return and an inertial choreography. After $T/3$ this orbit reproduces its initial state up to a cyclic permutation alone. Consequently all three bodies follow the same closed curve in a fixed inertial frame. The shorter symmetry arc of length $T/\ChorSymM$ also involves a rotation about $J$.

\subsection{Group C. Reassessment of the Li--Liao catalogue}\label{sec:ll-results}

\paragraph{The 185 stability flags.}

The spatial catalogue of Li and Liao lists orbits by initial conditions $r_1=(-1,0,0)$, $r_2=(1,0,0)$, $r_3=(0,0,z_0)$, $\dot r_1=(v_x,v_y,v_z)$, $\dot r_2=(v_x,v_y,-v_z)$, $\dot r_3=(-2v_x,-2v_y,0)$ and a period, together with a stability flag~\cite{li2026discovery,li2025initial}. Two of the 48 census orbits are in its equal-mass table: up to the symmetries listed in Theorem~\ref{thm:linear}(iv), entries~\CatEntryA{} and~\CatEntryB{} pass through states of this form whose parameters and periods agree with those printed in rows $O_{\CatRowA}(1.0)$ and $O_{\CatRowB}(1.0)$ to within one unit in the last printed digit. The census certificates establish linear stability for both. The other \CatOtherCount{} orbits lie outside the table: for each of them and every integer $n\ge1$, the invariant $n^2K$ of the orbit traversed $n$ times differs from the value of $K$ given by every printed equal-mass row, read to within one unit in each last printed digit, by a factor of more than $1+\CatGap$ (Methods~\ref{sec:m-catalogue}). The next result resolves all 185 positive stability flags.

\begin{theorem}[The stability flags of the equal-mass table]\label{thm:ll}
Consider the \LLRRows{} rows of the equal-mass table of Li and Liao that are flagged linearly stable. For each of them there is a periodic solution of the catalogue form whose parameters $(z_0,v_x,v_y,v_z)$ differ from the printed ones by less than \LLRStateErr{} and whose least period, doubled for rows \LLRDoubleRows{}, differs from the printed period by less than \LLRPerErr{}. Each of these solutions is free of collisions, has nonzero angular momentum, and the positions of its bodies span $\R^3$. Moreover:
\begin{enumerate}[label=\textup{(\roman*)}]
\item at \LLRStableRows{} rows the solution is linearly stable; these solutions represent \LLRStableOrbits{} orbits, pairwise inequivalent in the sense of Theorem~\ref{thm:linear}\textup{(iv)}: the solutions of rows \LLRMirrorA{} and \LLRMirrorB{} are mirror images of each other and count as one orbit, and all other pairs are inequivalent;
\item at \LLRUnstableRows{} rows the reduced return map has an eigenvalue of modulus greater than one, real at \LLRUnstableReal{} rows and nonreal at row \LLRQuartetRow{}, so that the solution is linearly unstable and unstable in the sense of Lyapunov;
\item at rows 782 and 1155 the solution is the orbit of row 666, respectively 913, at another scale and phase; that orbit is linearly stable, respectively unstable.
\end{enumerate}
In particular the stability classification of the table is confirmed at \LLRFlagsOK{} of the \LLRRows{} rows; at the other \LLRFlagsBad{} the orbit is unstable.
\end{theorem}

Of the 185 rows, 110 correspond to linearly stable solutions and 75 (40.5\%) to unstable solutions. Removing rows 782 and 1155 leaves 109 stable and 74 unstable rows. Counting the stable mirror pair once gives 108 inequivalent linearly stable orbits.

\begin{proof}[Completion of the proof of Theorem~\ref{thm:linear}]
For the census, validated shooting and the geometric witnesses in Methods~\ref{sec:m-shooting} and~\ref{sec:m-geometry} give (i) and (ii). The spectral tests in Methods~\ref{sec:m-spectrum} give (iii). For the stable catalogue representatives, (i), spatiality and (iii) follow from Theorem~\ref{thm:ll}.

To check the remaining shape condition, put $d_{ij}=|r_i-r_j|$. At the catalogue section,
\[
 \frac{\dd}{\dd t}d_{12}^2=0,\qquad
 \frac{\dd}{\dd t}d_{23}^2=2(3v_x+z_0v_z).
\]
For the printed values, denoted by hats, and $\epsilon=2.8\times10^{-11}$, Theorem~\ref{thm:ll} gives
\[
 |3v_x+z_0v_z|\ge |3\widehat v_x+\widehat z_0\widehat v_z|
 -\epsilon(3+|\widehat z_0|+|\widehat v_z|+\epsilon)>0.02048 .
\]
Exact rational evaluation of the lower bound on the 109 rows marked stable in Table~\ref{tab:llre} gives its minimum at row~993. Thus $d_{23}^2/d_{12}^2$ varies, proving (ii).

For (iv), the census invariants separate its 48 entries, and Theorem~\ref{thm:ll} distinguishes the 108 stable catalogue representatives. The comparison in Methods~\ref{sec:m-catalogue} identifies exactly two common solutions, namely entries~\CatEntryA{} and~\CatEntryB{} with rows $O_{\CatRowA}$ and $O_{\CatRowB}$, respectively. This gives $48+108-2=154$ inequivalent solutions. Finally, the cyclic return identities in Section~\ref{sec:choreographies} establish (v) independently of the KAM calculation.
\end{proof}

\begin{corollary}[Catalogue count and overlap]\label{cor:count}
The 154 orbits of Theorem~\ref{thm:linear} comprise 46 census solutions outside the equal-mass table of Li and Liao and 108 inequivalent stable solutions represented in that table. Of the latter, 106 lie outside the original census.
\end{corollary}

\paragraph{How weak can an instability be?}
For an expanding multiplier $\lambda$, the number of periods for linear growth by a factor $e$ is $1/\log|\lambda|$. Among the 74 unstable representatives, $|\lambda|-1$ is below $10^{-5}$ in 54 cases, below $10^{-10}$ in 37 and below $10^{-20}$ in 21. At row~1169 the excess is about $1.96\times10^{-54}$, corresponding to roughly $5.1\times10^{53}$ periods. This is a time scale of the linearised dynamics. It does not predict when a finite perturbation will lead to escape.

\begin{figure}[ht]
\centering
\includegraphics[width=\textwidth]{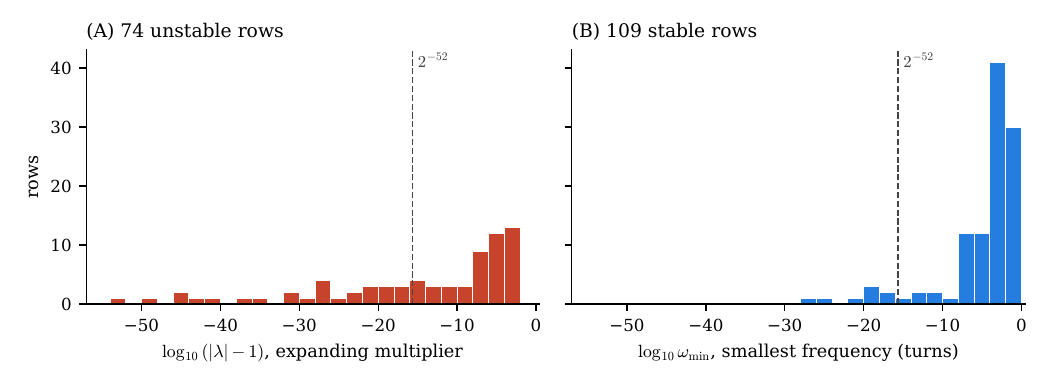}
\caption{\textbf{Spectral gaps in the Li--Liao table.} (A)~For the \LLRUnstableRows{} unstable rows, the certified lower bound for $|\lambda|-1$ of the expanding multiplier. (B)~For the \LLRStableRows{} stable rows, the smallest frequency $\omega_{\min}$ of the reduced multipliers $e^{\pm2\pi\ii\omega_j}$. Logarithms to base ten; the dashed line marks the binary64 spacing $2^{-52}$ just above one.}\label{fig:llre}
\end{figure}

In \LLRWeakEps{} cases the excess is smaller than the spacing $2^{-52}$ between $1$ and the next larger binary64 number. On the stable side, \LLRStableOmegaFive{} rows have a smallest rotation number below $10^{-5}$. At row~\LLRStableMinOmegaRow{} it is about \LLRStableMinOmega{}, placing a pair of unit multipliers within $10^{-26}$ of $+1$. The catalogue verifier uses \LLRBitsMin{} to \LLRBitsMax{} fractional bits (Methods~\ref{sec:m-llre}). Figure~\ref{fig:llre} shows the two distributions, and Table~\ref{tab:llre} gives the individual verdicts.

\paragraph{Twelve candidate choreographies.}
Of the 21 equal-mass choreographies listed by Li and Liao, 12 carry the stable flag. For these twelve we also check the cyclic return at $T/3$ without a spatial rotation. Eight are unstable, namely rows 264, 524, 941, 1114, 1172, 1265, 1488 and 1497. At row~1172 the expanding multiplier exceeds one by approximately $6.95\times10^{-13}$, giving an $e$-folding time of about $1.44\times10^{12}$ periods. The remaining four appear in Section~\ref{sec:choreographies}.

\paragraph{A case study of row~1497.}
This row illustrates two separate issues in the interpretation of a numerical return. One must first determine the least labelled period and then resolve an expanding multiplier close to one. We obtain an independent enclosure using the symmetry of a choreographic arc.

\begin{proposition}[Orbit \RRow{} is unstable]\label{prop:1497}
Row $O_{\RRow}(1.0)$ of the equal-mass table of Li and Liao, with printed period $\RPrintedTFull$, is flagged as linearly stable. There is a periodic solution of the catalogue form whose parameters $(z_0,v_x,v_y,v_z)$ differ from the printed ones by less than $\RParamDiff$. It is a collision-free spatial choreography with least period $T_*\approx\RPeriodTight$, where $|2T_*-\RPrintedTFull|<\RPeriodDiff$, and its reduced return map has a real eigenvalue $\lambda$ with
\[
\RLo<\lambda<\RHi .
\]
In particular the orbit is linearly unstable, and unstable in the sense of Lyapunov.
\end{proposition}

The printed period is twice the least period, up to $\RPeriodDiff$. A real multiplier larger than one gives instability both for the least period and for its double, and the printed data show it as well: a high-precision floating-point integration from the printed numbers over the printed period returns to within $\RLitRet$, and its fixed-time derivative has the real eigenvalue $\RLitEig$, close to $\lambda^2$. The instability is weak, with $\lambda-1\approx\RExcess$, a delicate case for any numerical classification (Section~\ref{sec:si-1497}).

The proof in Section~\ref{sec:si-1497} uses a reversing symmetry at $T/6$ to obtain a cyclic return at $T/3$. Cubing the derivative of the relabelled third-period map gives the full monodromy. A second computation uses the full-period shooting code. The two proofs agree on the instability despite their different choices of coordinates and normalisation.
\FloatBarrier

\subsection{Accumulation by long-period orbits}\label{sec:longperiod}

The same equal-mass problem has further solutions arbitrarily close to the catalogue orbits. The construction varies a rotation angle while keeping the masses fixed~\cite{markellos1980three,meyer1999periodic,wulff2002hamiltonian,chenciner2009unchained}. It uses the shooting Jacobian and the reduced spectrum alone.

\begin{corollary}[Infinitely many linearly stable spatial orbits]\label{cor:continuation}
For each of the 154 solutions in Theorem~\ref{thm:linear}, there is a sequence of pairwise inequivalent, linearly stable spatial periodic solutions whose initial states converge to an initial state of that solution. The members of the sequence are collision-free and have nonzero angular momentum. Their least periods and their invariants $K$ tend to infinity.
\end{corollary}

\begin{proof}
Section~\ref{sec:si-continuation} proves the result for the original census. We give the corresponding construction for the remaining representatives, using the strict shooting inclusion at the least half-period in Methods~\ref{sec:m-llre}. Write $x(p)$ for the catalogue state with $p=(z_0,v_x,v_y,v_z)$ and $a=J(x(p))/|J(x(p))|$. The spatial part of $\mathcal R$ is the half-turn $D$ about the $z$-axis. Since $\mathcal R x=x$ and $J(\mathcal R x)=-D J(x)$, we have $Da=-a$. Consequently $\mathcal R R_a(u)=R_a(-u)\mathcal R$.

For a rotation of $s$ turns, write $y=\Phi_\tau x(p)$ and $z=R_a(-\pi s)y$, with angles in radians. Let $\Pi$ select the five residuals used at this row. Solve
\[
 G_s(p,\tau)=\Pi(z-\mathcal R z)=0 .
\]
At $s=0$ this is the original system at $\tau=T/2$. For row~254 we use the least period of Table~\ref{tab:llre}, approximately $43.81078908$, half the published period. The strict inclusion of Section~\ref{sec:results} makes $D_{(p,\tau)}G_0$ invertible. The analytic implicit function theorem gives $p(s),\tau(s)$. Rotation about $J$ preserves $J_z=0$, so the identity recovering the sixth residual still applies to $z$ and its nonzero coefficient stays nonzero by continuity. Thus $\mathcal R z=z$, whence $y=R_a(2\pi s)\mathcal R y$. Flow equivariance and reversibility give
\[
 \Phi_{2\tau}x=\Phi_\tau y
 =R_a(2\pi s)\mathcal R\Phi_{-\tau}y
 =R_a(2\pi s)x .
\]
This supplies the analytic relative returns used in Section~\ref{sec:si-continuation}. The reduced multipliers are simple, nonreal and unimodular at $s=0$ by Theorem~\ref{thm:ll}. The same least-period and phase arguments there select rational $s=k/q\to0$ for which $2q\tau(s)$ is the least period and the powered multipliers remain simple. Spatiality and collision clearance persist on the first arc and all its rotated copies. Since $K/q^2$ tends to the positive invariant of the original orbit, a subsequence has pairwise distinct $K$.
\end{proof}

\section{KAM stability and inertial choreographies}\label{sec:kam-results}

\subsection{Invariant tori near the 154 orbits}

For the 154 linearly stable orbits of Theorem~\ref{thm:linear} we verify the two additional inequalities in Lemma~\ref{lem:kam}. Thus every orbit in Table~\ref{tab:census} is KAM stable.

\begin{theorem}[KAM stability of 154 spatial periodic orbits]\label{thm:kam}
For each of the 154 orbits of Theorem~\ref{thm:linear} listed in Table~\ref{tab:kam}, the reduced fixed point $x_0$ is accumulated by invariant Lagrangian three-tori on which $P$ is conjugate to translation by a Diophantine rotation vector. Their union has positive measure in every neighbourhood of $x_0$ and Lebesgue density one at $x_0$. On the level $\{H=H_0,\ J=J_0\}$, the motions on the reconstructed flow-invariant tori have positive measure and density one at every point of the periodic orbit.
\end{theorem}

\paragraph{Verification of the hypotheses.}
Define the fourth-order nonresonance margin and the twist determinant by
\[
 \Delta_4=\min_{k\in\Z^3,\ 0<|k|_1\le4}\dist(k\cdot\omega,\Z),
 \qquad D_\tau=\det\tau .
\]
For each orbit we enclose the three full-period rotation numbers, bound $\Delta_4$ from below by interval evaluation of every integer combination in the minimum, and enclose $D_\tau$ by interval arithmetic. In the normalisation of the individual certificates, the bounds for all 154 representatives are
\[
 \Delta_4>5.29\times10^{-28},\qquad |D_\tau|>1.30\times10^{-3}.
\]
The smallest certified lower bounds occur at Li--Liao row~560 and row~4, respectively. The magnitude of $D_\tau$ depends on the units, whereas its nonvanishing is the criterion used here.

The calculation uses either a symmetry arc or the entire labelled period, with the terminal relabelling undone when required. The reduced map is formed on six-dimensional sections. For ill-conditioned products we propagate the derivative in moving bases, enclosing the change of basis at every junction. As a check on the normal-form calculation, a separate rational computation reads the exported cubic jets and tests consistency of the rotation numbers and twist entries. Direct interval evaluation also checks the determinant and the nonresonance inequalities. These checks share the input jets. Section~\ref{sec:verification} gives the scope and results of the independent checks.

\begin{proof}[Proof of Theorem~\ref{thm:kam}]
Theorem~\ref{thm:linear}(iii) gives hypothesis (a) of Lemma~\ref{lem:kam} for every representative under consideration. The strict bounds above give (b) and (c). Apply the lemma to the reduced return map and then Lemma~\ref{lem:reduction}(iv) with Diophantine exponent $\nu=5$ and smoothness $\ell=12$ to reconstruct the flow.
\end{proof}

\subsection{Quasi-periodic motion in the full phase space}

The density statement refers to perturbations preserving both energy and angular momentum. In a shrinking neighbourhood on that level, the proportion of initial conditions giving quasi-periodic motion close to the orbit, up to rotation about $J$, tends to one. The conclusion allows exceptional trajectories and does not imply Lyapunov stability. Varying the conserved quantities gives a different measure statement.

\begin{corollary}[Positive measure in phase space]\label{cor:fullkam}
For each of the 154 orbits of Theorem~\ref{thm:kam}, every neighbourhood of the orbit in the twelve-dimensional phase space contains a set of positive Lebesgue measure made of motions that lie on invariant five-dimensional tori and are quasi-periodic for all time. The same holds inside the energy surface $\{H=H_0\}$, with respect to its eleven-dimensional measure.
\end{corollary}

The strict hypotheses of Lemma~\ref{lem:kam} persist on nearby levels, where the fixed point corresponds to a relative periodic orbit. Section~\ref{sec:si-reduction} proves measurability of the union of tori and integrates over these levels. The resulting positive-measure statement concerns the twelve-dimensional phase space after removal of the centre-of-mass motion.

\subsection{Five inertial choreographies}\label{sec:choreographies}

Entry~5 and rows $O_{231}$, $O_{574}$, $O_{1062}$ and $O_{1414}$ satisfy an additional exact identity. For a suitable cyclic permutation $\mathcal C$,
\[
 \Phi_{T/3}(x_0)=\mathcal C x_0,\qquad \mathcal C^3=I .
\]
No rotation of space appears in this return. Uniqueness and permutation equivariance of the flow propagate the identity to every phase, giving three copies of one closed trajectory separated by $T/3$. For a sixth-period symmetry involving a half-turn and a cyclic permutation, applying the symmetry twice cancels the rotation. Alternatively one can close a third-period shooting arc by the inverse permutation directly. The five orbits satisfy the same full-period KAM criterion as the other certified representatives. The unstable choreography of Proposition~\ref{prop:1497} shows why the cyclic identity alone cannot decide stability.

\section{Persistence of linear stability under unequal masses}\label{sec:mass}

\subsection{Explicit domains for 48 of the orbits}

We now allow the masses to vary for 48 of the 154 orbits in Theorem~\ref{thm:kam}. Table~\ref{tab:census} identifies these orbits, including rows~3 and~9 of Li and Liao. We ask how far a periodic solution can be continued while its six reduced multipliers remain simple and unimodular. The domains below certify linear stability throughout. KAM stability persists locally by openness (Remark~\ref{rem:masskam}), but the size of that neighbourhood is not specified.

Let the bodies carry masses $m_1,m_2,m_3>0$. The equations of motion, the energy and the angular momentum now carry the masses (Methods~\ref{sec:m-mass}), and Definition~\ref{def:reduced} applies verbatim: the reduced return map acts on a six-dimensional symplectic section of the level set of $H$ and $J$, and linear stability means six simple reduced multipliers of modulus one. Multiplying all masses by $c>0$ and all positions and velocities by $c^{1/3}$ maps solutions to solutions with the same period and the same multipliers, so we fix $m_1=1$. We use Newtonian scaling to fix the period of every orbit of a family to that of its equal-mass orbit.

\begin{theorem}[Linear stability under mass variations for 48 orbits]\label{thm:mass}
For each of the 48 orbits marked for mass continuation in Table~\ref{tab:census}, there are an explicit closed interval $I\ni1$ and an explicit radius $r>0$, with endpoints and radius in $2^{-40}\Z$, listed rounded inward in Table~\ref{tab:mass} and, to nine decimals, in Table~\ref{tab:massfull}, with the following properties on the set of mass triples
\[
\mathcal M=\{(1,1,m_3):\ m_3\in I\}\ \cup\ \{(1,m_2,m_3):\ |m_2-1|\le r,\ |m_3-1|\le r\}.
\]
\begin{enumerate}[label=\textup{(\roman*)}]
\item There is a continuous family of periodic solutions, one for each $m\in\mathcal M$, that at $m=(1,1,1)$ is the corresponding equal-mass orbit. Near each of its members the family is locally unique, up to time shifts, rotations and scaling.
\item Every orbit of the family is collision-free, has nonzero angular momentum, is genuinely spatial, has the period of the family as its least period, and is linearly stable: its six reduced multipliers are simple and of modulus one.
\item For \MassBracketDirs{} of the \MassDirs{} ends of the intervals $I$, and for every square, Table~\ref{tab:massfull} gives an excluded value beyond it: every continuous family of periodic solutions through the corresponding equal-mass orbit over the closed segment, or the closed square, that reaches it has a member at which two reduced multipliers coincide or one leaves the unit circle. Each certified reach, $|m_3-1|$ at an end of $I$ or $r$, is at least \MassBracketPct{} percent of the excluded one.
\end{enumerate}
In particular, orbit~\MassUpEntry{} is linearly stable for $\MassUpLo\le m_3\le\MassUpHi$, orbit~\MassSqEntry{} for $\MassSqLo\le m_3\le\MassSqHi$ and for all $|m_2-1|,|m_3-1|\le\MassSqR$, and orbit~\MassDownEntry{} for $\MassDownLo\le m_3\le\MassDownHi$.
\end{theorem}

\begin{table}[t]
\centering
\footnotesize
\setlength{\tabcolsep}{4.2pt}
\begin{tabular}{@{}rrrrcrrrr@{}}
\toprule
Entry & $m_3$ from & $m_3$ to & $r$ && Entry & $m_3$ from & $m_3$ to & $r$ \\
\cmidrule(r){1-4}\cmidrule(l){6-9}
1 & $0.998801$ & $1.000574$ & $0.000388$ && 25 & $0.999299$ & $1.002007$ & $0.000468$ \\
2 & $0.997915$ & $1.000858$ & $0.000583$ && 26 & $0.965423$ & $1.064955$ & $0.020958$ \\
3 & $0.997646$ & $1.001488$ & $0.000984$ && 27 & $0.999029$ & $1.001220$ & $0.000813$ \\
4 & $0.996840$ & $1.001306$ & $0.000888$ && 28 & $0.907708$ & $1.083765$ & $0.040095$ \\
\textbf{5} & $0.998157$ & $1.002363$ & $0.001130$ && 29 & $0.861773$ & $1.024053$ & $0.015852$ \\
6 & $0.998390$ & $1.004519$ & $0.000613$ && 30 & $0.996324$ & $1.003997$ & $0.003006$ \\
7 & $0.969328$ & $1.032609$ & $0.015733$ && 31 & $0.936886$ & $1.037934$ & $0.015693$ \\
8 & $0.998213$ & $1.000567$ & $0.000361$ && 32 & $0.954717$ & $1.013453$ & $0.006694$ \\
9 & $0.816676$ & $1.036698$ & $0.020390$ && 33 & $0.984945$ & $1.012617$ & $0.006866$ \\
10 & $0.990640$ & $1.009777$ & $0.009136$ && 34 & $0.980683$ & $1.018037$ & $0.007078$ \\
11 & $0.980786$ & $1.005669$ & $0.005560$ && 35 & $0.990513$ & $1.068030$ & $0.003761$ \\
12 & $0.993273$ & $1.008486$ & $0.004136$ && 36 & $0.994537$ & $1.051252$ & $0.003644$ \\
13 & $0.986732$ & $1.033153$ & $0.006742$ && 37 & $0.901784$ & $1.002587$ & $0.002539$ \\
14 & $0.999539$ & $1.000201$ & $0.000102$ && 38 & $0.908770$ & $1.077124$ & $0.010998$ \\
15 & $0.944030$ & $1.071350$ & $0.029780$ && 39 & $0.911942$ & $1.014131$ & $0.007268$ \\
16 & $0.963435$ & $1.063106$ & $0.036525$ && 40 & $0.907606$ & $1.247031$ & $0.050193$ \\
17 & $0.981002$ & $1.029717$ & $0.006379$ && 41 & $0.840353$ & $1.036374$ & $0.011858$ \\
18 & $0.959050$ & $1.048802$ & $0.022296$ && 42 & $0.956802$ & $1.006573$ & $0.002494$ \\
19 & $0.888380$ & $1.100876$ & $0.077547$ && 43 & $0.998916$ & $1.005606$ & $0.001031$ \\
20 & $0.741041$ & $1.017984$ & $0.006312$ && 44 & $0.829909$ & $1.171258$ & $0.083980$ \\
21 & $0.961332$ & $1.000188$ & $0.000125$ && 45 & $0.997964$ & $1.002005$ & $0.001963$ \\
22 & $0.997620$ & $1.011329$ & $0.001474$ && 46 & $0.941185$ & $1.013802$ & $0.006485$ \\
23 & $0.960437$ & $1.050382$ & $0.026852$ && 47 & $0.992639$ & $1.930000$ & $0.005854$ \\
24 & $0.998865$ & $1.001377$ & $0.000572$ && 48 & $0.998276$ & $1.014014$ & $0.000649$ \\
 
\bottomrule
\end{tabular}
\caption{\textbf{Certified intervals of Theorem~\ref{thm:mass}.} With $m_1=m_2=1$, each orbit is linearly stable for all $m_3$ in the closed interval from the first to the second value; with $m_1=1$, for all $|m_2-1|,|m_3-1|\le r$. Entries as in Table~\ref{tab:census}; entry~5 is in bold. Endpoints are rounded into the certified sets; nine-decimal values, the excluded values and their witnesses are in Table~\ref{tab:massfull}.}
\label{tab:mass}
\end{table}

\subsection{Sensitivity to independent mass changes}

The interval and the square measure different responses. The interval follows one mass with the other two equal. The square allows both mass ratios to vary simultaneously, including changes in opposite directions. In particular, entry~47 reaches $m_3=1.93$ with $m_1=m_2=1$, whereas entry~44 accommodates independent changes of more than $8\%$ in both mass ratios.

\begin{figure}[t]
\centering
\includegraphics[width=0.96\textwidth]{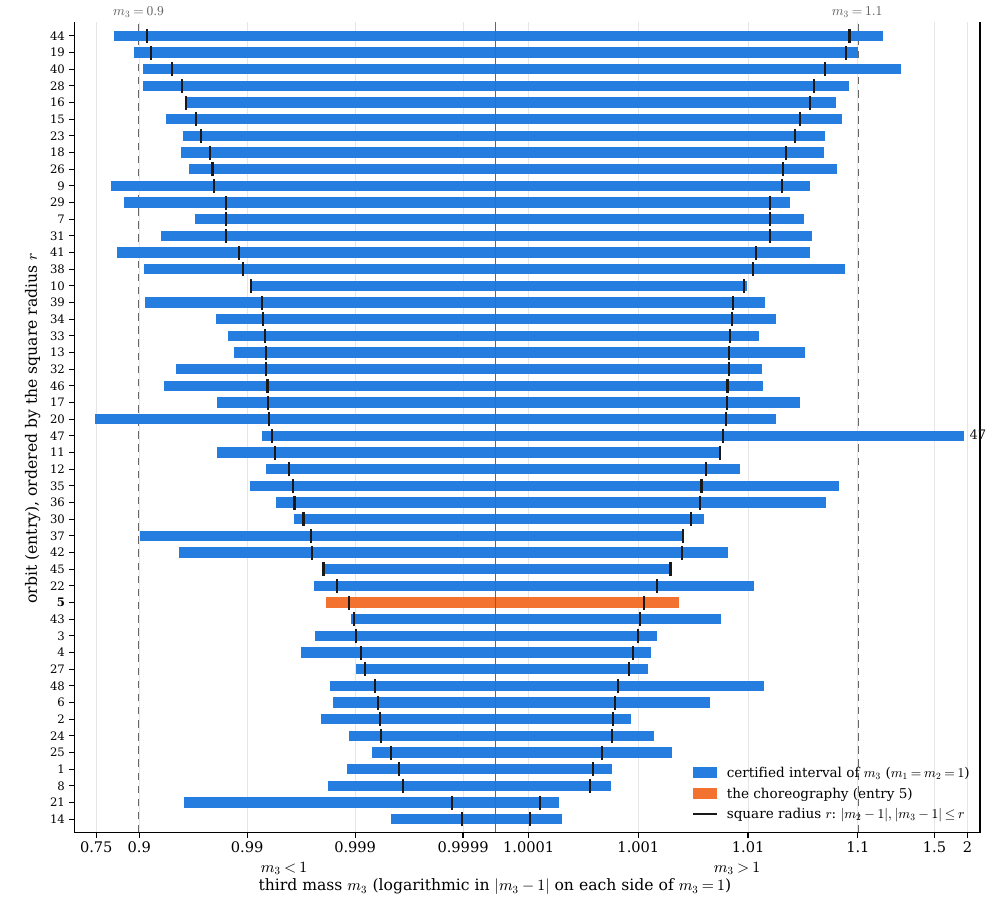}
\caption{\textbf{The certified intervals of Theorem~\ref{thm:mass}.} For each of the 48 selected orbits, the bar covers the certified interval of the third mass $m_3$ with $m_1=m_2=1$, drawn on a logarithmic scale in $|m_3-1|$ on each side of $m_3=1$; the black ticks mark $1\pm r$, the extent of the certified square $|m_2-1|,|m_3-1|\le r$. Rows are ordered by $r$. Orange: the choreography, entry~\ChorEntry{}. Dashed lines: $m_3=0.9$ and $m_3=1.1$, two of the mass values of the spatial catalogue of Li and Liao~\cite{li2026discovery}. Orbit~\MassUpEntry{} reaches $m_3=\MassUpHi$. A bar ends where the certificate ends; it does not mark a loss of stability. Beyond \MassBracketDirs{} of the \MassDirs{} ends an obstruction to continuing with simple multipliers of modulus one is certified (Theorem~\ref{thm:mass}(iii)); beyond the upper end of orbit~\MassUpEntry{}, marked by an arrow, none is certified.}
\label{fig:mass}
\end{figure}

The \NumOrbits{} intervals and squares span almost four orders of magnitude (Figure~\ref{fig:mass}). Every one of these 48 orbits survives independent changes of $m_2$ and $m_3$ by $\MassSqMinR$ (the smallest radius, entry~\MassSqMinEntry{}), \MassSqTenthPct{} survive changes by $0.1$ percent, \MassSqOnePct{} by $1$ percent, and orbits \MassSqEntry{}, \MassSqSecond{} and~\MassSqThird{} by more than $5$ percent. Along the third mass, \MassBelowNinety{} orbits reach $m_3=0.9$ or below, \MassAboveEleven{} reach $m_3=1.1$ or above, and orbits~\MassCoverA{} and~\MassCoverB{} cover the whole range from $0.9$ to $1.1$; orbit~\MassUpEntry{} stays linearly stable for all $m_3$ up to \MassUpHi{}, almost twice the other masses. Since a common factor in the masses changes nothing, a square of radius $r$ also covers every mass triple whose largest and smallest masses have ratio at most $1+r$: orbit~\MassSqEntry{} is linearly stable for every triple with $m_{\max}/m_{\min}\le\MassSqRatio$, that is, with all three masses within \MassSqDelta{} percent of a common value.

The four orbits numerically associated with the $\Gamma_2$ family of rotating figure eights, entries \GammaTwoChain{} in order of increasing scale-invariant angular momentum $L=\sqrt{-H}\,|J|$ (from $0.23$ to $0.33$), show how robustness grows away from the planar figure eight. Their certified squares grow with $L$, from $r=0.00039$ to $r=0.00098$, and their intervals in $m_3$ have widths between $0.0018$ and $0.0045$, between about $180$ and $450$ times the width of about $10^{-5}$ of the mass range in which the planar figure eight is stable~\cite{simo2002dynamical,galan2002stability}. The widths do not grow monotonically with $L$: the third orbit of the chain has the widest interval.

\paragraph{Uniform verification.}

Theorem~\ref{thm:mass} is proved by a parameter-dependent verifier, which treats the masses as variables. Each interval and square is covered by finitely many closed cells with vertices on the grid $2^{-40}\Z$; the main chart, including the seed computations and the cells beyond the certified ends, has \MassCells{} cells. On each cell the verifier represents the shooting nodes, the linearised flow and the integrals by polynomials in the mass parameters and in time, bounds every residual and truncation explicitly, and proves a Newton contraction that holds at every point of the cell; each mass in the cell therefore carries a unique periodic orbit in an explicit tube, closed by conservation of energy and angular momentum as before. A moving frame made of the flow, rotation and scaling generators and three approximate mode pairs isolates the reduced spectrum: a positive-vector inequality confines the six reduced multipliers to six disjoint angular sectors, uniformly on the cell, and symplecticity puts each of them on the unit circle; on the \MassMethodRev{} orbits with a reversing symmetry a sign test on a real cubic plays this role. Neighbouring cells meet at parameter points where the two enclosed orbits are proved to coincide (\MassJoins{} junctions), and the cell at the equal-mass point contains the corresponding equal-mass orbit, so the cells assemble into one continuous family through the corresponding equal-mass orbit. The excluded values of Theorem~\ref{thm:mass}(iii) come from the same estimates carried past the certified end (Methods~\ref{sec:m-mass}).

\subsection{Limits of the certified domains}

A collision of multipliers ends the interval on which our definition of linear stability applies. Determining whether the multipliers subsequently leave the unit circle is a separate question. The bounds below concern the first obstruction along the specified branch and directions.

At the \MassBracketDirs{} bracketed ends of the intervals the excluding witness lies within \MassBracketGap{} percent beyond the certified end. On the continued branch two reduced multipliers meet on the unit circle, as two pairs coinciding or a pair reaching $+1$ or $-1$ (\MassWitCollide{} ends), or a multiplier leaves the unit circle (\MassWitOff{} ends); at the other \MassWitProj{} ends, necessary conditions for a branch with simple unimodular multipliers, enclosed on a projected arc, rule out such a branch at the excluded value. In \MassAxisDirs{} directions, on \MassAxisEntries{} orbits, a further computation locates the first collision itself, in an interval of width below $\MassAxisMaxWidth$, and below $10^{-15}$ in \MassAxisNarrow{} of them. In every one of these directions two reduced multipliers meet on the unit circle: a pair reaches $+1$ in \MassAxisPlus{} cases and $-1$ in \MassAxisMinus{}, and two pairs coincide in \MassAxisPairs{} (Table~\ref{tab:massaxis}). For the choreography the first collision is also located on the square and with all three masses free.

\begin{proposition}[First multiplier collision for entry 13]\label{prop:chor}
Let $m_1=m_2=1$ and follow the choreography, entry~\ChorEntry{}, along the family of Theorem~\ref{thm:mass} as $m_3$ decreases from $1$. There is a mass $m_3^*$ with
\[
\MassChorStarLo<m_3^*<\MassChorStarHi
\]
such that the family extends to $m_3^*\le m_3\le1$, its six reduced multipliers are simple and of modulus one for $m_3^*<m_3\le1$, and at $m_3=m_3^*$ two pairs of them coincide on the unit circle. The supremum $r^*$ of the radii of squares $|m_2-1|,|m_3-1|\le r$ on which the family has simple multipliers of modulus one satisfies
\[
\MassChorRStarLo<r^*<\MassChorRStarHi ,
\]
every closed square of radius $r<r^*$ carries such a family, and on the square of radius $r^*$ the first collision occurs at the corners $(m_2,m_3)=(1\pm r^*,1\mp r^*)$. With all three masses free, the family extends, with six simple reduced multipliers of modulus one, to every mass triple with $m_{\max}/m_{\min}<1/m_3^*$, and on the set $m_{\max}/m_{\min}=1/m_3^*$ the collision occurs where two masses are equal and the third is lighter.
\end{proposition}

The collision has a transparent mechanism. The choreography and its continuation return to their initial state after half a period up to a half-turn about the angular momentum, so the reduced return map is the square of a half-period map $Q$. Along the whole family the six multipliers of $Q$ stay simple on the unit circle; at $m_3^*$ two of them, $u_1$ and $u_2$, satisfy $u_1^2=\bar u_2^{\,2}$, so the multipliers of $Q^2$ collide while those of $Q$ remain apart. The two colliding pairs therefore pass through each other on the unit circle: at $m_3^*$ the linearised reduced return map is diagonalisable with all six multipliers of modulus one, and slightly below $m_3^*$ its multipliers are simple again (Section~\ref{sec:si-mass}). The half-period symmetry therefore allows a crossing without exponential instability. The assignment of opposite Krein signs to the colliding pairs comes from floating-point continuation (Section~\ref{sec:verification}). Like the planar figure eight, whose stability survives mass changes of order $10^{-5}$~\cite{simo2002dynamical,galan2002stability}, the spatial choreography is a delicate object: its multipliers collide once $m_3$ decreases by \MassChorDownPct{} percent, or once $m_2$ and $m_3$ move in opposite directions by \MassChorRPct{} percent each. With all three masses free, its family stays linearly stable while every mass differs from a common value by less than the fraction $(1-m_3^*)/(1+m_3^*)$, about \MassChorDeltaPct{} percent, and this bound is sharp. Several other orbits are far more robust (Table~\ref{tab:mass}).

\FloatBarrier

\section{Relation to prior work}\label{sec:prior}

Kapela and Sim\'o proved KAM stability for the planar figure eight and two planar rotating eights~\cite{kapela2017rigorous}. In the spatial problem, earlier work established the existence of families of periodic orbits~\cite{arioli2006new,calleja2026lagrange} and investigated their stability numerically~\cite{chenciner2005rotating,li2026discovery}. Be\v{s}evi\'c derived a KAM criterion for a spatial equal-mass candidate conditional on numerical enclosures~\cite{besevic2026local}.

Here we certify the orbit and the enclosures needed for the stability proof together. The spatial reduction leaves three pairs of nontrivial multipliers and a $3\times3$ twist matrix. Theorem~\ref{thm:kam} verifies the KAM hypotheses for all 154 orbits. For 48 of these, Theorem~\ref{thm:mass} also certifies linear stability over explicit domains of two independently varying mass ratios. Section~\ref{sec:si-search} compares these results with earlier work and describes the literature search.

\section{Outlook}\label{sec:outlook}

Theorem~\ref{thm:linear} establishes the linear stability of 154 spatial orbits, and Theorems~\ref{thm:linear} and~\ref{thm:kam} establish, for all 154 of them, the two standard forms of stability of an elliptic periodic orbit in more than two degrees of freedom: spectral stability of the reduced return map, and accumulation by invariant tori filling most of every sufficiently small neighbourhood within the level set. Theorem~\ref{thm:mass} carries the linear stability of 48 of these 154 orbits to explicit ranges of unequal masses. These results open several directions. The tori of Theorem~\ref{thm:kam} invite explicit radii, and Corollary~\ref{cor:fullkam} invites a quantitative form, with an explicit lower bound on the measure of the quasi-periodic motions in a given neighbourhood of the orbit and an explicit range of masses in Remark~\ref{rem:masskam}. The normal-form computation behind Theorem~\ref{thm:kam} can be extended to individual members of the infinite families of Corollary~\ref{cor:continuation} and of the families of Theorem~\ref{thm:mass}. The methods of Theorem~\ref{thm:mass} can likewise be extended to the remaining 106 linearly stable orbits, to all three masses at once and to the boundaries of the stability regions themselves: the collisions located in Table~\ref{tab:massaxis} are natural starting points for a rigorous bifurcation analysis of the kind carried out numerically for the figure eight~\cite{galan2002stability,doedel2003computation}. Theorem~\ref{thm:ll} shows that the stability flags of a numerical catalogue can be decided rigorously and in bulk, and that many orbits classified as stable lie extremely close to the boundary of stability; the unequal-mass tables of the same catalogue and the planar catalogues are natural next targets. Orbit~\MassUpEntry{} stays linearly stable up to $m_3=\MassUpHi$ with no obstruction certified beyond, and following it further towards a dominant third mass would connect the equal-mass problem with the regime of one heavy body and two lighter companions. Lyapunov stability, which in this dimension is decided by the full nonlinear map beyond any finite-order normal form~\cite{douady1988stabilite,fayad2023lyapunov}, is the natural next question.

\section*{Methods}
\addcontentsline{toc}{section}{Methods}
\renewcommand{\thesubsection}{M\arabic{subsection}}

Table~\ref{tab:census} identifies all 154 linearly stable orbits. We used full-period multiple shooting for the 48 with mass continuation (Methods~\ref{sec:m-certificates}--\ref{sec:m-spectrum}) and reversible shooting for the 185 catalogue rows (Methods~\ref{sec:m-llre}). Two solutions have both certificates. Methods~\ref{sec:m-kam} describes the KAM calculations for the 154 orbits in Table~\ref{tab:kam}.
\setcounter{subsection}{0}

\subsection{Coordinates, integrals and invariants}\label{sec:m-coords}
We use the relative coordinates and the functions $H$, $J$ of~\eqref{eq:HJ}. The relative accelerations are $\ddot q_1=f_{12}-2f_1-f_2$ and $\ddot q_2=-f_{12}-f_1-2f_2$ with $f_{12}=(q_2-q_1)/|q_2-q_1|^3$, $f_1=q_1/|q_1|^3$ and $f_2=q_2/|q_2|^3$; the barycentric positions are $r_3=-(q_1+q_2)/3$, $r_i=r_3+q_i$. Under the Newtonian scaling $(q,w,t)\mapsto(\lambda q,\lambda^{-1/2}w,\lambda^{3/2}t)$ the energy scales by $\lambda^{-1}$, the angular momentum by $\lambda^{1/2}$ and periods by $\lambda^{3/2}$, so $K=T^2(-H)^3$ and $L=\sqrt{-H}\,|J|$ are invariant; both are also invariant under rotations, reflections, relabelling, time shifts and time reversal.

\subsection{Certificates}\label{sec:m-certificates}
The full-period certificates contain \NodesTotal{} shooting nodes in total, ranging from \NodesMin{} to \NodesMax{} per orbit.

A certificate lists, in integer units of $2^{-\CertUnitExp}$, the centres of $n$ shooting nodes ($n$ even), a mean segment duration $h$, positive weights $\varpi_i$ in units of $2^{-\WeightUnitExp}$, each half of the list summing to $n/2$, so that segment $i$ lasts $h\varpi_i$ and $T=nh$, the indices of seven free coordinates at the first node (the other five are fixed, which selects a phase, an orientation and a scale), the indices of eight closing coordinates, $12n-4$ box radii, a Taylor order for the box integrator (between \CapdOrderMin{} and \CapdOrderMax{} in our certificates), and two cuts in $(-2,2)$ for the spectral test. The candidates were located numerically by continuing, in the angle of rotation, orbits that return after a short arc up to a rotation (possibly composed with the central inversion) and a relabelling of the bodies; the continuations started from rows of the table of Li and Liao, from near-planar figure-eight motions and from random samples, and a rational angle gives an orbit that closes in the inertial frame. Floating-point computations propose all candidate data; every conclusion rests on strict inequalities checked with outward rounding.

\subsection{Validated integration, shooting and closure}\label{sec:m-shooting}
At the node centres the checker encloses the flow with a degree-\CentreDegree{} Taylor expansion, a Picard tube and an outward-rounded remainder; over the boxes it computes the flow, its first derivative and collision clearance with CAPD~\CapdVersion{}. With $F$ the vector of shooting residuals ($12(n-1)$ node equations and $8$ closing equations), $b$ the centre, $r$ the radii, $X_b=b+[-r,r]$ and $C$ a dyadic approximate inverse of $DF(b)$, it verifies
\begin{equation}\label{eq:krawczyk}
|C\,F(b)|+|I-C\,DF(X_b)|\,r<r
\end{equation}
componentwise, with absolute values of interval objects bounded entrywise. Then $z\mapsto z-CF(z)$ maps $X_b$ into its interior and is a contraction in the weighted maximum norm, so $F$ has a unique zero in $X_b$. At this zero the endpoint $y$ of the last segment and the initial point $x_0$ agree in the eight closing coordinates, and $B=(H,J)$ satisfies $0=B(y)-B(x_0)=\int_0^1DB(x_0+s(y-x_0))\,\dd s\,(y-x_0)$, in which the eight closing coordinates contribute nothing and the four omitted columns remain; their mean lies in an interval matrix certified invertible on the hull of the two enclosures, so $y=x_0$.

\subsection{Geometric witnesses}\label{sec:m-geometry}
Positive lower bounds for the three squared mutual distances on every validated step give collision clearance. For the least period: while the initial tubes still meet the starting box, a common velocity component keeps a strict sign, and all later tubes up to $T/2$ are disjoint from it; a shorter period would produce a return in $(0,T/2]$. A strictly nonzero triple product of enclosed barycentric position vectors at different times excludes motion in a fixed plane, and a normalised squared distance $|r_i-r_j|^2/\sum_{k<l}|r_k-r_l|^2$ that takes two strictly different values excludes homographic motion. The second implementation obtains the bounds quoted in Section~\ref{sec:verification}.

\subsection{Reduced spectrum}\label{sec:m-spectrum}
The six-dimensional quotient $W/\Span\{X(x_0),\xi_a(x_0)\}$ is represented in coordinates obtained by eliminating four coordinates through an invertible minor of $DB$ and two more through an invertible minor of the null directions; the product of the segment derivatives in these charts encloses $A$. For the cubic test the traces of $A$, $A^2$ and $A^3$ are enclosed and~\eqref{eq:cubic} is evaluated at $-2$, at the two cuts and at $2$. For the disc test, a numerical eigenbasis and its enclosed inverse transform $A$, the six Gershgorin discs are shown pairwise disjoint and disjoint from the real axis, and the image of each disc under $\lambda\mapsto1/\bar\lambda$ is shown disjoint from all other discs, which forces each eigenvalue onto the unit circle. The replays recorded both tests on every orbit with mass continuation.

\subsection{Distinctness}\label{sec:m-distinct}
\emph{Full catalogue.} We retain the 46 orbits outside the published table, allowing one unit in the last digit of the archived full-period $K$ values on either side. For the other 108 orbits we use the stable rows of Table~\ref{tab:llre} with one representative of the mirror pair. At the catalogue section,
\[
-H=\tfrac12+2(1+z_0^2)^{-1/2}-3v_x^2-3v_y^2-v_z^2 .
\]
We apply the parameter and period bounds of Theorem~\ref{thm:ll}, halving the enclosed printed period for row~254. Rational bounds on the square root give disjoint intervals $[K_j^-,K_j^+]$ in increasing order. The script \texttt{checks/check\_range.py} verifies $K_{j+1}^->(1+1.5\times10^{-8})K_j^+$ for every adjacent pair.

\emph{Tabulation.} For the 48 with mass continuation, Table~\ref{tab:census} uses the period and $K$ from the full-period replay and $H$, $|J|$ and $L$ from the second interval implementation. For the other 106 we use the bounds of Theorem~\ref{thm:ll} at the catalogue scale, with
\[
 |J|=2\sqrt{(z_0v_y)^2+(v_z-z_0v_x)^2},\qquad L=\sqrt{-H}\,|J|.
\]
The input state has zero total momentum, so translating the origin to the centre of mass leaves $J$ unchanged. We enclose each square root by integer arithmetic and retain enough decimal places that the enclosure lies within one unit of the last digit shown on either side of the displayed value. The separation comparison uses the unrounded bounds above.

\subsection{Comparison with the catalogue}\label{sec:m-catalogue}
The equal-mass table of Li and Liao~\cite{li2025initial} prints $z_0$, $v_x$, $v_y$, $v_z$ and the period to \LLDigits{} significant digits in each of its \LLEqual{} rows. We read every printed number as an interval reaching one unit of its last digit on either side, enclose $-H=\tfrac12+2(1+z_0^2)^{-1/2}-3(v_x^2+v_y^2)-v_z^2$ and $K=T^2(-H)^3$ with outward rounding, and bound the relative gap $\max(x/y,y/x)-1$ between $x=n^2K$ for one of our orbits traversed $n$ times and $y=K$ for a printed row from below by \mbox{$\max(0,\,n^2X_{\mathrm{lo}}/Y_{\mathrm{hi}}-1,\,Y_{\mathrm{lo}}/(n^2X_{\mathrm{hi}})-1)$}, where $X$ is the certified enclosure of $K$ for the orbit and $Y$ the enclosure of $K$ for the row. This bound is nonincreasing in $n$ while $n^2X_{\mathrm{hi}}<Y_{\mathrm{lo}}$ and increasing once $n^2X_{\mathrm{lo}}>Y_{\mathrm{hi}}$, so finitely many $n$ suffice for each pair. It vanishes exactly for $n=1$ and the pairs (entry~\CatEntryA, $O_{\CatRowA}(1.0)$) and (entry~\CatEntryB, $O_{\CatRowB}(1.0)$), and exceeds $\CatGapAll$ in all other cases. For these two pairs a further proof identifies the orbits: a separately certified solution of the catalogue form, whose parameters and period differ from the printed ones by less than one unit in each last printed digit, is carried by a change of scale, phase, labels and frame, and possibly a time reversal, into the shooting box of the entry, where the zero is unique. The comparison was computed in integer arithmetic during the full-period calculation and recomputed by us with exact rational arithmetic; the two computations agree on every bound and on the closest rows.

\subsection{The KAM verifier}\label{sec:m-kam}
\emph{Arithmetic.} For the 48 with mass continuation the integrator works with \KamFixBits-bit two's-complement fixed-point endpoints in units of $2^{-\KamFixUnitExp}$, exact \KamProdBits-bit products and directed rounding of every endpoint; the linear algebra and the normal form use arbitrary-size integers on a $2^{-\KamLatticeExp}$ lattice, rounded outward. The constant $\pi$ comes from Machin's formula, and arctangent, sine and cosine from Taylor series with explicit remainder bounds.

For the earlier 32 Li--Liao KAM records beyond the original 48 we use the same reduced normal form with orbit-specific integration settings. The input is a validated mesh for a symmetry arc or an entire period. If $m=1$ no shortening is used. Otherwise we undo the terminal symmetry before composing the reduced jets to obtain the full-period map. The output stores rational intervals for the three frequencies, the nine twist entries and the determinant. Section~\ref{sec:verification} describes the checks on these data. The newer multi-precision archive supplies per-row KAM certificates and standalone verifier source for all 109 stable Li--Liao rows, thereby covering the 74 additional distinct orbits beyond the earlier records.

\emph{Orbit and symmetry.} For the 48 with mass continuation the verifier re-proves each orbit from the integer certificate by a block Krawczyk argument with existence radius $2^{-\KamShootRadiusExp}$, closes it by conservation as above, and proves a symmetry relation $\Phi_{T/m}(x_0)=Gx_0$, $G=\epsilon R_a(2\pi k/m)\,\mathcal{S}$, $G^m=1$, where $\epsilon=\pm1$ and $\mathcal{S}$ is a relabelling of the bodies, which gives body $i$ the position and velocity of body $\mathcal{S}(i)$. The proof of the relation solves for a residual gauge (scale, rotation and phase) by a five-parameter Krawczyk argument and concludes by uniqueness of the shooting zero. For entry~\ChorEntry{}, $(m,k,\epsilon)=(\ChorSymM,\ChorSymK,1)$ and $\mathcal{S}$ is the cyclic permutation $(\ChorSymP)$ in one-line notation.

Table~\ref{tab:kam} gives the subdivision order $m$ used for each of the 154 orbits. For the 48 with mass continuation these orders range from $\SymMmin$ to $\SymMmax$, with central inversion ($\epsilon=-1$) in \SymInvCount{} maps.

\emph{Jets.} At each node a six-dimensional slice of the level set is parametrised by six free coordinate offsets, with the four dependent coordinates obtained by implicit differentiation of $B$ and two further coordinates fixed. Polynomial jets of degree three in the six variables (\KamJetWords{} coefficients per component) are propagated by validated Taylor steps with an $\ell^1$ majorant for all positive-degree coefficients, and at the next node the time and rotation corrections are solved order by order so that the jet lands on the next slice; conservation of $B$ and the pullback of the symplectic form are checked along the way.

\emph{Spectrum and twist.} The spectrum of the linear part is certified with~\eqref{eq:cubic}, the frequencies are obtained by validated half-angle reductions, the \KamNonresVectors{} nonresonance conditions are checked with exact integer endpoints, eigenvectors are enclosed, and their Krein signs $\sigma_j$ are certified. The homological equations through cubic order give the twist (Section~\ref{sec:si-twist}), whose determinant is evaluated in interval arithmetic and has a strict sign.

\emph{Tabulation.} We retain the verified values for the 48 with mass continuation. For the orbits beyond the original 48 we evaluate the leading principal minors of the symmetric twist matrix using rational interval arithmetic. All three minors exclude zero. The number of sign changes in the sequence starting with 1 and followed by these minors gives $n_-$. We bound $1/\|\tau^{-1}\|_\infty$ from below by dividing a lower bound for $|\det\tau|$ by an upper bound for the maximum absolute row sum of $\operatorname{adj}\tau$. The gap and inverse-norm bounds are rounded down.

\subsection{Orbit \RRow{}}\label{sec:m-1497}
The proof of Proposition~\ref{prop:1497} uses Arb balls~\cite{johansson2017arb} at \RDigits{} decimal digits, Taylor order \RStateOrder{} for the state and \RVarOrder{} for the variational equation, strict Picard tubes, and a moving linear frame to control wrapping; \RSteps{} validated steps cover half of the choreographic arc. The orbit is obtained from a reversing symmetry: a solution starting in the catalogue section that reaches the fixed set of a second reversing involution after time $b$ is a choreography with arc $2b$ and labelled period $6b$, which a separate test on the validated tubes shows to be the least period. Five residuals in five unknowns, $(z_0,v_x,v_y,v_z,b)$, are solved by a preconditioned contraction on a box of radius $10^{-\RRadiusExp}$. The monodromy is enclosed through the reversing symmetry, and the reciprocal cubic in this setting has a root above $2$ certified by strict signs (Section~\ref{sec:si-1497}).

\subsection{Recheck of the catalogue flags}\label{sec:m-llre}
\emph{Shooting.} Each row is treated in its own printed scale and section. The initial state of the catalogue form is fixed by the involution $\mathcal R$ that exchanges bodies 1 and 2, applies the half-turn about the $z$-axis and reverses the velocities; $\mathcal R$ reverses the flow. Five of the six components of $y-\mathcal Ry$, $y=\Phi_\tau(x)$, are solved for the four parameters and the half period $\tau$; the sixth follows from the identity relating the six components to $J_z$, which vanishes on the section, after a check that its coefficient is nonzero on the final box. A zero gives a solution fixed by $\mathcal R$ at times $0$ and $\tau$, hence periodic with period $2\tau$. Existence and uniqueness in a box about a proposed centre follow from a Krawczyk test with rational centres and radii. Samples of the second half of the half period are disjoint from the initial state, which proves that $2\tau$ is the least period.

\emph{Integration and arithmetic.} The flow and its derivative are enclosed by Taylor polynomials of order \LLROrderMin{} to \LLROrderMax{} on a fixed-point lattice of \LLRBitsMin{} to \LLRBitsMax{} fractional bits, built from exact 64-bit limb products with explicit truncation. The integrated defects of the differential equations, including coefficients beyond the truncation order, bound the error on each step, and a global enclosure propagates them along the half period. Nonnegative norm bounds use binary64 with a successor after every operation. Step lengths are exact multiples of the lattice unit and sum exactly to the half period.

\emph{Spectrum.} Reversibility gives the monodromy $M=\mathcal R B^{-1}\mathcal R B$ from the derivative $B$ of the half-period flow, with the inverse replaced by the symplectic adjoint. The traces of $M$, $M^2$, $M^3$ give the coefficients of the cubic $P$ whose roots are $\lambda+\lambda^{-1}$ for the six reduced multipliers, as in~\eqref{eq:cubic}. Three sign changes strictly inside $(-2,2)$ prove linear stability; a sign change outside gives a real multiplier of modulus greater than one; a negative discriminant of $P$ together with a sign change inside $(-2,2)$ gives a nonreal quartet off the unit circle. An ambiguous sign is never interpreted.

\emph{Comparisons.} The scale-invariant $K=T^2(-H)^3$ is enclosed for every row, and disjoint enclosures prove that two rows are inequivalent. A proposed coincidence is proved by transporting the certified state of one row, by a change of scale, phase, frame and labels, into the shooting box of the other, where the zero is unique. Rows \LLRMirrorA{} and \LLRMirrorB{} have overlapping $K$; an orientation test along the whole orbit excludes every proper rotation combined with a relabelling, and a transport at a quarter period identifies them by a reflection.

\emph{Cross-checks.} The two stable rows with full-period certificates and row~\RRow{} were decided by both this verifier and the full-period code: the enclosures of $K$ for rows $O_{\CatRowA}(1.0)$ and $O_{\CatRowB}(1.0)$ agree with those of entries~\CatEntryA{} and~\CatEntryB{}, and the expanding multiplier of row~\RRow{} agrees with Proposition~\ref{prop:1497}.

\subsection{Continuation in the masses}\label{sec:m-mass}
\emph{Equations.} Put $m=(1,1+a,1+b)$, keep the relative coordinates $q_i=r_i-r_3$, $w_i=\dot q_i$ of Section~\ref{sec:results}, and let $M_m$ be the symmetric matrix with
\[
(m_1+m_2+m_3)\,w^{\mathsf T}M_mw=m_1m_3|w_1|^2+m_2m_3|w_2|^2+m_1m_2|w_2-w_1|^2 .
\]
The canonical momenta are $p=M_mw$, the symplectic form is $\Omega=\sum_i\dd q_i\wedge\dd p_i$, and
\[
H=\tfrac12\,w^{\mathsf T}M_mw-\frac{m_1m_3}{|q_1|}-\frac{m_2m_3}{|q_2|}-\frac{m_1m_2}{|q_1-q_2|},\qquad J=q_1\times p_1+q_2\times p_2 ,
\]
which reduce to~\eqref{eq:HJ} for equal masses, where $M_m=M$. The relative accelerations are linear in the masses.

\emph{Cells and normalisation.} Each interval and square is covered by closed cells, segments for the intervals and rectangles for the squares, with vertices in $2^{-40}\Z$ and affine parameters in $[-1,1]$ or $[-1,1]^2$; the main chart has \MassCells{} cells, including the seed computations and the cells beyond the certified ends, and a second chart for entry~10 has \MassCellsAlt{}. The period is fixed by Newtonian scaling to that of the equal-mass orbit, and four section conditions, two linear conditions on the initial state and $J_x=J_y=0$, fix the phase, the azimuth and the axis of the angular momentum. On \MassMethodCyclic{} orbits the verifier shoots over an arc of length $T/p$ that returns to its initial state up to an orthogonal map $R$ with $R^p=I$, proved on the way, and isolates the spectrum by angular sectors; on \MassMethodTrace{} more it adds a reciprocal cubic from interval traces on the most delicate cells; and on \MassMethodRev{} orbits with a reversing symmetry it shoots over half the period between the fixed sets of the reverser and uses a cubic sign test.

\emph{Polynomial shooting.} On each cell a numerical solver proposes polynomials in the mass parameters for the shooting nodes and for a frame at each node, and polynomials in time on each step; the Taylor coefficients of the flow and of its variations follow from the recurrences for the inverse cubes of the pair distances. Every truncation and rounding error is bounded. The residual of the differential equation on each step, a Lipschitz bound $\mathrm{Lip}$ for the force on a tube around the proposal, and lower bounds for the three mutual distances turn the polynomial errors into enclosures of the true flow and its derivative, uniformly on the cell, through the factor $(1-h^2\,\mathrm{Lip}/2)^{-1}$ of a twice-integrated Gronwall estimate. The frame at a node consists of the flow vector $X$, the generator of rotations about the axis of the angular momentum and the generators of rotations about two transverse axes, the scaling generator $-\tfrac23Z=(-2q/3,w/3)$ with $Z$ as in Lemma~\ref{lem:reduction}(iii), a generalised eigenvector and three approximate mode pairs. In these coordinates a step of duration $h$ is the identity up to two shears, which add $hX$ to the scaling generator and $h$ times the axial rotation generator to the generalised eigenvector, and, at the last step, a rotation of the transverse rotation generators by the closing rotation and rotations of the mode pairs by the proposed multipliers, plus explicitly bounded errors. A preconditioned inequality $\epsilon_0+\mathcal A(r)\,r<r$ between nonnegative bounds then proves, at every mass in the cell, a unique zero of the shooting equations in an explicit tube, and conservation of $H$ and $J$ with an interval minor of their derivative closes the four omitted equations, as in Methods~\ref{sec:m-shooting}. On ordinary cyclic cells a second inequality at a larger radius, checked over $p$ copies of the mesh, gives uniqueness among all periodic solutions of the full period; an explicit condition on the initial state, or the determinant test below, does so on the other cells. Connectedness then carries the least period and the spatial character of the equal-mass orbit along the family (Section~\ref{sec:si-mass}).

\emph{Spectral test over a cell.} Removing the five exact generator columns leaves a seven-dimensional quotient on which the relative return acts with the six reduced multipliers and one eigenvalue $1$. In frame coordinates its nominal part is block diagonal with rotations $D_j$ by the proposed multipliers, and a nonnegative matrix $\Delta$ bounds the accumulated errors over the whole cell. For a prospective eigenvalue $z$ the frame recurrence gives $\dist(z,\operatorname{spec}D_j)\,g_j\le\max(1,|z|)(\Delta g)_j$, where $g_j$ bounds block $j$ of an eigenvector; a positive vector $\psi$ with
\[
\operatorname{diag}\bigl(1/(d_j\sqrt{1-d_j^2/4})\bigr)\,\Delta \psi<\psi
\]
therefore confines the eigenvalues, throughout the homotopy from zero error to $\Delta$, to disjoint sectors of chord radius $d_j$ about the nominal directions, one eigenvalue in each. Reality and symplecticity pair each eigenvalue $\lambda$ with $1/\bar\lambda$, which lies in the same sector, so all six lie on the unit circle and are simple. The verifier also proves that the $p$-th powers of the sectors stay pairwise disjoint and away from $\pm1$, which gives six simple multipliers of modulus one for the full reduced return. On reversible orbits let $U$ be the half-period derivative on the quotient, $\mathcal K$ the reverser and $C$ the negative of the block of $U^{-1}\mathcal KU$ on the three odd coordinates of $\mathcal K$; then $\det(zI-\mathcal KU^{-1}\mathcal KU)=(z-1)(2z)^3f(c)$ with $f(c)=\det(cI_3-C)$ and $c=\frac12(z+z^{-1})$, and strict signs $-,+,-,+$ of $f$ at $-1$, at two interior cuts and at $1$ give the six simple unit multipliers; a determinant test at $c=1$ extends local uniqueness from symmetric to all periodic solutions. On the most delicate cyclic cells a reciprocal cubic in $\lambda+\lambda^{-1}$, computed from interval traces of the quotient map, plays the same role, with brackets of its roots that stay disjoint after powering.

\emph{Junctions and identification.} The cells of a cover have disjoint interiors; at a parameter point of every nonempty intersection of two cells the verifier proves that the enclosure of one solution lies in the uniqueness tube of the other, so the two solutions agree on the whole intersection, which is connected. The equal-mass orbit, scaled to the common period and rotated into the section, lies in the uniqueness tube of the cell at the equal-mass point. Symmetries of the equal-mass orbit that the verifier proves at the seed, the exchange of bodies 2 and 3 and, followed by a common rescaling of the masses, the exchange of body 1 with another body, transport parts of some covers.

\emph{Excluded values.} Past the certified end the verifier continues the family on further cells with the existence and uniqueness tests of the short arc, or encloses it on a projected arc, and certifies one of four witnesses: a strict sign change of $\operatorname{Im}(u_j^p)$ or of $\operatorname{Re}(u_j^p)-\operatorname{Re}(u_k^p)$, where $u_0,u_1,u_2$ are the multipliers of the short arc in the upper half-plane in order of decreasing real part, whose zero is a repeated multiplier of the full reduced return; a multiplier of modulus larger than one, from the sector inequality on a circle $|z|=\varrho>1$ or, on reversible orbits, from a strict sign of $f$ just beyond $c=1$ or $c=-1$; a negative discriminant of the reversible cubic, or a sign change that forces the multiplier $-1$; or necessary conditions for a continuation with simple unimodular multipliers, enclosed on the projected arc, that fail at its far end. Any continuous family through the equal-mass orbit with simple unimodular multipliers agrees with the computed one wherever the latter is defined, since agreement is open by local uniqueness and closed by continuity, and beyond it satisfies the enclosed necessary conditions; so every such family ends before the excluded value (Section~\ref{sec:si-mass}).

\emph{Arithmetic.} Every bound on the proof path is produced by an interval library or by exact arithmetic. The verifier uses the binary64 intervals of CAPD~\cite{kapela2021capd} with directed rounding set and checked in every worker thread, intervals with \MassMpfrBits-bit MPFR endpoints and directed rounding wherever binary64 intervals are too wide, exact integer intervals on the lattice $2^{-110}\Z$ for the low-order Taylor coefficients on many cells, and integer or rational arithmetic for the cover, the junctions and the outputs. Proposals (approximate orbits, frames, eigenvectors from LAPACK, preconditioners and trial radii) are computed in ordinary floating point and enter only as data that the proof then validates. A separate document lists every source file of the proof path with the interval types it uses, and every routine that only proposes. Every conclusion rests on strict inequalities between these rigorous bounds.

\subsection{Figures and floating-point checks}\label{sec:m-figures}
For the figures we wrote an independent floating-point Taylor integrator of order \IntOrder{} with local tolerance $10^{-\IntTolExp}$. Starting from the certificate centres, every orbit plotted in Figures~\ref{fig:orbits} and~\ref{fig:thumbs} closes after one period to within $\ClosureMaxAll$. For panel~D we implemented the reduced return map on the section through $x_0$ given by the level set $\{H=H_0,\ J=J_0\}$ and the two hyperplanes $\langle X(x_0),x-x_0\rangle=0$ and $\langle\xi_a(x_0),x-x_0\rangle=0$, parametrised by six coordinates with Newton's method enforcing the constraints, and corrected the time and the rotation angle at each return. Normal-mode coordinates come from the eigenvectors of the numerically linearised map, normalised by their Krein signs. The same code, run on the 48 orbits with mass continuation, reproduces the certified frequencies to within $\NumCheckOmegaDev$ and the certified Krein signs of every orbit. Panel~D shows \PoincareOrbits{} orbits of \PoincareReturns{} returns with initial amplitudes in all three modes. For the continuation in the masses (Section~\ref{sec:verification}) the integrator carries the masses $(1,1,m_3)$ and differentiates its Taylor recurrences in the twelve initial coordinates and in $m_3$; the orbit is continued at the equal-mass period by Gauss--Newton with four phase conditions, the reduced multipliers are computed both from the traces of the monodromy matrix and from its restriction to the level set modulo the flow and rotation directions, and the first event on each path is located with three settings of order and tolerance and later events with one (\texttt{scripts/mass\_crosscheck.py}); the test points along all \NumOrbits{} families use two settings (\texttt{scripts/mass\_ends\_float.py}).

\section*{Use of artificial intelligence}\label{sec:ai}
\addcontentsline{toc}{section}{Use of artificial intelligence}
The authors directed the mathematical work, checked the arguments and take responsibility for the manuscript. GPT-6.3 Astra (OpenAI), working in Codex, developed the orbit search and certification programs, the reduced KAM calculation, the continuation argument behind Corollary~\ref{cor:continuation} and the mass-continuation proofs and replays. It first proved the instability of orbit~\RRow{} and wrote the verifier for all 185 stability flags in Theorem~\ref{thm:ll}. For the additional Li--Liao KAM certificates in this version, GPT-6.3 Astra performed the additional KAM calculations and checked the archived jets and twist data. Section~\ref{sec:verification} specifies which calculations were independently repeated.

Claude Opus 5.5 (Anthropic) independently recomputed the frequencies and twist matrices for the 48 orbits with mass continuation and checked the application of Shang's theorem. Claude Fable 5.2 (Anthropic) reviewed the full-period continuation argument. GPT-6.2 Sol (OpenAI) wrote the second interval implementation and the Arb proof of instability for orbit~\RRow{}.

Claude Opus 5.5 helped drafted the manuscript, including the reduction and reconstruction arguments and the account of the mass verifier, and prepared the figures, floating-point continuation and original table scripts. The authors then revised the manuscript with substantial assistance from GPT-6.3 Astra.

\section*{Acknowledgements}
\addcontentsline{toc}{section}{Acknowledgements}
We thank Xiaoming Li and Shijun Liao for making their catalogue of spatial periodic orbits and its initial conditions publicly available. It is the starting point of Theorem~\ref{thm:ll}, several of our orbits were continued from its rows, and its stability classification guided where to look.

\section*{Code and data availability}
\addcontentsline{toc}{section}{Code and data availability}
The certificates, verification programs, independent checks and figure scripts will be made publicly available with the final submission at \url{https://huggingface.co/datasets/OpenPhysics-Bench/three-body-stability}. The source archive includes \texttt{checks/build\_tables.py} for Tables~\ref{tab:census} and~\ref{tab:kam}, the rational checks of shape change and invariant separation, and the additional KAM data and checks described in Section~\ref{sec:verification}. The original scripts \texttt{make\_numbers.py}, \texttt{make\_mass.py} and \texttt{make\_llre.py} generate the full-period, unequal-mass and catalogue data, respectively.

\bibliographystyle{unsrtnat}
\bibliography{refs}

\clearpage
\appendix
\renewcommand{\thesection}{S\arabic{section}}
\renewcommand{\thesubsection}{S\arabic{section}.\arabic{subsection}}
\renewcommand{\theequation}{S\arabic{equation}}
\renewcommand{\thetable}{S\arabic{table}}
\renewcommand{\thefigure}{S\arabic{figure}}
\setcounter{section}{0}
\setcounter{equation}{0}
\renewcommand{\theHequation}{supp.\arabic{equation}}
\setcounter{table}{0}
\setcounter{figure}{0}

\phantomsection\addcontentsline{toc}{part}{Supplementary Information}
\begin{center}
{\LARGE\bfseries Supplementary Information}\\[0.6em]
{\large Linear and KAM stability of spatial three-body orbits,\\ and their continuation to unequal masses}
\end{center}

\noindent\textbf{Contents.}
\ref{sec:si-tables}~Tables and the gallery of orbits.
\ref{sec:si-reduction}~Reduction and reconstruction.
\ref{sec:si-kam}~The KAM criterion at an elliptic fixed point.
\ref{sec:si-twist}~The twist matrix from non-Darboux slices.
\ref{sec:si-continuation}~Continuation and the proof of Corollary~\ref{cor:continuation}.
\ref{sec:si-1497}~Orbit \RRow{}.
\ref{sec:si-llre}~The stability flags of the equal-mass table.
\ref{sec:si-checks}~Independent verification.
\ref{sec:si-mass}~Unequal masses.
\ref{sec:si-search}~Prior work and literature search.

\section{Tables and the gallery of orbits}\label{sec:si-tables}

\begin{figure}[p]
\centering
\includegraphics[height=0.86\textheight,keepaspectratio]{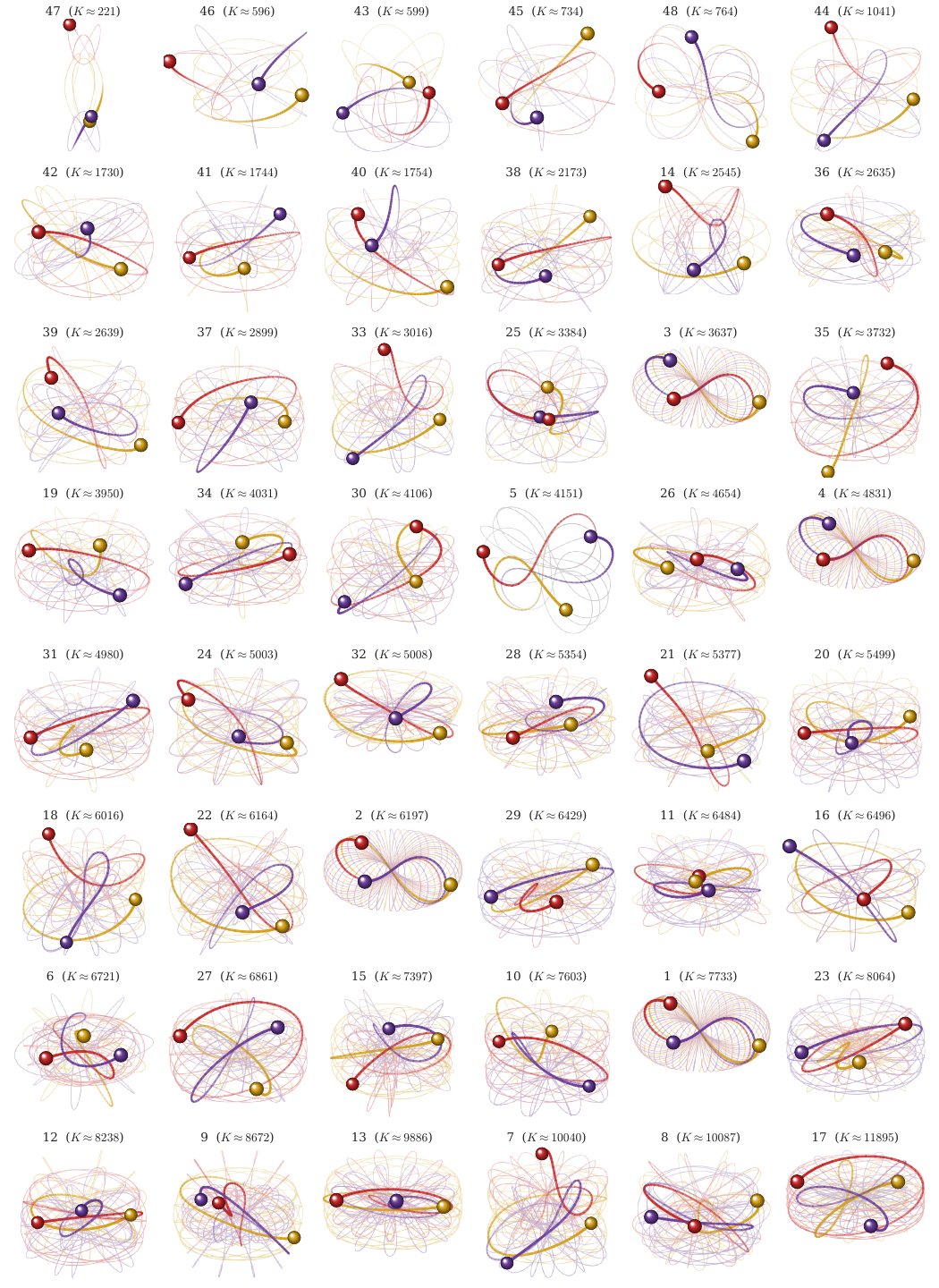}
\caption{\textbf{The 48 orbits with mass continuation}, in increasing order of $K$ (left to right, top to bottom), in the frame, colours and viewing direction of Figure~\ref{fig:orbits}. Each panel gives the entry number and $K$. The orbits were integrated from the certificate centres with a floating-point Taylor method of order \IntOrder{} and close after one period to within $\ThumbClosureMax$.}
\label{fig:thumbs}
\end{figure}

Table~\ref{tab:census} assigns Entry IDs 1--154. The first 48 are the orbits with mass continuation, shown in Figure~\ref{fig:thumbs}; the remaining 106 are distinct Li--Liao orbits. Table~\ref{tab:kam} uses the same Entry IDs for all 154. The Li--Liao ID column gives the original catalogue row where applicable. Rows $O_3$ and $O_9$ also identify Entries 47 and 48, respectively. We retain $O_{1009}$ for the mirror pair and omit the repeated row $O_{782}$.

\begin{center}
\small
\setlength{\tabcolsep}{4.2pt}
\begin{longtable}{@{}rrrrrrrcc@{}}
\caption{\textbf{Certified invariants of 154 linearly stable orbits.} At the scale of the indicated certificate, $T$ is the least labelled period, $H$ the energy and $|J|$ the angular momentum magnitude. The scale invariants are $K=T^2(-H)^3$ and $L=\sqrt{-H}\,|J|$. The last two columns indicate KAM certification and linear stability under mass continuation in this version. A dash leaves the question open.}\label{tab:census}\\
\toprule
Entry ID & Li--Liao ID & $T$ & $H$ & $|J|$ & $K$ & $L$ & KAM & Mass \\
\midrule
\endfirsthead
\multicolumn{9}{l}{\small Table~\ref{tab:census} (continued)}\\
\toprule
Entry ID & Li--Liao ID & $T$ & $H$ & $|J|$ & $K$ & $L$ & KAM & Mass \\
\midrule
\endhead
\bottomrule
\endfoot
1 & -- & $51.251738134$ & $-1.433189503$ & $0.188333$ & $7732.644658$ & $0.225464$ & yes & yes \\
2 & -- & $45.879811280$ & $-1.433189503$ & $0.210250$ & $6196.609121$ & $0.251703$ & yes & yes \\
3 & -- & $40.037315757$ & $-1.313971068$ & $0.285987$ & $3636.531168$ & $0.327823$ & yes & yes \\
4 & -- & $54.379448178$ & $-1.177776740$ & $0.262428$ & $4831.238879$ & $0.284801$ & yes & yes \\
5 & -- & $34.465778647$ & $-1.517533579$ & $0.270112$ & $4151.366898$ & $0.332746$ & yes & yes \\
6 & -- & $54.779256100$ & $-1.308353883$ & $0.751634$ & $6720.598390$ & $0.859744$ & yes & yes \\
7 & -- & $48.873933455$ & $-1.613860888$ & $0.836626$ & $10040.443031$ & $1.062832$ & yes & yes \\
8 & -- & $69.623444931$ & $-1.276663975$ & $0.768404$ & $10086.507753$ & $0.868216$ & yes & yes \\
9 & -- & $91.192950839$ & $-1.014051481$ & $1.070661$ & $8671.666134$ & $1.078157$ & yes & yes \\
10 & -- & $53.016124605$ & $-1.393332329$ & $0.917431$ & $7602.914361$ & $1.082931$ & yes & yes \\
11 & -- & $59.064954472$ & $-1.229520446$ & $0.720610$ & $6484.358426$ & $0.799039$ & yes & yes \\
12 & -- & $77.804477916$ & $-1.108157033$ & $0.926596$ & $8237.835334$ & $0.975418$ & yes & yes \\
13 & -- & $122.265105118$ & $-0.871242286$ & $1.061824$ & $9886.029201$ & $0.991110$ & yes & yes \\
14 & -- & $53.943592538$ & $-0.956375977$ & $1.372271$ & $2545.456670$ & $1.342006$ & yes & yes \\
15 & -- & $75.681349680$ & $-1.088981991$ & $0.970804$ & $7396.731100$ & $1.013076$ & yes & yes \\
16 & -- & $93.061524747$ & $-0.908572592$ & $0.863639$ & $6495.599246$ & $0.823213$ & yes & yes \\
17 & -- & $77.610857406$ & $-1.254610880$ & $0.850604$ & $11895.209942$ & $0.952757$ & yes & yes \\
18 & -- & $55.054770917$ & $-1.256723038$ & $0.952854$ & $6016.011389$ & $1.068184$ & yes & yes \\
19 & -- & $65.161115313$ & $-0.976183446$ & $1.301935$ & $3949.765708$ & $1.286338$ & yes & yes \\
20 & -- & $49.877159083$ & $-1.302622710$ & $0.961041$ & $5498.691488$ & $1.096860$ & yes & yes \\
21 & -- & $70.181578421$ & $-1.029694211$ & $0.832332$ & $5377.384314$ & $0.844599$ & yes & yes \\
22 & -- & $71.525747334$ & $-1.064119619$ & $0.896030$ & $6164.475897$ & $0.924310$ & yes & yes \\
23 & -- & $104.491907192$ & $-0.903924966$ & $1.066881$ & $8064.221655$ & $1.014337$ & yes & yes \\
24 & -- & $45.603898456$ & $-1.339891198$ & $0.698630$ & $5002.793106$ & $0.808690$ & yes & yes \\
25 & -- & $64.874124048$ & $-0.929903820$ & $1.012446$ & $3384.208475$ & $0.976317$ & yes & yes \\
26 & -- & $90.470553803$ & $-0.828449230$ & $1.102112$ & $4653.847984$ & $1.003133$ & yes & yes \\
27 & -- & $59.174735472$ & $-1.251353572$ & $0.893085$ & $6861.400390$ & $0.999039$ & yes & yes \\
28 & -- & $75.375141259$ & $-0.980378904$ & $0.961244$ & $5353.504234$ & $0.951767$ & yes & yes \\
29 & -- & $81.697757719$ & $-0.987580669$ & $1.038773$ & $6428.919913$ & $1.032303$ & yes & yes \\
30 & -- & $47.468906023$ & $-1.221404895$ & $0.844831$ & $4105.796451$ & $0.933683$ & yes & yes \\
31 & -- & $79.933001779$ & $-0.920270292$ & $1.092279$ & $4979.645798$ & $1.047831$ & yes & yes \\
32 & -- & $53.483404278$ & $-1.205217345$ & $0.767699$ & $5007.652741$ & $0.842798$ & yes & yes \\
33 & -- & $50.276257844$ & $-1.060675048$ & $1.045413$ & $3016.288975$ & $1.076661$ & yes & yes \\
34 & -- & $66.732116227$ & $-0.967350540$ & $0.960951$ & $4031.080124$ & $0.945133$ & yes & yes \\
35 & -- & $53.389752831$ & $-1.093958926$ & $0.911174$ & $3731.804369$ & $0.953019$ & yes & yes \\
36 & -- & $51.497236108$ & $-0.997871756$ & $0.857756$ & $2635.069247$ & $0.856843$ & yes & yes \\
37 & -- & $31.347343968$ & $-1.434267060$ & $0.812836$ & $2899.289428$ & $0.973459$ & yes & yes \\
38 & -- & $33.756751827$ & $-1.240000000$ & $0.895166$ & $2172.632928$ & $0.996815$ & yes & yes \\
39 & -- & $37.364809902$ & $-1.236416735$ & $0.838218$ & $2638.883258$ & $0.932051$ & yes & yes \\
40 & -- & $45.747026985$ & $-0.942828489$ & $1.131324$ & $1753.976784$ & $1.098508$ & yes & yes \\
41 & -- & $34.038002563$ & $-1.146114920$ & $1.009880$ & $1744.265666$ & $1.081144$ & yes & yes \\
42 & -- & $33.077242140$ & $-1.164968688$ & $0.800015$ & $1729.821707$ & $0.863486$ & yes & yes \\
43 & -- & $21.018974962$ & $-1.106702156$ & $1.122949$ & $598.846250$ & $1.181341$ & yes & yes \\
44 & -- & $17.772399225$ & $-1.488371483$ & $0.894346$ & $1041.420547$ & $1.091092$ & yes & yes \\
45 & -- & $20.461242105$ & $-1.205932320$ & $0.793027$ & $734.231127$ & $0.870862$ & yes & yes \\
46 & -- & $17.681365177$ & $-1.240000000$ & $0.710046$ & $596.069147$ & $0.790674$ & yes & yes \\
47 & 3 & $7.042103276$ & $-1.644614383$ & $0.177814$ & $220.595694$ & $0.228033$ & yes & yes \\
48 & 9 & $18.716059606$ & $-1.297096011$ & $0.236798$ & $764.443180$ & $0.269690$ & yes & yes \\
49 & 4 & $7.23030546$ & $-1.96604668$ & $0.010034$ & $397.278230$ & $0.014069$ & yes & -- \\
50 & 7 & $13.98161799$ & $-1.83772289$ & $0.080132$ & $1213.262957$ & $0.108629$ & yes & -- \\
51 & 27 & $31.72387269$ & $-1.28383744$ & $0.146420$ & $2129.62192$ & $0.165904$ & yes & -- \\
52 & 95 & $54.57045675$ & $-1.42016011$ & $0.072276$ & $8529.56943$ & $0.086132$ & yes & -- \\
53 & 107 & $56.98265989$ & $-1.28616118$ & $0.081926$ & $6908.30697$ & $0.092912$ & yes & -- \\
54 & 114 & $58.74327999$ & $-1.38799760$ & $0.611253$ & $9227.46770$ & $0.720138$ & yes & -- \\
55 & 190 & $76.77701846$ & $-1.44586355$ & $0.209366$ & $17817.40327$ & $0.251751$ & yes & -- \\
56 & 192 & $77.07142133$ & $-1.27126344$ & $0.289518$ & $12203.75298$ & $0.326433$ & yes & -- \\
57 & 193 & $77.16843709$ & $-1.80766562$ & $0.396727$ & $35174.96743$ & $0.533397$ & yes & -- \\
58 & 203 & $79.77981206$ & $-1.71148953$ & $0.375456$ & $31908.6738$ & $0.491187$ & yes & -- \\
59 & 216 & $81.53464700$ & $-2.18736758$ & $0.126229$ & $69574.4379$ & $0.186690$ & yes & -- \\
60 & 223 & $82.27002210$ & $-1.28668263$ & $0.056801$ & $14417.75186$ & $0.064431$ & yes & -- \\
61 & 231 & $82.63839617$ & $-1.28197709$ & $0.168284$ & $14388.13648$ & $0.190539$ & yes & -- \\
62 & 232 & $82.64398340$ & $-2.13706751$ & $0.189089$ & $66661.8268$ & $0.276424$ & yes & -- \\
63 & 250 & $86.88730675$ & $-1.42310187$ & $0.489345$ & $21758.08367$ & $0.583758$ & yes & -- \\
64 & 254 & $43.81078908$ & $-1.29484448$ & $0.202098$ & $4166.91826$ & $0.229969$ & yes & -- \\
65 & 292 & $93.14610669$ & $-2.19866374$ & $0.118803$ & $92215.9097$ & $0.176160$ & yes & -- \\
66 & 333 & $100.85725364$ & $-1.17823421$ & $0.264249$ & $16638.3082$ & $0.286833$ & yes & -- \\
67 & 335 & $101.20752219$ & $-1.47210010$ & $0.468890$ & $32676.6563$ & $0.568904$ & yes & -- \\
68 & 353 & $103.44001252$ & $-1.26686157$ & $0.226695$ & $21755.27707$ & $0.255157$ & yes & -- \\
69 & 384 & $107.56557057$ & $-1.28687572$ & $0.043460$ & $24657.9173$ & $0.049301$ & yes & -- \\
70 & 398 & $109.14549680$ & $-1.27162181$ & $0.287026$ & $24495.4570$ & $0.323668$ & yes & -- \\
71 & 402 & $109.69512570$ & $-1.24443650$ & $0.306053$ & $23189.5802$ & $0.341415$ & yes & -- \\
72 & 433 & $112.50739296$ & $-2.12021000$ & $0.174818$ & $120642.0634$ & $0.254552$ & yes & -- \\
73 & 439 & $113.06803958$ & $-1.57922872$ & $0.249642$ & $50351.7795$ & $0.313718$ & yes & -- \\
74 & 442 & $113.23341235$ & $-1.21837583$ & $0.309136$ & $23189.5872$ & $0.341225$ & yes & -- \\
75 & 459 & $115.14428858$ & $-1.58474893$ & $0.320256$ & $52767.4617$ & $0.403160$ & yes & -- \\
76 & 492 & $117.89734077$ & $-1.49210743$ & $0.310729$ & $46175.1480$ & $0.379561$ & yes & -- \\
77 & 497 & $118.12213486$ & $-2.17170189$ & $0.147800$ & $142910.1920$ & $0.217808$ & yes & -- \\
78 & 513 & $119.54267302$ & $-2.13309068$ & $0.190405$ & $138699.1765$ & $0.278088$ & yes & -- \\
79 & 536 & $121.42843490$ & $-1.55271813$ & $0.437228$ & $55197.4054$ & $0.544822$ & yes & -- \\
80 & 547 & $122.68716081$ & $-1.41721994$ & $0.598348$ & $42845.9717$ & $0.712315$ & yes & -- \\
81 & 548 & $122.82715440$ & $-1.45755734$ & $0.128908$ & $46716.0081$ & $0.155630$ & yes & -- \\
82 & 554 & $123.43930092$ & $-1.81762282$ & $0.368061$ & $91499.3920$ & $0.496217$ & yes & -- \\
83 & 560 & $124.03038823$ & $-1.44811589$ & $0.130962$ & $46716.0548$ & $0.157596$ & yes & -- \\
84 & 574 & $125.35891398$ & $-1.15854184$ & $0.328174$ & $24436.8715$ & $0.353232$ & yes & -- \\
85 & 605 & $128.42524752$ & $-1.49398661$ & $0.136823$ & $54997.2450$ & $0.167237$ & yes & -- \\
86 & 649 & $132.86433688$ & $-1.28696824$ & $0.035191$ & $37628.7976$ & $0.039922$ & yes & -- \\
87 & 659 & $133.36844225$ & $-1.28308325$ & $0.139531$ & $37572.5491$ & $0.158051$ & yes & -- \\
88 & 661 & $133.51382407$ & $-1.28178086$ & $0.173406$ & $37539.9607$ & $0.196323$ & yes & -- \\
89 & 666 & $134.27246668$ & $-1.31761305$ & $0.131983$ & $41241.7988$ & $0.151499$ & yes & -- \\
90 & 674 & $135.44857628$ & $-2.18644712$ & $0.136646$ & $191763.4452$ & $0.202053$ & yes & -- \\
91 & 688 & $136.44528483$ & $-2.19235042$ & $0.157439$ & $196176.4985$ & $0.233113$ & yes & -- \\
92 & 718 & $139.25025822$ & $-1.69619133$ & $0.371190$ & $94627.3188$ & $0.483431$ & yes & -- \\
93 & 734 & $140.31310255$ & $-1.44511174$ & $0.201420$ & $59415.6352$ & $0.242132$ & yes & -- \\
94 & 741 & $141.23228921$ & $-2.19045081$ & $0.133849$ & $209637.2765$ & $0.198099$ & yes & -- \\
95 & 750 & $142.04368243$ & $-1.73251113$ & $0.409454$ & $104923.3002$ & $0.538943$ & yes & -- \\
96 & 777 & $144.64229203$ & $-1.17683309$ & $0.116548$ & $34098.4945$ & $0.126433$ & yes & -- \\
97 & 798 & $147.05604006$ & $-2.19373291$ & $0.131336$ & $228305.8207$ & $0.194526$ & yes & -- \\
98 & 799 & $147.23067599$ & $-1.85370066$ & $0.362337$ & $138075.1191$ & $0.493324$ & yes & -- \\
99 & 833 & $149.84246356$ & $-1.67187092$ & $0.371082$ & $104924.7743$ & $0.479812$ & yes & -- \\
100 & 889 & $155.42087921$ & $-1.68103230$ & $0.374761$ & $114748.4689$ & $0.485895$ & yes & -- \\
101 & 891 & $155.45660927$ & $-1.22810500$ & $0.318836$ & $44763.5874$ & $0.353334$ & yes & -- \\
102 & 897 & $155.77510065$ & $-1.82233161$ & $0.376689$ & $146851.4722$ & $0.508506$ & yes & -- \\
103 & 898 & $155.80097957$ & $-1.24600569$ & $0.305081$ & $46957.0109$ & $0.340546$ & yes & -- \\
104 & 900 & $156.02687192$ & $-2.13475943$ & $0.190988$ & $236834.8607$ & $0.279048$ & yes & -- \\
105 & 943 & $159.00787383$ & $-1.46284114$ & $0.454563$ & $79145.9605$ & $0.549785$ & yes & -- \\
106 & 944 & $159.04844847$ & $-1.65536651$ & $0.322556$ & $114747.0082$ & $0.415004$ & yes & -- \\
107 & 967 & $161.27090930$ & $-1.44624656$ & $0.192927$ & $78675.4229$ & $0.232014$ & yes & -- \\
108 & 970 & $161.52931482$ & $-1.57228478$ & $0.398975$ & $101413.6311$ & $0.500278$ & yes & -- \\
109 & 978 & $162.02670354$ & $-1.89067402$ & $0.390742$ & $177428.4112$ & $0.537277$ & yes & -- \\
110 & 979 & $162.07127997$ & $-1.87656073$ & $0.348392$ & $173580.1240$ & $0.477254$ & yes & -- \\
111 & 980 & $162.13907934$ & $-1.73986735$ & $0.376389$ & $138459.8385$ & $0.496473$ & yes & -- \\
112 & 983 & $162.25621973$ & $-1.31261446$ & $0.211953$ & $59540.7440$ & $0.242833$ & yes & -- \\
113 & 990 & $163.01012713$ & $-1.67561102$ & $0.375979$ & $125011.1629$ & $0.486687$ & yes & -- \\
114 & 993 & $163.69852279$ & $-1.44830953$ & $0.194990$ & $81409.2374$ & $0.234662$ & yes & -- \\
115 & 1001 & $164.41800877$ & $-1.66601664$ & $0.304570$ & $125007.7017$ & $0.393121$ & yes & -- \\
116 & 1005 & $164.89387762$ & $-1.28425756$ & $0.140910$ & $57592.4367$ & $0.159686$ & yes & -- \\
117 & 1009 & $165.24981729$ & $-1.90950002$ & $0.384997$ & $190125.7662$ & $0.532006$ & yes & -- \\
118 & 1018 & $165.85186206$ & $-1.45021747$ & $0.096537$ & $83895.7773$ & $0.116255$ & yes & -- \\
119 & 1026 & $166.19383036$ & $-1.65412753$ & $0.306704$ & $125007.6997$ & $0.394461$ & yes & -- \\
120 & 1031 & $166.58995431$ & $-1.84247134$ & $0.362487$ & $173580.0625$ & $0.492031$ & yes & -- \\
121 & 1049 & $168.13365036$ & $-1.87437697$ & $0.052086$ & $186157.3140$ & $0.071310$ & yes & -- \\
122 & 1061 & $168.86538259$ & $-2.19057418$ & $0.124055$ & $299747.2109$ & $0.183609$ & yes & -- \\
123 & 1062 & $168.87732550$ & $-1.22856113$ & $0.319162$ & $52885.0598$ & $0.353760$ & yes & -- \\
124 & 1102 & $172.34776474$ & $-1.77116869$ & $0.033581$ & $165040.7119$ & $0.044691$ & yes & -- \\
125 & 1110 & $172.64119086$ & $-1.21038105$ & $0.322319$ & $52851.2417$ & $0.354606$ & yes & -- \\
126 & 1119 & $173.34819241$ & $-1.65292930$ & $0.293500$ & $135706.7558$ & $0.377342$ & yes & -- \\
127 & 1125 & $173.52469806$ & $-2.12513414$ & $0.026899$ & $288989.2172$ & $0.039213$ & yes & -- \\
128 & 1126 & $173.53472859$ & $-1.69578378$ & $0.370150$ & $146853.4764$ & $0.482017$ & yes & -- \\
129 & 1202 & $179.57762179$ & $-1.69999330$ & $0.367740$ & $158433.1510$ & $0.479473$ & yes & -- \\
130 & 1209 & $179.72319336$ & $-1.65659466$ & $0.281082$ & $146844.2777$ & $0.361777$ & yes & -- \\
131 & 1216 & $180.08421663$ & $-1.56807566$ & $0.290759$ & $125040.9732$ & $0.364097$ & yes & -- \\
132 & 1219 & $180.43018258$ & $-1.45364888$ & $0.535783$ & $99999.2932$ & $0.645979$ & yes & -- \\
133 & 1220 & $180.44146922$ & $-1.65219527$ & $0.281927$ & $146844.2126$ & $0.362383$ & yes & -- \\
134 & 1221 & $180.47432333$ & $-2.19621778$ & $0.120376$ & $345030.1573$ & $0.178392$ & yes & -- \\
135 & 1270 & $184.02209174$ & $-2.17944050$ & $0.143596$ & $350570.1831$ & $0.211990$ & yes & -- \\
136 & 1290 & $185.53466372$ & $-1.47117179$ & $0.558879$ & $109607.5049$ & $0.677874$ & yes & -- \\
137 & 1297 & $185.79211265$ & $-1.39081981$ & $0.087526$ & $92868.2252$ & $0.103222$ & yes & -- \\
138 & 1299 & $185.96317894$ & $-1.70182923$ & $0.365560$ & $170451.9053$ & $0.476888$ & yes & -- \\
139 & 1307 & $186.63914259$ & $-1.85327458$ & $0.361400$ & $221730.1581$ & $0.491992$ & yes & -- \\
140 & 1342 & $189.58892663$ & $-1.57164834$ & $0.283237$ & $139537.8635$ & $0.355082$ & yes & -- \\
141 & 1370 & $192.11988510$ & $-2.20088328$ & $0.117380$ & $393491.7860$ & $0.174138$ & yes & -- \\
142 & 1373 & $192.29961267$ & $-1.70383182$ & $0.363441$ & $182909.8077$ & $0.474403$ & yes & -- \\
143 & 1381 & $193.00154813$ & $-1.24227310$ & $0.249117$ & $71412.2682$ & $0.277660$ & yes & -- \\
144 & 1383 & $193.17428983$ & $-1.88115811$ & $0.408005$ & $248413.1308$ & $0.559600$ & yes & -- \\
145 & 1385 & $193.38694427$ & $-1.47363855$ & $0.480647$ & $119681.5548$ & $0.583475$ & yes & -- \\
146 & 1401 & $194.51278343$ & $-1.66817628$ & $0.088427$ & $175639.4731$ & $0.114211$ & yes & -- \\
147 & 1412 & $195.53151369$ & $-1.92882561$ & $0.345523$ & $274354.7090$ & $0.479869$ & yes & -- \\
148 & 1414 & $195.57410885$ & $-1.45073794$ & $0.058536$ & $116785.6900$ & $0.070504$ & yes & -- \\
149 & 1417 & $195.86556439$ & $-1.46125215$ & $0.429783$ & $119699.3160$ & $0.519532$ & yes & -- \\
150 & 1419 & $195.97806939$ & $-1.28673546$ & $0.164360$ & $81824.3864$ & $0.186441$ & yes & -- \\
151 & 1432 & $196.49089696$ & $-1.80378444$ & $0.373630$ & $226588.9773$ & $0.501804$ & yes & -- \\
152 & 1439 & $197.08790840$ & $-1.28162227$ & $0.187115$ & $81771.1493$ & $0.211831$ & yes & -- \\
153 & 1487 & $201.32839469$ & $-2.11745307$ & $0.200265$ & $384814.5124$ & $0.291416$ & yes & -- \\
154 & 1494 & $202.65028334$ & $-2.13145995$ & $0.189956$ & $397672.8682$ & $0.277326$ & yes & -- \\

\end{longtable}
\end{center}

\begin{center}
\footnotesize
\setlength{\tabcolsep}{1.9pt}
\begin{longtable}{@{}rrrrrcrrcr@{}}
\caption{\textbf{KAM data for 154 orbits.} IDs follow Table~\ref{tab:census}. The verifier uses $m$ arcs related by symmetry ($m=1$ for a full period). Frequencies in turns are midpoints in descending order, with Krein signs $\sigma$ in that order. Gap and the last column are lower bounds for $\Delta_4$ and $1/\|\tau^{-1}\|_\infty$. For $\det\tau$ we give rounded midpoints if the relative enclosure width is at most $10^{-6}$ and outward-rounded intervals otherwise. The inertia $(n_+,n_-)$ counts positive and negative eigenvalues of $\tau$ in~\eqref{eq:tau}.}\label{tab:kam}\\
\toprule
ID & $m$ & $\omega_1$ & $\omega_2$ & $\omega_3$ & $\sigma$ & Gap & $\det\tau$ & $(n_+,n_-)$ & $1/\|\tau^{-1}\|_\infty$ \\
\midrule
\endfirsthead
\multicolumn{10}{l}{\small Table~\ref{tab:kam} (continued)}\\
\toprule
ID & $m$ & $\omega_1$ & $\omega_2$ & $\omega_3$ & $\sigma$ & Gap & $\det\tau$ & $(n_+,n_-)$ & $1/\|\tau^{-1}\|_\infty$ \\
\midrule
\endhead
\bottomrule
\endfoot
1 & 57 & $0.3966255239$ & $0.3702693979$ & $0.2273424746$ & ${+}{-}{+}$ & $0.005762$ & $-8.40497\times10^{9}$ & $(2,1)$ & $1073$ \\
2 & 51 & $0.4112834823$ & $0.1929581758$ & $0.1062581281$ & ${-}{+}{+}$ & $0.005809$ & $-106454$ & $(2,1)$ & $23.31$ \\
3 & 39 & $0.4671229459$ & $0.3976729606$ & $0.0238836797$ & ${-}{+}{+}$ & $0.003695$ & $-27439.1$ & $(2,1)$ & $12.21$ \\
4 & 45 & $0.4775016746$ & $0.1819966019$ & $0.1360306944$ & ${-}{-}{+}$ & $0.0009692$ & $-18522.4$ & $(2,1)$ & $11.80$ \\
5 & 6 & $0.2026204560$ & $0.1604004893$ & $0.0695023683$ & ${-}{+}{+}$ & $0.005886$ & $11134.9$ & $(1,2)$ & $7.712$ \\
6 & 8 & $0.4535200954$ & $0.4157160750$ & $0.1822009417$ & ${-}{-}{-}$ & $0.0001229$ & $2.02340\times10^{10}$ & $(1,2)$ & $843.2$ \\
7 & 18 & $0.3442498816$ & $0.2227647911$ & $0.0606991475$ & ${+}{+}{+}$ & $8.679\times10^{-5}$ & $-5225.91$ & $(2,1)$ & $0.9560$ \\
8 & 4 & $0.4843032474$ & $0.3696710428$ & $0.2228544121$ & ${+}{+}{-}$ & $0.0007909$ & $-4.67501\times10^{10}$ & $(2,1)$ & $26.74$ \\
9 & 18 & $0.4873379565$ & $0.3374891051$ & $0.0712703017$ & ${-}{+}{+}$ & $0.007308$ & $-530.036$ & $(2,1)$ & $2.920$ \\
10 & 16 & $0.4416625641$ & $0.2498063743$ & $0.0230391705$ & ${-}{-}{+}$ & $0.0007745$ & $-4428.19$ & $(2,1)$ & $6.158$ \\
11 & 2 & $0.1858513090$ & $0.1179597378$ & $0.0299600158$ & ${-}{-}{-}$ & $0.007971$ & $1346.57$ & $(1,2)$ & $0.9815$ \\
12 & 5 & $0.2550134136$ & $0.1013888551$ & $0.0058182772$ & ${+}{+}{-}$ & $0.005818$ & $-3.43649\times10^{8}$ & $(2,1)$ & $22.44$ \\
13 & 20 & $0.4917467485$ & $0.3840509683$ & $0.3570116042$ & ${+}{-}{+}$ & $0.01053$ & $-2686.59$ & $(2,1)$ & $1.233$ \\
14 & 6 & $0.2706226847$ & $0.2339208590$ & $0.1672426706$ & ${+}{-}{-}$ & $0.009087$ & $-2453.74$ & $(2,1)$ & $0.9768$ \\
15 & 3 & $0.2866773539$ & $0.2038293627$ & $0.0587264619$ & ${-}{+}{+}$ & $0.01898$ & $1029.75$ & $(1,2)$ & $2.230$ \\
16 & 2 & $0.3021358928$ & $0.0778356364$ & $0.0373699423$ & ${+}{-}{-}$ & $0.003095$ & $129.142$ & $(3,0)$ & $0.6969$ \\
17 & 22 & $0.4014504948$ & $0.3668746391$ & $0.2544144273$ & ${+}{+}{-}$ & $0.01183$ & $-23.1866$ & $(2,1)$ & $0.7958$ \\
18 & 14 & $0.3483644238$ & $0.2272352885$ & $0.2063678559$ & ${-}{+}{+}$ & $0.009202$ & $-6559.46$ & $(2,1)$ & $5.236$ \\
19 & 5 & $0.2225198898$ & $0.1142210012$ & $0.0254962757$ & ${-}{-}{+}$ & $0.005922$ & $-5505.39$ & $(2,1)$ & $3.366$ \\
20 & 14 & $0.4962261333$ & $0.2781067522$ & $0.2674279641$ & ${-}{+}{-}$ & $0.003131$ & $334787$ & $(1,2)$ & $22.80$ \\
21 & 2 & $0.2840723063$ & $0.2785037763$ & $0.0527561105$ & ${-}{+}{-}$ & $0.005568$ & $-4819.85$ & $(2,1)$ & $1.348$ \\
22 & 3 & $0.4579505393$ & $0.3522915558$ & $0.1338296871$ & ${-}{-}{-}$ & $0.02156$ & $-41841.7$ & $(2,1)$ & $6.824$ \\
23 & 18 & $0.4242900545$ & $0.2639361941$ & $0.1110775031$ & ${-}{-}{+}$ & $0.001438$ & $-412.157$ & $(2,1)$ & $2.582$ \\
24 & 18 & $0.3608697994$ & $0.2549571299$ & $0.1596270057$ & ${-}{-}{-}$ & $0.01058$ & $-426247$ & $(2,1)$ & $39.22$ \\
25 & 2 & $0.3478773946$ & $0.1011349143$ & $0.0216112844$ & ${-}{+}{+}$ & $0.02161$ & $-7.15906\times10^{12}$ & $(0,3)$ & $2925$ \\
26 & 2 & $0.4858933397$ & $0.4110332905$ & $0.1442717566$ & ${+}{+}{-}$ & $0.02178$ & $-642.548$ & $(2,1)$ & $2.936$ \\
27 & 3 & $0.3497640193$ & $0.2300503614$ & $0.0085368570$ & ${-}{-}{-}$ & $0.008536$ & $19547.6$ & $(3,0)$ & $1.470$ \\
28 & 2 & $0.4326044544$ & $0.1367703376$ & $0.0888302441$ & ${+}{-}{-}$ & $0.001979$ & $-7.60789$ & $(2,1)$ & $0.09732$ \\
29 & 16 & $0.3570468832$ & $0.1459426388$ & $0.0544846093$ & ${-}{-}{-}$ & $0.005979$ & $37.5514$ & $(1,2)$ & $1.136$ \\
30 & 2 & $0.4844501928$ & $0.1873374342$ & $0.0434415605$ & ${+}{+}{+}$ & $0.01234$ & $25069.0$ & $(1,2)$ & $4.627$ \\
31 & 14 & $0.3018306874$ & $0.1726418820$ & $0.0045886136$ & ${-}{-}{-}$ & $0.004588$ & $-2.04020$ & $(2,1)$ & $0.1070$ \\
32 & 8 & $0.3041572906$ & $0.2296430767$ & $0.1187264196$ & ${+}{-}{+}$ & $0.006913$ & $7372.11$ & $(1,2)$ & $9.994$ \\
33 & 10 & $0.4062686505$ & $0.0739459588$ & $0.0133866295$ & ${+}{+}{+}$ & $0.01338$ & $-1443.42$ & $(2,1)$ & $4.248$ \\
34 & 2 & $0.3344726117$ & $0.2768607134$ & $0.0653659462$ & ${+}{-}{-}$ & $0.003417$ & $-912.059$ & $(2,1)$ & $2.783$ \\
35 & 2 & $0.4748219045$ & $0.3149064351$ & $0.0068723371$ & ${+}{-}{-}$ & $0.006872$ & $1248.94$ & $(3,0)$ & $0.8099$ \\
36 & 2 & $0.2082955602$ & $0.1956897425$ & $0.0130360632$ & ${-}{-}{-}$ & $0.0004302$ & $-2107.42$ & $(2,1)$ & $1.540$ \\
37 & 3 & $0.3042435568$ & $0.1626816366$ & $0.0255092073$ & ${-}{+}{-}$ & $0.004389$ & $-1787.68$ & $(2,1)$ & $4.087$ \\
38 & 2 & $0.4514588969$ & $0.1145003851$ & $0.0055639553$ & ${-}{-}{+}$ & $0.005563$ & $-4260.41$ & $(2,1)$ & $1.426$ \\
39 & 4 & $0.3804198063$ & $0.3498564281$ & $0.0105383559$ & ${+}{-}{-}$ & $0.009486$ & $-323748$ & $(2,1)$ & $11.66$ \\
40 & 8 & $0.3423304644$ & $0.2163952056$ & $0.1549177782$ & ${-}{-}{+}$ & $0.005503$ & $23349.4$ & $(1,2)$ & $1.045$ \\
41 & 8 & $0.3367334610$ & $0.2776995957$ & $0.2656032973$ & ${-}{-}{-}$ & $0.01020$ & $-507.967$ & $(2,1)$ & $2.253$ \\
42 & 2 & $0.4735532385$ & $0.3966597294$ & $0.0406643669$ & ${-}{-}{+}$ & $0.004435$ & $2.63185$ & $(1,2)$ & $0.08571$ \\
43 & 5 & $0.4559107787$ & $0.1597446592$ & $0.0706822072$ & ${+}{-}{-}$ & $0.0008840$ & $-178.555$ & $(0,3)$ & $0.4953$ \\
44 & 6 & $0.4727554861$ & $0.3558352767$ & $0.3192523902$ & ${+}{-}{-}$ & $0.005659$ & $-64.2074$ & $(2,1)$ & $1.133$ \\
45 & 2 & $0.4702883337$ & $0.2928876429$ & $0.1944077836$ & ${-}{-}{-}$ & $0.01700$ & $-124736$ & $(2,1)$ & $5.047$ \\
46 & 2 & $0.3016838537$ & $0.2267126615$ & $0.0952127338$ & ${+}{-}{+}$ & $0.0002642$ & $-7.56523$ & $(2,1)$ & $0.1227$ \\
47 & 6 & $0.4924906606$ & $0.2005425015$ & $0.0227581789$ & ${+}{+}{+}$ & $0.007739$ & $0.0504370$ & $(1,2)$ & $0.1670$ \\
48 & 2 & $0.4735021073$ & $0.2755645513$ & $0.0586557288$ & ${-}{+}{+}$ & $0.005659$ & $210.625$ & $(1,2)$ & $2.112$ \\
49 & 8 & $0.0563198682$ & $0.0263633753$ & $0.0010359717$ & ${-}{+}{+}$ & $0.001035$ & $0.00130410$ & $(1,2)$ & $0.03867$ \\
50 & 14 & $0.4005943497$ & $0.2288262629$ & $0.0154017565$ & ${+}{+}{+}$ & $0.01461$ & $0.190325$ & $(1,2)$ & $0.1862$ \\
51 & 2 & $0.3666249204$ & $0.2423780267$ & $0.0022776084$ & ${-}{-}{+}$ & $0.002277$ & $2792.45$ & $(1,2)$ & $6.515$ \\
52 & 1 & $0.3882523778$ & $0.0196959198$ & $0.0054608195$ & ${+}{-}{+}$ & $0.003313$ & $-167.768$ & $(2,1)$ & $0.02608$ \\
53 & 1 & $0.2684856797$ & $0.1573829311$ & $0.0000004905$ & ${-}{-}{+}$ & $4.904\times10^{-7}$ & $9947.71$ & $(1,2)$ & $1.216$ \\
54 & 4 & $0.3190000889$ & $0.2647765324$ & $0.1797409772$ & ${+}{+}{-}$ & $0.002517$ & $-15180.1$ & $(2,1)$ & $1.850$ \\
55 & 1 & $0.35296409$ & $0.059053386$ & $8.1161033e-26$ & ${+}{+}{+}$ & $8.1161033e-26$ & $-7.4377708e+08$ & $(0,3)$ & $8.6390715$ \\
56 & 1 & $0.2821543852$ & $0.1441872902$ & $0.0000100006$ & ${+}{-}{+}$ & $1.000\times10^{-5}$ & $2.47157\times10^{6}$ & $(1,2)$ & $19.84$ \\
57 & 1 & $0.27521745$ & $0.19458487$ & $0.00095352918$ & ${-}{-}{-}$ & $0.00095352918$ & $-44188.748$ & $(2,1)$ & $8.3728748$ \\
58 & 1 & $0.4617137143$ & $0.0869563612$ & $0.0199713955$ & ${+}{-}{+}$ & $0.009587$ & $112653$ & $(1,2)$ & $12.23$ \\
59 & 1 & $0.31402135$ & $0.036332095$ & $0.029122524$ & ${+}{+}{-}$ & $0.007209571$ & $-586771.3$ & $(2,1)$ & $5.430537$ \\
60 & 1 & $0.16189187$ & $0.095270839$ & $4.0908176e-11$ & ${-}{-}{+}$ & $4.0908176e-11$ & $61335.409$ & $(1,2)$ & $1.2361411$ \\
61 & 6 & $0.4579618622$ & $0.1129639335$ & $0.0106139511$ & ${+}{+}{+}$ & $0.01061$ & $41052.8$ & $(1,2)$ & $10.98$ \\
62 & 1 & $0.22819394$ & $0.2149949$ & $0.043005523$ & ${+}{-}{-}$ & $0.013199035$ & $3.4481827e+09$ & $(1,2)$ & $4.094665$ \\
63 & 2 & $0.3836109681$ & $0.3107639026$ & $0.0733065980$ & ${-}{-}{+}$ & $0.0004595$ & $841858$ & $(1,2)$ & $17.90$ \\
64 & 1 & $0.4147293728$ & $0.2933068817$ & $0.0000614321$ & ${-}{+}{+}$ & $6.143\times10^{-5}$ & $[-6.537,-6.536]10^{3}$ & $(0,3)$ & $1.085$ \\
65 & 1 & $0.39777936$ & $0.33429636$ & $0.00077651181$ & ${+}{+}{-}$ & $0.00077651181$ & $22597655$ & $(1,2)$ & $64.262146$ \\
66 & 1 & $0.4076286064$ & $0.1930476253$ & $0.0001027185$ & ${+}{-}{+}$ & $0.0001027$ & $[2.094,2.096]10^{6}$ & $(1,2)$ & $30.65$ \\
67 & 1 & $0.2386203413$ & $0.2258435009$ & $0.0115149822$ & ${-}{-}{+}$ & $0.001261$ & $[-1.374,-1.365]10^{13}$ & $(2,1)$ & $12160$ \\
68 & 1 & $0.4850218937$ & $0.0165162491$ & $0.0000005506$ & ${+}{-}{+}$ & $5.505\times10^{-7}$ & $[7.46,8.044]10^{6}$ & $(1,2)$ & $12.23$ \\
69 & 1 & $0.18200917$ & $0.088880403$ & $1.2981831e-15$ & ${-}{+}{+}$ & $1.2981831e-15$ & $224617.36$ & $(1,2)$ & $1.3463238$ \\
70 & 2 & $0.3506233612$ & $0.1771554297$ & $0.0014979040$ & ${-}{-}{+}$ & $0.001497$ & $[2.546,2.547]10^{7}$ & $(1,2)$ & $47.11$ \\
71 & 1 & $0.41750533$ & $0.026309201$ & $1.6534859e-13$ & ${-}{-}{+}$ & $1.6534859e-13$ & $7598754.8$ & $(1,2)$ & $8.4637626$ \\
72 & 1 & $0.24066523$ & $0.13734324$ & $0.063682493$ & ${+}{-}{+}$ & $0.0099782585$ & $-1.5114786e+09$ & $(2,1)$ & $37.67775$ \\
73 & 2 & $0.3316524728$ & $0.1601798938$ & $0.0005566113$ & ${+}{-}{-}$ & $0.0005566$ & $[1.309,1.415]10^{6}$ & $(3,0)$ & $53.02$ \\
74 & 1 & $0.3954212390$ & $0.0388149414$ & $0.0018711756$ & ${-}{+}{+}$ & $0.001871$ & $[-9.018,-9.013]10^{5}$ & $(0,3)$ & $22.90$ \\
75 & 1 & $0.21328227$ & $0.1167602$ & $4.1806896e-07$ & ${-}{-}{-}$ & $4.1806896e-07$ & $-8723.5712$ & $(2,1)$ & $0.46947669$ \\
76 & 2 & $0.1357360319$ & $0.1295730525$ & $0.0416771663$ & ${-}{-}{+}$ & $0.004541$ & $6215.84$ & $(1,2)$ & $4.951$ \\
77 & 1 & $0.14678951$ & $0.066854466$ & $0.017428983$ & ${+}{-}{+}$ & $0.0043484066$ & $365926.35$ & $(1,2)$ & $13.366057$ \\
78 & 1 & $0.40426303$ & $0.27011374$ & $0.13870786$ & ${+}{-}{-}$ & $0.0027434121$ & $-26320875$ & $(2,1)$ & $157.04359$ \\
79 & 1 & $0.39172838$ & $0.22817246$ & $2.813085e-08$ & ${+}{+}{-}$ & $2.813085e-08$ & $231391.64$ & $(1,2)$ & $3.1072187$ \\
80 & 1 & $0.4947024756$ & $0.3343307683$ & $0.2579165549$ & ${+}{+}{-}$ & $0.002992$ & $3.39227\times10^{20}$ & $(1,2)$ & $1.468\times10^{6}$ \\
81 & 1 & $0.03468558$ & $0.029085559$ & $1.0793424e-08$ & ${+}{-}{-}$ & $1.0793424e-08$ & $-2766637.3$ & $(2,1)$ & $15.564596$ \\
82 & 1 & $0.18394908$ & $0.045586817$ & $1.3772727e-06$ & ${-}{-}{-}$ & $1.3772727e-06$ & $-146382.14$ & $(2,1)$ & $2.3358605$ \\
83 & 1 & $0.15247193$ & $0.086539799$ & $5.2907596e-28$ & ${+}{-}{+}$ & $5.2907596e-28$ & $12445358$ & $(1,2)$ & $11.772026$ \\
84 & 6 & $0.1846085574$ & $0.1485603370$ & $0.0697204211$ & ${+}{-}{+}$ & $0.009119$ & $3.24654\times10^{6}$ & $(1,2)$ & $18.87$ \\
85 & 1 & $0.27182294$ & $0.26842201$ & $0.0093279909$ & ${+}{+}{+}$ & $0.0034009344$ & $2447545.8$ & $(1,2)$ & $37.686511$ \\
86 & 1 & $0.27670424$ & $0.20782778$ & $6.7937081e-20$ & ${+}{-}{+}$ & $6.7937081e-20$ & $632209.7$ & $(1,2)$ & $1.5132096$ \\
87 & 1 & $0.2364544$ & $0.15097113$ & $3.6414566e-13$ & ${-}{+}{+}$ & $3.6414566e-13$ & $-1666556.7$ & $(0,3)$ & $9.4191252$ \\
88 & 1 & $0.45322738$ & $0.30071623$ & $4.4867961e-11$ & ${+}{+}{+}$ & $4.4867961e-11$ & $1468602.8$ & $(1,2)$ & $11.320116$ \\
89 & 1 & $0.0708192061$ & $0.0153895086$ & $0.0006184294$ & ${+}{+}{-}$ & $0.0006184$ & $[1.24,1.241]10^{6}$ & $(1,2)$ & $6.289$ \\
90 & 1 & $0.23761398$ & $0.034545268$ & $0.016792806$ & ${+}{+}{-}$ & $0.00095965594$ & $1060397.6$ & $(1,2)$ & $11.51573$ \\
91 & 1 & $0.13692544$ & $0.11558306$ & $0.022036684$ & ${-}{+}{+}$ & $0.00069430272$ & $294451.31$ & $(1,2)$ & $22.885344$ \\
92 & 1 & $0.30942237$ & $0.064040147$ & $0.0017509825$ & ${-}{-}{+}$ & $0.0017509825$ & $42510041$ & $(1,2)$ & $26.802636$ \\
93 & 1 & $0.48456858$ & $0.19892232$ & $6.4190353e-05$ & ${+}{-}{-}$ & $6.4190353e-05$ & $-3715320.5$ & $(2,1)$ & $32.936706$ \\
94 & 1 & $0.27160313$ & $0.054872595$ & $0.01130959$ & ${+}{-}{+}$ & $0.01130959$ & $4649747$ & $(1,2)$ & $24.048343$ \\
95 & 1 & $0.43181694$ & $0.23583324$ & $0.0079232765$ & ${+}{+}{+}$ & $0.0079232765$ & $7909064.5$ & $(1,2)$ & $19.76539$ \\
96 & 1 & $0.2287126873$ & $0.1592674837$ & $0.0838496915$ & ${+}{-}{+}$ & $0.005972$ & $644070$ & $(1,2)$ & $33.39$ \\
97 & 1 & $0.33322618$ & $0.030941226$ & $0.00814403$ & ${+}{+}{-}$ & $0.0003214716$ & $-5.2644797e+10$ & $(2,1)$ & $514.34019$ \\
98 & 1 & $0.49487321$ & $0.21623361$ & $0.0097358093$ & ${+}{+}{+}$ & $0.00051776795$ & $1.0688809e+09$ & $(1,2)$ & $216.05713$ \\
99 & 1 & $0.3816838$ & $0.30160805$ & $4.4219293e-10$ & ${-}{-}{-}$ & $4.4219293e-10$ & $127225.98$ & $(3,0)$ & $2.2663257$ \\
100 & 6 & $0.4831475398$ & $0.2817200704$ & $0.0003040714$ & ${+}{-}{-}$ & $0.0003040$ & $[0.693,1.076]10^{2}$ & $(3,0)$ & $0.1466$ \\
101 & 1 & $0.49535941$ & $0.27425052$ & $3.9572848e-07$ & ${+}{+}{+}$ & $3.9572848e-07$ & $7060685.6$ & $(1,2)$ & $20.554942$ \\
102 & 6 & $0.4790544176$ & $0.3608025470$ & $0.0157481857$ & ${-}{+}{+}$ & $0.01039$ & $1793.57$ & $(1,2)$ & $3.477$ \\
103 & 1 & $0.42631066$ & $0.066411529$ & $2.0552975e-17$ & ${+}{+}{+}$ & $2.0552975e-17$ & $27789226$ & $(1,2)$ & $12.665636$ \\
104 & 1 & $0.48258678$ & $0.41917422$ & $0.011409838$ & ${-}{-}{-}$ & $0.011409838$ & $-35083741$ & $(2,1)$ & $3.1771748$ \\
105 & 1 & $0.29032425$ & $0.25668696$ & $0.0055800933$ & ${-}{+}{-}$ & $0.0055800933$ & $-4295647.3$ & $(2,1)$ & $24.79134$ \\
106 & 6 & $0.4659264079$ & $0.2536369954$ & $0.0060527760$ & ${+}{+}{-}$ & $0.006052$ & $[8.483,8.486]10^{2}$ & $(3,0)$ & $0.8341$ \\
107 & 1 & $0.32794838$ & $0.031746908$ & $0.0020272401$ & ${-}{-}{+}$ & $0.0020272401$ & $20701411$ & $(1,2)$ & $29.513069$ \\
108 & 1 & $0.29112942$ & $0.056055906$ & $1.5354504e-06$ & ${-}{-}{+}$ & $1.5354504e-06$ & $-49137.835$ & $(2,1)$ & $4.0205786$ \\
109 & 1 & $0.19867242$ & $0.1636047$ & $0.010933883$ & ${+}{+}{-}$ & $0.010933883$ & $-1.3886914e+08$ & $(2,1)$ & $171.91895$ \\
110 & 1 & $0.41096359$ & $0.16359713$ & $0.022939707$ & ${-}{-}{-}$ & $0.0084640177$ & $-52905606$ & $(2,1)$ & $18.751784$ \\
111 & 1 & $0.20372563$ & $0.13349315$ & $0.0012894281$ & ${-}{-}{+}$ & $0.0012894281$ & $180032.54$ & $(1,2)$ & $15.460378$ \\
112 & 3 & $0.4665555440$ & $0.2605708672$ & $0.0079572876$ & ${+}{-}{+}$ & $0.004345$ & $773916$ & $(1,2)$ & $22.92$ \\
113 & 1 & $0.27174202$ & $0.052373174$ & $3.1955342e-05$ & ${+}{-}{+}$ & $3.1955342e-05$ & $3993968$ & $(1,2)$ & $12.090499$ \\
114 & 1 & $0.39425117$ & $0.35482697$ & $8.851992e-21$ & ${-}{-}{+}$ & $8.851992e-21$ & $1.3292986e+09$ & $(1,2)$ & $113.09833$ \\
115 & 1 & $0.26155514$ & $0.046726851$ & $0.0011578108$ & ${+}{-}{+}$ & $0.0011578108$ & $-301692.22$ & $(2,1)$ & $5.9344749$ \\
116 & 1 & $0.40173286$ & $0.027771418$ & $2.466253e-17$ & ${+}{-}{+}$ & $2.466253e-17$ & $-9.5362446e+10$ & $(0,3)$ & $1.5351987$ \\
117 & 1 & $0.45932333$ & $0.39521539$ & $0.062384725$ & ${-}{-}{-}$ & $0.0017232174$ & $-1.7546e+10$ & $(2,1)$ & $423.16258$ \\
118 & 1 & $0.35636313$ & $0.056851041$ & $1.6638647e-05$ & ${-}{-}{+}$ & $1.6638647e-05$ & $513170.27$ & $(1,2)$ & $13.107899$ \\
119 & 1 & $0.26606904$ & $0.031545206$ & $0.00011348042$ & ${+}{-}{-}$ & $0.00011348042$ & $-1421766.2$ & $(2,1)$ & $4.1470631$ \\
120 & 1 & $0.42532324$ & $0.049111317$ & $0.0057308517$ & ${-}{-}{-}$ & $0.0057308517$ & $-992379.21$ & $(2,1)$ & $11.486271$ \\
121 & 1 & $0.12809031$ & $0.013399093$ & $0.010502104$ & ${-}{+}{-}$ & $0.0028969894$ & $-5.8007395e+10$ & $(2,1)$ & $576.72576$ \\
122 & 1 & $0.35951595$ & $0.27679757$ & $1.0882521e-06$ & ${-}{+}{-}$ & $1.0882521e-06$ & $-7494359$ & $(2,1)$ & $26.660092$ \\
123 & 3 & $0.4363477067$ & $0.1805930724$ & $0.0000092673$ & ${-}{-}{+}$ & $9.267\times10^{-6}$ & $[2.685,2.686]10^{6}$ & $(1,2)$ & $13.66$ \\
124 & 1 & $0.44494284$ & $0.011076737$ & $5.0538561e-20$ & ${+}{-}{-}$ & $5.0538561e-20$ & $-2391455.6$ & $(2,1)$ & $2.2036893$ \\
125 & 2 & $0.0692211816$ & $0.0284557094$ & $0.0098575113$ & ${-}{-}{+}$ & $0.001116$ & $[1.293,1.296]10^{7}$ & $(1,2)$ & $26.45$ \\
126 & 1 & $0.36825984$ & $0.050953011$ & $3.9127695e-06$ & ${-}{+}{-}$ & $3.9127695e-06$ & $-13005266$ & $(2,1)$ & $24.101292$ \\
127 & 1 & $0.16441296$ & $0.094551876$ & $0.0074236613$ & ${-}{+}{-}$ & $0.0074236613$ & $263386.66$ & $(1,2)$ & $6.7504884$ \\
128 & 6 & $0.4556662690$ & $0.1372246739$ & $0.0030054068$ & ${-}{-}{-}$ & $0.003005$ & $[1.055,1.058]10^{3}$ & $(3,0)$ & $1.362$ \\
129 & 1 & $0.35858906$ & $0.12969272$ & $9.2668403e-07$ & ${-}{-}{-}$ & $9.2668403e-07$ & $1137749.4$ & $(3,0)$ & $6.6600502$ \\
130 & 1 & $0.4360551$ & $0.21239564$ & $0.0084735606$ & ${+}{+}{+}$ & $0.0027902641$ & $1.2030281e+10$ & $(1,2)$ & $807.41139$ \\
131 & 1 & $0.30870612$ & $0.001501026$ & $0.00021557872$ & ${+}{-}{+}$ & $0.00021557872$ & $-53658.718$ & $(2,1)$ & $3.5766022$ \\
132 & 1 & $0.35310838$ & $0.14057456$ & $0.0070954936$ & ${-}{-}{+}$ & $0.0070954936$ & $1093334$ & $(1,2)$ & $9.3939756$ \\
133 & 6 & $0.2587447426$ & $0.1961589704$ & $0.0069010223$ & ${+}{-}{-}$ & $0.006901$ & $[-1.917,-1.849]10^{4}$ & $(2,1)$ & $0.9651$ \\
134 & 1 & $0.39680457$ & $0.34109672$ & $1.5676818e-07$ & ${-}{-}{-}$ & $1.5676818e-07$ & $-1.1928135e+08$ & $(2,1)$ & $257.48305$ \\
135 & 1 & $0.14504876$ & $0.069141804$ & $0.0087966119$ & ${+}{+}{-}$ & $0.0020314635$ & $-3.0385992e+08$ & $(2,1)$ & $278.91113$ \\
136 & 1 & $0.34265896$ & $0.16325666$ & $0.0096226232$ & ${-}{-}{+}$ & $0.0065230219$ & $8887392.4$ & $(1,2)$ & $32.735823$ \\
137 & 1 & $0.48337944$ & $0.03987403$ & $5.8634771e-06$ & ${+}{-}{+}$ & $5.8634771e-06$ & $-1983049.8$ & $(2,1)$ & $7.1007504$ \\
138 & 1 & $0.39236112$ & $0.20479984$ & $1.3536489e-08$ & ${+}{+}{-}$ & $1.3536489e-08$ & $2706628.1$ & $(3,0)$ & $8.7630598$ \\
139 & 1 & $0.34869813$ & $0.12397929$ & $0.041082686$ & ${-}{+}{-}$ & $0.00073123219$ & $-3.5635769e+08$ & $(2,1)$ & $11.410705$ \\
140 & 1 & $0.28518949$ & $0.012259068$ & $0.0013550564$ & ${+}{-}{+}$ & $0.0013550564$ & $-75707.004$ & $(2,1)$ & $3.3951474$ \\
141 & 1 & $0.30327171$ & $0.048845433$ & $4.8604675e-07$ & ${-}{+}{-}$ & $4.8604675e-07$ & $1.5549217e+08$ & $(1,2)$ & $71.307086$ \\
142 & 6 & $0.4593327659$ & $0.0860297229$ & $0.0058374860$ & ${-}{+}{-}$ & $0.001142$ & $[1.969,1.97]10^{4}$ & $(3,0)$ & $2.544$ \\
143 & 1 & $0.14702706$ & $0.062471289$ & $1.5914654e-07$ & ${-}{+}{+}$ & $1.5914654e-07$ & $-3636967.5$ & $(0,3)$ & $7.4528083$ \\
144 & 1 & $0.17777529$ & $0.0094859345$ & $0.0020532488$ & ${-}{-}{+}$ & $0.0020532488$ & $-7310166.9$ & $(2,1)$ & $42.273563$ \\
145 & 1 & $0.47951894$ & $0.03157122$ & $0.0036322973$ & ${+}{-}{-}$ & $0.0036322973$ & $-1.5986669e+09$ & $(2,1)$ & $218.45201$ \\
146 & 1 & $0.34383857$ & $0.06091017$ & $1.8507791e-06$ & ${+}{-}{-}$ & $1.8507791e-06$ & $-4.4009557e+09$ & $(2,1)$ & $2.8803233$ \\
147 & 1 & $0.43088453$ & $0.32802821$ & $0.0034295115$ & ${-}{-}{+}$ & $0.0034295115$ & $1817187.9$ & $(1,2)$ & $13.2493$ \\
148 & 6 & $0.2171683762$ & $0.0877400506$ & $0.0846904992$ & ${-}{+}{+}$ & $0.003049$ & $564464$ & $(1,2)$ & $32.49$ \\
149 & 1 & $0.39945576$ & $0.30315858$ & $0.00066307434$ & ${+}{+}{+}$ & $0.00066307434$ & $1.133515e+08$ & $(1,2)$ & $34.27558$ \\
150 & 1 & $0.37378167$ & $0.16876787$ & $5.167874e-07$ & ${-}{+}{+}$ & $5.167874e-07$ & $-14463246$ & $(0,3)$ & $12.355968$ \\
151 & 1 & $0.1911798$ & $0.077752905$ & $0.0065629254$ & ${-}{+}{+}$ & $0.0065629254$ & $9446137.3$ & $(1,2)$ & $9.2709859$ \\
152 & 1 & $0.39673071$ & $0.21294495$ & $2.2938111e-20$ & ${+}{+}{+}$ & $2.2938111e-20$ & $3.7063283e+08$ & $(1,2)$ & $22.235774$ \\
153 & 1 & $0.38946024$ & $0.1811443$ & $0.043608006$ & ${+}{-}{+}$ & $0.0036727748$ & $676334.22$ & $(1,2)$ & $9.9462474$ \\
154 & 1 & $0.47250448$ & $0.20556752$ & $0.00063530987$ & ${-}{-}{-}$ & $0.00063530987$ & $-2.5552859e+09$ & $(2,1)$ & $449.04498$ \\

\end{longtable}
\end{center}

\section{Reduction and reconstruction}\label{sec:si-reduction}

Let $x(t)=\Phi_t(x_0)$ be a periodic orbit as in Definition~\ref{def:reduced}, and write $B=(H,J)$, $\Sigma=B^{-1}(B(x_0))$, $N_x=\Span\{X(x),\xi_a(x)\}$ and $\mathcal{G}=\{R_a(\varphi)\}$ for the circle of rotations about $a=J_0/|J_0|$.

\begin{slemma}\label{lem:reduction}
Assume that $DB$ has rank four along the orbit and that $X$ and $\xi_a$ are linearly independent there. Then:
\begin{enumerate}[label=\textup{(\roman*)}]
\item Near the orbit, $\Sigma$ is an eight-dimensional analytic submanifold and $\ker(\Omega|_{T_x\Sigma})=N_x$ for $x\in\Sigma$.
\item The reduced return map $P$ of Definition~\ref{def:reduced} is well defined, analytic and symplectic for $\Omega|_S$, and different sections give symplectically conjugate maps.
\item The eigenvalues of $D\Phi_T(x_0)$, counted with algebraic multiplicity, are the six eigenvalues of $DP(x_0)$ and the eigenvalue $1$ with multiplicity six. The vectors $X(x_0)$ and $\xi_b(x_0)$, $b\in\R^3$, are eigenvectors for the eigenvalue $1$, and the generator $Z(x)=(q,-w/2)$ of the scaling $(q,w)\mapsto(\lambda q,\lambda^{-1/2}w)$ satisfies $D\Phi_T(x_0)Z(x_0)=Z(x_0)-\tfrac32T\,X(x_0)$, so the eigenvalue $1$ has a Jordan block of size at least two.
\item Let $\mathcal{T}\subset S$ be a $P$-invariant embedded torus on which $P$ is conjugate to a translation with a rotation vector $v$ satisfying $|e^{2\pi\ii k\cdot v}-1|\ge\gamma|k|_1^{-\nu}$ for $0\ne k\in\Z^3$, by a conjugacy of class $C^\ell$ with $\ell>\nu+4$. Then $\mathcal{G}\cdot\Phi_{\R}(\mathcal{T})=\{R_a(\varphi)\Phi_t(y):y\in\mathcal{T},\,t,\varphi\in\R\}$ is a compact invariant subset of $\Sigma$; its image in the reduced space $\Sigma/\mathcal{G}$ is an invariant four-torus of the reduced flow, and it is itself a torus of dimension five on which every motion is quasi-periodic.
\item If $E\subset S$ is a union of such tori with positive measure in every neighbourhood of $x_0$ and density one at $x_0$, then $\mathcal{G}\cdot\Phi_{\R}(E)$ has positive measure in $\Sigma$ and density one at every point of the orbit.
\end{enumerate}
\end{slemma}

For the 48 orbits with mass continuation the two hypotheses are part of the certificates: the checker certifies an invertible $4\times4$ minor of $DB$ and an invertible $2\times2$ minor of $(X,\xi_a)$ after elimination, and the second implementation gives $|J|>\JnormMin$. For every other orbit in Theorem~\ref{thm:linear}, $J\ne0$ and changing shape exclude a relative equilibrium. Indeed, if $b\cdot\dd J=0$ for some nonzero $b\in\R^3$, then the infinitesimal rotation about $b$ vanishes. All relative positions and momenta would then be parallel to $b$, forcing $J=0$. Thus $\dd J$ is surjective. If $\dd H$ were a linear combination of the components of $\dd J$, the Hamiltonian vector field would generate a rigid rotation, contrary to the varying ratio of squared distances. This gives the required rank and independence.

\begin{proof}
(i) Rank four gives the submanifold. The Hamiltonian vector fields of $H$, $J_1$, $J_2$, $J_3$ are $X$ and the three rotation generators $\xi_{e_k}$, and they span the $\Omega$-orthogonal of $T_x\Sigma=\ker DB(x)$. A vector of this span lies in $T_x\Sigma$ exactly when its $J$-derivative vanishes; since $DJ(x)\,\xi_b(x)=b\times J$, the rotation generators in $T_x\Sigma$ are the multiples of $\xi_a$, and $DB\,X=0$ by conservation. Hence $T_x\Sigma\cap(T_x\Sigma)^{\Omega}=N_x$.

(ii) The map $(t,\varphi,x)\mapsto R_a(\varphi)\Phi_t(x)$ is analytic near $(T,0,x_0)$ because the orbit avoids collisions. The section $S$ has codimension two in $\Sigma$ and is transverse to $N_{x_0}$, the derivative in $(t,\varphi)$ at $(T,0,x_0)$ is $(X(x_0),\xi_a(x_0))$, and the implicit function theorem gives unique analytic $t(x)$, $\varphi(x)$. The derivative of $P$ differs from $DR_a(\varphi)D\Phi_t$ by multiples of $X$ and $\xi_a$, which pair to zero with $T\Sigma$; as $R_a(\varphi)$ and $\Phi_t$ preserve $\Omega$ and $\Sigma$, $P^*(\Omega|_S)=\Omega|_S$. Two sections are related by sliding along $N$, which is a symplectic local diffeomorphism between them commuting with the returns.

(iii) The map $D\Phi_T(x_0)$ preserves $W=T_{x_0}\Sigma$ and induces the identity on $\R^{12}/W$, since $B\circ\Phi_T=B$; it fixes $X(x_0)$ and $\xi_a(x_0)$ because $\Phi_T$ commutes with the flow and with rotations about the fixed axis $a$. On $W/N_{x_0}$ it induces a map conjugate to $DP(x_0)$ through the identification $T_{x_0}S\cong W/N_{x_0}$. This accounts for all twelve dimensions. Since $\Phi_T$ commutes with every rotation and fixes $x_0$, it fixes each $\xi_b(x_0)$. With $\mathcal{D}_\lambda(q,w)=(\lambda q,\lambda^{-1/2}w)$ one has $\mathcal{D}_\lambda\circ\Phi_t=\Phi_{\lambda^{3/2}t}\circ\mathcal{D}_\lambda$, and differentiation at $\lambda=1$, $t=T$ gives the relation for $Z$; as $X(x_0)\ne0$ is an eigenvector, $Z(x_0)$ is a generalised eigenvector of rank two.

(iv) Every point of $\mathcal{G}\cdot\Phi_{\R}(\mathcal{T})$ is obtained from a point of $\mathcal{T}$ by flowing for a time in $[0,t(y)]$ and rotating, so the set is compact, and it is invariant under the flow and under $\mathcal{G}$. In the reduced space it is the suspension of $P|_{\mathcal{T}}$ with roof function $t|_{\mathcal{T}}$, an invariant four-torus. If the orbit meets $\mathcal{G}x_0$ before time $T$, as the choreography does at $T/2$, let $Q'$ be the reduced return to $S$ near the first such time; then $P$ is a power of $Q'$, the images of $\mathcal{T}$ under the powers of $Q'$ are tori on which $P$ acts minimally, and any two of them are equal or disjoint. The flow-out is then the suspension of the first return of $Q'$ to $\mathcal{T}$, which commutes with the minimal translation $P|_{\mathcal{T}}$ and is therefore itself a translation, by a vector with the same Diophantine exponent; in all cases the set is an embedded four-torus, and we argue with this return in place of $P$. Let $\Psi:\T^3\to\mathcal{T}$ be the conjugacy, $P\circ\Psi=\Psi\circ(\,\cdot+v)$, of class $C^\ell$. Write the return time and the rotation angle of one return as functions of $\theta\in\T^3$, so that $R_a(\varphi(\theta))\Phi_{t(\theta)}(\Psi(\theta))=\Psi(\theta+v)$; both are of class $C^\ell$, since $\Psi$ is and $t$, $\varphi$ are analytic on $S$. They satisfy cohomological equations over the \emph{same} translation,
\[
g(\theta+v)-g(\theta)=\bar t-t(\theta),\qquad f(\theta+v)-f(\theta)=\bar\varphi-\varphi(\theta),
\]
with $\bar t$, $\bar\varphi$ the averages, and because $\ell>\nu+4$ both have solutions $g$, $f$ of class $C^1$. The two equations are solved side by side on $\T^3$, not one after the other, so no smoothness is lost between them. Put $\Xi(\theta,s,\psi)=R_a(\psi+f(\theta))\Phi_{s+g(\theta)}(\Psi(\theta))$. Since rotations about $a$ commute with the flow, $\Xi(\theta+v,s,\psi)=\Xi(\theta,s+\bar t,\psi+\bar\varphi)$ and $\Xi(\theta,s,\psi+2\pi)=\Xi(\theta,s,\psi)$, so $\Xi$ descends to the quotient of $\T^3\times\R\times\R$ by the lattice generated by $(v,-\bar t,-\bar\varphi)$ and $(0,0,2\pi)$, a torus of dimension five, and carries the flow $\dot s=1$, a linear flow, onto the flow of the equations of motion. The induced map is injective and $C^1$ with injective derivative, because $\mathcal{G}$ acts freely near the orbit and $S$ is transverse to $N$; so $\mathcal{G}\cdot\Phi_{\R}(\mathcal{T})$ is an embedded five-torus with a linear flow, and every motion on it is quasi-periodic with at most five frequencies~\cite{wulff2002hamiltonian}. (In the reduced space $\Sigma/\mathcal{G}$, a tubular neighbourhood of the reduced periodic orbit is homotopy equivalent to a circle; its preimage in $\Sigma$, a neighbourhood of $\mathcal{G}\cdot x(\R)$, is a trivial circle bundle over it and is homotopy equivalent to a two-torus.)

(v) The map $(y,t,\varphi)\mapsto R_a(\varphi)\Phi_t(y)$ from $S\times(-\epsilon,\epsilon)^2$ to $\Sigma$ is a local analytic diffeomorphism at $(x_0,0,0)$, by transversality of $S$ to $N_{x_0}$. It carries $E\times(-\epsilon,\epsilon)^2$ into $\mathcal{G}\cdot\Phi_{\R}(E)$. Products with intervals and local diffeomorphisms preserve positive measure and density one, a set containing a set of density one at a point has density one there, and the flow $\Phi_t$, which preserves $\Sigma$ and the invariant set, transports both properties along the orbit.
\end{proof}

\begin{remark}
The hypotheses of Lemma~\ref{lem:kam} are open conditions and the reduced return map depends analytically on the level $(H,|J|)$, while the direction of $J$ is immaterial by rotation invariance. Since the eigenvalues of $DP(x_0)$ differ from $1$, the fixed point of $P$ continues to all nearby levels, in general as a relative periodic orbit, periodic up to a rotation about $J$, and the conclusions of Theorem~\ref{thm:kam} hold for it on every level close to $(H_0,J_0)$.
\end{remark}

\begin{proof}[Proof of Corollary~\ref{cor:fullkam}]
Write $b=B(x)\in\R^4$ for the level and $b_0=B(x_0)$. Near $x_0$ choose analytic coordinates $x=\sigma(b,s)$, $s\in\R^6$, such that $s\mapsto\sigma(b,s)$ parametrises a section $S_b$ of the level $\Sigma_b=B^{-1}(b)$ transverse to $N$, with $S_{b_0}=S$; this is possible because $DB$ has rank four and the sections may be taken as the rotated copies, by the rotation carrying $J_0/|J_0|$ to $J/|J|$, of sections of the levels with $J$ parallel to $J_0$. Let $P_b$ be the reduced return map of $S_b$ and $s_b$ its fixed point from the Remark, both analytic in $b$ on a compact neighbourhood $V$ of $b_0$, and assume $V$ so small that $P_b$ satisfies (a)--(c) of Lemma~\ref{lem:kam} at $s_b$ for every $b\in V$.

\emph{A Borel set of tori.} For rational $\gamma,R>0$ let $F_{\gamma,R}$ be the set of $(b,s)$ with $b\in V$ and $|s-s_{b_0}|\le R^{-1}$ for which there are $v\in\R^3$ with $|e^{2\pi\ii k\cdot v}-1|\ge\gamma|k|_1^{-5}$ for all $0\ne k\in\Z^3$ and an embedding $\Psi:\T^3\to\R^6$ with image in the closed ball of radius $R^{-1}$ about $s_{b_0}$, $s\in\Psi(\T^3)$, $P_b\circ\Psi=\Psi\circ(\,\cdot+v)$, $C^{12}$ norm and $\frac1{10}$-H\"older constant of the twelfth derivatives at most $R$, and $|\Psi(\theta)-\Psi(\theta')|\ge R^{-1}\dist(\theta,\theta')$. Take $R$ large enough that the ball lies in the domain of every $P_b$, $b\in V$. Each $F_{\gamma,R}$ is closed: if $(b_n,s_n)\to(b,s)$ with data $(v_n,\Psi_n)$, then by the Arzel\`a--Ascoli theorem a subsequence has $v_n\to v$ and $\Psi_n\to\Psi$ in $C^{12}$; the bounds, the Diophantine condition and $s\in\Psi(\T^3)$ pass to the limit, and $P_b\circ\Psi=\Psi\circ(\,\cdot+v)$ by continuity of $(b,s)\mapsto P_b(s)$. Hence $F=\bigcup_{\gamma,R}F_{\gamma,R}$ is a Borel set.

\emph{Every level contributes.} For $b\in V$, Theorem~\ref{thm:kam} applied to $P_b$ gives invariant tori in every neighbourhood of $s_b$, with conjugacies of class $C^{\beta\lambda}$, $\beta\lambda=7\sqrt3>12+\frac1{10}$, whose union has positive measure in every neighbourhood of $s_b$. Each such torus is the image of a compact embedded manifold, so its conjugacy has finite $C^{12}$ norm, H\"older constant and inverse Lipschitz constant, and lies in some $F_{\gamma,R}$. So the slice $F^b=\{s:(b,s)\in F\}$ has positive six-dimensional measure in every neighbourhood of $s_b$. Given a neighbourhood $W$ of $(b_0,s_{b_0})$, every $b$ near $b_0$ has $(b,s_b)\in W$ by continuity, so $F^b\cap W^b$ has positive measure for all $b$ in a set of positive measure, and Fubini's theorem gives $F\cap W$ positive ten-dimensional measure.

\emph{Back to phase space.} The map $\Theta(b,s,t,\varphi)=R_{a(b)}(\varphi)\,\Phi_t(\sigma(b,s))$, $a(b)=J/|J|$, is a local analytic diffeomorphism at $(b_0,s_{b_0},0,0)$ from twelve dimensions onto a neighbourhood of $x_0$, since $D\Theta$ there has the independent parts $\partial_b\sigma$ (transverse to $\Sigma$), $T_{x_0}S$ and $N_{x_0}$. So $\Theta\big((F\cap W)\times(-\epsilon,\epsilon)^2\big)$ has positive measure, and it lies in the given neighbourhood of $x_0$ when $W$ and $\epsilon$ are small. Each of its points lies on the flow-out of a $P_b$-invariant torus with a Diophantine rotation vector and a conjugacy of class $C^{12}$; the proof of Lemma~\ref{lem:reduction}(iv) uses only the reduced return map and applies verbatim on the level $b$, where the fixed point of $P_b$ is a relative periodic orbit, so this flow-out is an invariant five-torus with quasi-periodic motion. The flow preserves Lebesgue measure and carries the set along the orbit, which gives the statement near every point of the orbit. For the energy surface, run the same argument with $b$ restricted to $\{H=H_0\}$, a three-dimensional family of levels, and $\Theta$ a local diffeomorphism onto the energy surface.
\end{proof}

\begin{remark}\label{rem:masskam}
The reduced return map also depends analytically on the masses, and along the families of Theorem~\ref{thm:mass} hypothesis (a) of Lemma~\ref{lem:kam} holds at every member. Hypotheses (b) and (c) are open, so they hold for all masses in some neighbourhood of $(1,1,1)$, and for these masses the conclusions of Theorem~\ref{thm:kam} and Corollary~\ref{cor:fullkam} hold for the continued orbit. We have not certified (b) and (c) away from equal masses, so this neighbourhood is not explicit.
\end{remark}

\section{The KAM criterion at an elliptic fixed point}\label{sec:si-kam}

\subsection{Birkhoff normal form and conventions}
Let $F$ satisfy (a) and (b) of Lemma~\ref{lem:kam}. Choose $\omega_j\in(0,\tfrac12)$ so that $\mu_j=e^{2\pi\ii\omega_j}$ lies in the upper half-plane, and eigenvectors $v_j=a_j+\ii b_j$ of $DF(x_*)$ for $\mu_j$. The Krein sign $\sigma_j\in\{\pm1\}$ is the sign of $\Omega(a_j,b_j)$, and we normalise $\Omega(a_j,b_j)=\sigma_j/2$. Distinct pairs are $\Omega$-orthogonal, so in the real coordinates defined by $x=\sum_j(v_jz_j+\bar v_j\bar z_j)$, $z_j=x_j+\ii y_j$, the form at the fixed point is
\begin{equation}\label{eq:polar}
-2\sum_j\sigma_j\,\dd x_j\wedge \dd y_j=\sum_j \dd\theta_j\wedge \dd I_j,\qquad \theta_j=\frac{\arg z_j}{2\pi},\quad I_j=2\pi\sigma_j|z_j|^2 .
\end{equation}
By Moser's path method there are analytic Darboux coordinates with this linear part. In them, the homological equations at map degrees two and three have the denominators $\mu^{\alpha}\bar\mu^{\beta}-\mu_j$ with $|\alpha|+|\beta|\in\{2,3\}$, which are nonzero by (b) except for the resonant monomials $z_j|z_l|^2$. Two symplectic changes of coordinates, time-one maps of homogeneous polynomial Hamiltonians of degrees three and four, therefore bring $F$ to the form
\begin{equation}\label{eq:bnf}
z_j\longmapsto\mu_j z_j\Big(1+\sum_l d_{jl}|z_l|^2\Big)+O(|z|^4),\qquad d_{jl}\in\ii\R,
\end{equation}
and the cubic part is generated by a real quadratic form in the actions. In the variables~\eqref{eq:polar} this is the normal form~\eqref{eq:normalform} with
\begin{equation}\label{eq:tau}
\tau_{jl}=\frac{\sigma_l}{4\pi^2}\,\operatorname{Im} d_{jl},
\end{equation}
a real symmetric matrix, the \emph{twist matrix}. The angles are measured in turns and the actions $I_j$ carry the sign $\sigma_j$. With nonnegative actions and oriented angles the twist matrix becomes $\operatorname{diag}(\sigma)\,\tau\operatorname{diag}(\sigma)$, and with angles in radians and the conjugate actions $I_j/2\pi$ it is multiplied by $4\pi^2$; both changes preserve the nonsingularity of $\tau$. Under the scaling $q\mapsto\lambda q$, $w\mapsto\lambda^{-1/2}w$ of the three-body problem the actions acquire a factor $\sqrt\lambda$ and $\tau$ a factor $1/\sqrt\lambda$, while the frequencies are unchanged.

\subsection{Shang's theorem}
We use Theorem~1.1 of~\cite{shang1996note} (journal version~\cite{shang2000note}). Let $D\subset\R^n$ be a bounded open set and consider an exact symplectic map of $D\times\T^n$, $\T^n=\R^n/2\pi\Z^n$, given by a mixed generating function $H_0(p')+h(p',q)$:
\[
p'=p-\partial_q h(p',q),\qquad q'=q+\nabla H_0(p')+\partial_{p'}h(p',q).
\]
Assume that $H_0$ is analytic on a complex neighbourhood $D+r$ and that its frequency map $w=\nabla H_0$ satisfies $b|p_1-p_2|\le|w(p_1)-w(p_2)|\le B|p_1-p_2|$ for $p_1,p_2\in D+r$ with $|p_1-p_2|\le r$ (Shang writes $\theta,\Theta$ for $b,B$, and $\tau$ for the Diophantine exponent, which we call $\nu$). Fix $\nu>n+1$, $\lambda>\nu+1$ and $\alpha>1$ outside $\Lambda=\{i/\lambda+j:\ i,j\in\Z_{\ge0}\}$. There is $\delta_0>0$, depending on $n,\nu,\lambda,\alpha$, such that for $0<\gamma\le\min(1,\tfrac12 rB)$ the smallness condition
\begin{equation}\label{eq:shang17}
\|h\|_{\alpha\lambda+\lambda+\nu;\,\gamma/B}\le\delta_0\,\gamma^2\,b\,B^{-2}
\end{equation}
(equation (1.7) of~\cite{shang1996note}; $\|u\|_{k;\varrho}$ is the $C^k$ norm of $u\circ\chi_\varrho$ on $\chi_\varrho^{-1}(D\times\T^n)$, where $\chi_\varrho(x,q)=(\varrho x,q)$ stretches the actions, and the anisotropic norms $\|\cdot\|_{k,l;\varrho}$ below are formed in the same way) implies: there are a closed set $D_\gamma\subset D$, a surjective map $\omega_\gamma:D_\gamma\to\mathcal{O}_\gamma$ of class $C^{\alpha+1}$ and an injection $\Psi:D_\gamma\times\T^n\to\R^n\times\T^n$ of class $C^{\alpha,\alpha\lambda}$, both in the sense of Whitney, with $F\circ\Psi=\Psi\circ R$, $R(p,q)=(p,q+\omega_\gamma(p))$. Here $\mathcal{O}_\gamma$ is the set of $v\in w(D)$ at distance at least $2\gamma$ from the boundary with $|e^{\ii k\cdot v}-1|\ge\gamma|k|_1^{-\nu}$ for all $0\ne k\in\Z^n$. If moreover $h\in C^{\beta\lambda+\lambda+\nu}$ with $\alpha\le\beta\notin\Lambda$, the estimate (1.10) of~\cite{shang1996note}, part of the conclusion, gives
\begin{equation}\label{eq:shang110}
\max\bigl\{\|\chi^{-1}_{\gamma/B}\circ(\Psi-\mathrm{id})\|_{\beta,\beta\lambda;\gamma/B},\ \gamma^{-1}\|\omega_\gamma-w\|_{\beta+1;\gamma/B}\bigr\}\le c_5\,\gamma^{-2}B\,\|h\|_{\beta\lambda+\lambda+\nu;\gamma/B}.
\end{equation}
Shang's introduction names the small-twist problem, in which $b$, $B$ and $\gamma$ all carry a small factor, as a problem these explicit estimates address; this is the regime near an elliptic fixed point.

\subsection{Proof of Lemma~\ref{lem:kam}}
We take $n=3$, $\nu=5$, $\lambda=7$, $\alpha=\sqrt2$ and $\beta=\sqrt3$, both outside $\Lambda\subset\mathbb{Q}$.

\emph{Scaling.} Let $D=\{p\in\R^3:1<\sigma_jp_j<2\}$ and, for small $\rho>0$, put $I=\rho^2p$ and $q=2\pi\theta$. In the Cartesian variables $\zeta=z/\rho$, which range over a fixed compact set away from the coordinate hyperplanes $\{z_j=0\}$, the map is $\zeta_j\mapsto\mu_j\zeta_j(1+\rho^2\sum_ld_{jl}|\zeta_l|^2)+O(\rho^3)$, with the remainder small in every fixed $C^k$ norm because the Taylor series of $F$ converges on a ball. The polar coordinates are analytic on a neighbourhood of this compact set, and $\operatorname{Re}d_{jl}=0$; hence
\begin{equation}\label{eq:scaled}
p'=p+O(\rho^3),\qquad q'=q+2\pi\omega+2\pi\rho^2\tau p+O(\rho^3)
\end{equation}
on a neighbourhood of $\bar D\times\T^3$, in every fixed $C^k$ norm.

\emph{Generating function.} The map is exact: the primitive $\sum_jI_j\,\dd\theta_j=\sum_j\sigma_j(x_j\dd y_j-y_j\dd x_j)$ is smooth on a ball around $x_*$, so the closed form $F^*\eta-\eta$ is exact there for any primitive $\eta$ of the symplectic form, and after rescaling $p'\,\dd q'-p\,\dd q=\dd V$ with a single-valued $V$. Since $p'=p+O(\rho^3)$ in $C^1$, we can solve for $p$ as a function of $(p',q)$ on a slightly smaller box containing $\bar D$; the function $p'\cdot(q'-q)-V$, with the lift of $q'-q$ close to $2\pi\omega$, has differential $(q'-q)\,\dd p'+(p-p')\,\dd q$ and is a mixed generating function. Write it as $H_0(p')+h(p',q)$ with
\[
H_0(p')=2\pi\,\omega\cdot p'+\pi\rho^2\,p'^{\mathsf T}\tau p' .
\]
By~\eqref{eq:scaled} the gradient of $h$ is $O(\rho^3)$ in every fixed $C^k$ norm, and after adjusting an additive constant so is $h$.

\emph{Smallness.} The frequency map $w(p)=2\pi\omega+2\pi\rho^2\tau p$ is affine, so the Lipschitz bounds hold on every complex neighbourhood with $b=2\pi\rho^2/\|\tau^{-1}\|_\infty$ and $B=2\pi\rho^2\|\tau\|_\infty$, where $|\cdot|$ is the maximum norm on $\R^3$ and $\|\cdot\|_\infty$ the induced operator norm (the last column of Table~\ref{tab:kam}), positive because $\det\tau\ne0$. Put $\gamma=c\rho^2$ with a small constant $c$. Then $\gamma/B=c/(2\pi\|\tau\|)$ is independent of $\rho$, the stretched norm in~\eqref{eq:shang17} is at most the ordinary $C^k$ norm of $h$ (inequality (1.6) of~\cite{shang1996note}, as $\gamma/B\le1$), which is $O(\rho^3)$, and the right-hand side of~\eqref{eq:shang17} equals $\delta_0c^2\rho^4\,b\,B^{-2}=\mathrm{const}\cdot\rho^2$. Hence~\eqref{eq:shang17} holds for all sufficiently small $\rho$, and $\gamma\le\min(1,\tfrac12rB)$ holds for small $c$. By~\eqref{eq:shang110} with $\beta=\sqrt3$, the right-hand side is $O(\rho^{-4}\cdot\rho^2\cdot\rho^3)=O(\rho)$: in the stretched variables, $\Psi$ is $O(\rho)$-close to the identity and $\omega_\gamma$ is $O(\gamma\rho)$-close to $w$ in the Whitney $C^1$ sense.

\emph{Positive measure.} The image $w(D)$ is a parallelepiped of size of order $\rho^2$; fix $d>0$ so that it contains a ball $\mathcal{B}$ of radius $d\rho^2$, and let $\mathcal{B}'$ be the concentric ball of half the radius. For small $c$ every point of $\mathcal{B}'$ is at distance at least $2\gamma$ from the boundary of $w(D)$. Since $|e^{\ii x}-1|\ge\frac2\pi\dist(x,2\pi\Z)$, for fixed $k\ne0$ the points of $\mathcal{B}'$ violating the Diophantine condition lie in slabs $\{|k\cdot v-2\pi j|<\frac\pi2\gamma|k|_1^{-\nu}\}$ of width $O(\gamma|k|_1^{-\nu-1})$, of which $O(1+\rho^2|k|_1)$ meet $\mathcal{B}'$. Their total measure relative to $\mathcal{B}'$ is
\[
O\Big(\sum_{k\ne0}\frac{\gamma|k|_1^{-\nu-1}(1+\rho^2|k|_1)}{d\rho^2}\Big)=O\Big(\frac cd\sum_{k\ne0}\big(|k|_1^{-6}+|k|_1^{-5}\big)\Big)=O(c),
\]
since the number of $k\in\Z^3$ with $|k|_1=N$ is $O(N^2)$. For small $c$ the set $\mathcal{O}_\gamma\cap\mathcal{B}'$ has positive measure. As $\omega_\gamma$ is locally Lipschitz and maps $D_\gamma$ onto $\mathcal{O}_\gamma$, the set $D_\gamma$ has positive measure, and as $\Psi$ is $C^1$-close to the identity in the Whitney sense it is locally bi-Lipschitz on $D_\gamma\times\T^3$, so its image has positive six-dimensional measure.

\emph{The tori.} Each $\Psi(\{p\}\times\T^3)$, $p\in D_\gamma$, is an embedded invariant torus on which $F$ is conjugate to the translation by the Diophantine vector $\omega_\gamma(p)$, through $\theta\mapsto\Psi(p,\theta)$, which is of class $C^{12}$ because $\beta\lambda=7\sqrt3>12$. The pullback of the symplectic form to the torus is invariant under this minimal translation, hence constant; since the form is exact near $x_*$, its periods vanish and the constant is zero, so the torus is Lagrangian. Undoing the scalings, the tori lie at distance $O(\rho)$ from $x_*$; letting $\rho\to0$ gives tori in every neighbourhood of $x_*$, and their union has positive measure in every neighbourhood.

\emph{Density one.} Replace the box by the truncated simplex $D_\epsilon=\{p:\ \sigma_jp_j>\epsilon,\ \sum_j\sigma_jp_j<1-\epsilon\}$, $0<\epsilon<\tfrac14$. Up to a null set, the full simplex ($\epsilon=0$) corresponds to the ball $2\pi\sum_j|z_j|^2<\rho^2$ in normal-form coordinates, with volume element a constant times $\rho^6\,\dd p\,\dd q$. The estimates above hold on a slightly enlarged compact sector for each fixed $\epsilon$, and the boundary layer and resonant slabs in $w(D_\epsilon)$ have relative volume $O_\epsilon(c)$, by the same count and the linearity of the boundaries. By~\eqref{eq:shang110} and surjectivity, the image of the frequency parametrisation has volume at least $(1-O_\epsilon(c))|D_\epsilon|$; the Lipschitz bounds $1+O(\rho)$ for $w^{-1}\circ\omega_\gamma$ on $D_\gamma$ and for $\Psi^{-1}$, applied on countably many measurable pieces of small diameter, transfer this proportion first to $D_\gamma$ and then to the phase-space volume of the union of tori, up to a factor $1-o(1)$ as $\rho\to0$. The constants are chosen in this order. Given $\eta>0$, first fix $\epsilon\in(0,\tfrac14)$ so that the truncated simplex $D_\epsilon$ corresponds to a proportion at least $1-\eta$ of the ball; then fix $c>0$ so that the boundary layer and the resonant slabs have relative volume $O_\epsilon(c)\le\eta$; then there is $\rho_0=\rho_0(\eta,\epsilon,c)>0$ such that for every $\rho\in(0,\rho_0]$ the smallness condition~\eqref{eq:shang17} holds and the factor $1-o(1)$ above is at least $1-\eta$. For every such $\rho$ the union of the invariant tori constructed at scale $\rho$ fills a proportion at least $(1-\eta)^3$ of the ball $2\pi\sum_j|z_j|^2<\rho^2$. Hence the lower density of the union of all tori at $x_*$ is at least $(1-\eta)^3$ for every $\eta>0$, that is, the union has density one at $x_*$. The coordinate changes are analytic diffeomorphisms and preserve density one. \qed

\section{The twist matrix from non-Darboux slices}\label{sec:si-twist}

\paragraph{Resonant coefficients are chart independent.}
The verifier computes the cubic jet of the reduced return map in slice coordinates that are symplectic to first order, in general non-Darboux. Let $u=(z_1,\bar z_1,z_2,\bar z_2,z_3,\bar z_3)$ be the complex eigencoordinates of~\eqref{eq:polar} and write the computed map as $u\mapsto\Lambda u+\mathsf B(u)+\mathsf C(u)+O(|u|^4)$ with $\Lambda=\operatorname{diag}(\mu_1,\bar\mu_1,\ldots)$ and $\mathsf B,\mathsf C$ homogeneous of degrees two and three. Call this map $F_{\mathrm c}$. The composite coordinate change from a symplectic normal form $N=\Lambda u+N_3+O(|u|^4)$ back to this chart has the form $\mathcal H(u)=u+\mathcal H_2(u)+\mathcal H_3(u)+\cdots$, for Darboux and non-Darboux charts alike. The conjugacy equation $F_{\mathrm c}\circ\mathcal H=\mathcal H\circ N$ at degree two has the unique solution
\[
(\mathcal H_2)_{j,\alpha}=\frac{\mathsf B_{j,\alpha}}{\Lambda^{\alpha}-\Lambda_j},
\]
and at degree three $N_3-(\mathsf C+D\mathsf B\,\mathcal H_2)=\Lambda\mathcal H_3-\mathcal H_3\circ\Lambda$, which vanishes on every resonant coefficient. Therefore the resonant coefficients
\[
d_{jl}=\mu_j^{-1}\,[z_jz_l\bar z_l]\,(\mathsf C+D\mathsf B\,\mathcal H_2)_{z_j}
\]
can be read off in any chart tangent to the symplectic eigenframe, and~\eqref{eq:tau} gives $\tau$. The verifier checks that the real parts of the enclosures of $d_{jl}$ contain zero, intersects the enclosures of $\tau_{jl}$ and $\tau_{lj}$, and evaluates $\det\tau$ by interval arithmetic.

\paragraph{The symmetry shortcut.}
If $\Phi_{T/m}(x_0)=Gx_0$ with $G=\epsilon R_a(2\pi k/m)\mathcal S$ and $G^m=1$, let $Q$ be the reduced map that follows the flow for time near $T/m$, applies $G^{-1}$ and returns to the initial slice. Because $G$ is symplectic, preserves $\Sigma$ and commutes with the flow and with rotations about $a$, the time and rotation corrections in a composition can be moved to the end and added, and local uniqueness gives $P=Q^m$ as germs. Multiple eigenvalues of $DQ$, eigenvalues off the unit circle, or a resonance of $Q$ up to order four would give the same for $P$, so $Q$ satisfies (a) and (b). If $Q$ multiplies $z_j$ by $\mu_j(1+\sum_ld_{jl}|z_l|^2)$ in normal form, then $Q^m$ multiplies it by $\mu_j^m(1+m\sum_ld_{jl}|z_l|^2)$, so the twist of the full return is $\tau_{jl}=(m\sigma_l/4\pi^2)\operatorname{Im}d_{jl}$, where the eigenvalue $\mu_j$ of $Q$ is chosen with $\mu_j^m$ in the upper half-plane. The verifier also computes the cubic jet of $P$ directly from that of $Q$ and confirms the result entry by entry.

\paragraph{The choreography in numbers.}
For entry~\ChorEntry{} the frequencies in turns are
\[
\omega\approx(\ChorOmegaA,\ \ChorOmegaB,\ \ChorOmegaC),
\]
the Krein signs are $\ChorSigns$, the smallest fourth-order distance $\dist(k\cdot\omega,\Z)$ exceeds $\ChorGap$ and is attained at $k=\pm\ChorGapK$, and
\[
\tau_{\ChorEntry}\approx\begin{pmatrix}\ChorTauAA&\ChorTauAB&\ChorTauAC\\ \ChorTauBA&\ChorTauBB&\ChorTauBC\\ \ChorTauCA&\ChorTauCB&\ChorTauCC\end{pmatrix},\qquad \det\tau_{\ChorEntry}\approx\ChorDet,
\]
with \ChorNpos{} positive and \ChorNneg{} negative eigenvalues. For the earlier KAM records, the frequency enclosures have width below $6.23\times10^{-21}$ turns. Among those earlier records, the twist determinant is positive for 41 orbits and negative for 39. Their counts for $n_+=0,1,2,3$ are 4, 33, 35 and 8, respectively. Their Krein signs are mixed for 63 orbits and all equal for 17. Across all 154 certificates, in their respective units, every orbit satisfies $1/\|\tau^{-1}\|_\infty>0.0260$. The smallest certified lower bound occurs at $O_{95}$.

\section{Continuation and the proof of Corollary~\ref{cor:continuation}}\label{sec:si-continuation}

We give the full-period construction for the 48 orbits with mass continuation. Section~\ref{sec:longperiod} supplies the reversible construction for the other 106, for which the argument from the reduced multipliers onwards is identical. Fix one of the 48, with initial state $x_0$ and least period $T_0$; write $a(x)=J(x)/|J(x)|$ and measure rotation angles in turns, $R_a(s)$ denoting the rotation by $2\pi s$.

\emph{A family of relative returns.} In the eight closing equations of the shooting system, replace the target $x$ by $R_{a(x)}(s)x$. At $s=0$ the derivative with respect to the shooting unknowns is the certified, invertible shooting Jacobian, and the implicit function theorem gives analytic shooting data with initial state $x(s)$ and time $T(s)$, $x(0)=x_0$, $T(0)=T_0$. The endpoint and the rotated target have equal integrals because the axis fixes $J$, and the conservation argument of Methods~\ref{sec:m-shooting}, whose invertible minor of $DB$ persists for small $s$ by continuity, gives $\Phi_{T(s)}x(s)=R_{a(x(s))}(s)\,x(s)$ in all twelve coordinates. Collision clearance, spatial motion, shape change, $H<0$ and $J\ne0$ persist for small $s$, later arcs are rotated copies of the first, and for $s=k/q$ the state returns after time $qT(s)$.

\emph{Reduced multipliers.} The map $F_s=R_{a(x(s))}(-s)\Phi_{T(s)}$ fixes $x(s)$, is symplectic, preserves $\ker DB$ at $x(s)$ and fixes the two null directions; it induces an analytic family $A(s)$ of real symplectic $6\times6$ matrices with $A(0)$ conjugate to $DP(x_0)$. Simple eigenvalues continue analytically, and the continuations of $\lambda$ and $1/\bar\lambda$ coincide, so the six multipliers stay simple on the unit circle: $e^{\pm2\pi\ii\vartheta_j(s)}$ with analytic $\vartheta_j$. For $s=k/q$, $F_s^q=\Phi_{qT(s)}$, so the reduced return of the periodic orbit through $x(k/q)$ is $A(k/q)^q$.

\emph{Least period.} There are a neighbourhood of $x_0$ and $\delta>0$ such that $\Phi_ty\ne R_{a(y)}(u)y$ for $0<|t|<\delta$ and all $u$: a rotation about $a$ that fixes $x_0$ is the identity because $J\ne0$, and the derivatives of $\Phi_ty-R_{a(y)}(u)y$ in $(t,u)$ are $X$ and a multiple of $\xi_a$, which are independent. Choose an integer $D>2T_0/\delta$. Take $k$ a positive multiple of $\operatorname{lcm}(1,\ldots,D)$ and $q\to\infty$ coprime to $k$, and let $x=x(k/q)$, $T=T(k/q)$. Since $J\ne0$, a rotation fixing $x$ is trivial, so the pairs $(t,u)$ with $\Phi_tx=R_{a(x)}(u)x$ form a subgroup of $\R\times\R/\Z$ that projects injectively onto a subgroup of $\R$ disjoint from $(0,\delta)$; it is therefore cyclic, generated by some $(t_0,u_0)$. Writing $T=\mathsf m\,t_0$ and the least period of $x$ as $T_x=\mathsf l\,t_0$, with $\mathsf l$ the order of $u_0$ in $\R/\Z$, the fact that $\mathsf m\,u_0\equiv k/q$ has order $q$ gives $\mathsf l=q\gcd(\mathsf m,\mathsf l)$, hence $qT=NT_x$ with $N=\mathsf m/\gcd(\mathsf m,\mathsf l)$ and $\gcd(q,N)=1$. With $bN+cq=1$ one finds $\Phi_{T/N}x=R_{a(x)}(bk/q)\,x$, so $T/N\ge\delta$ and, since $T<2T_0$ for small $k/q$, $N<D$. Then $N$ divides $k$ and $bk/q\equiv k/(Nq)\pmod 1$; letting $q\to\infty$ along a subsequence with constant $N>1$ would give $\Phi_{T_0/N}x_0=x_0$, contradicting the least period $T_0$. Hence $qT(k/q)$ is the least period for all large $q$.

\emph{Simplicity after the power.} By the pigeonhole principle applied to the multiples of $\operatorname{lcm}(1,\ldots,D)$, there is $k$ as above with $\|k\vartheta'(0)\|_{\T^3}<\epsilon$; applied to the multiples of an arbitrary integer, it gives arbitrarily large $n$ with $\|nk\vartheta(0)\|_{\T^3}<\epsilon$. For these $n$ put $q=1+nk$, which is coprime to $k$. Then $q\vartheta(k/q)=\vartheta(0)+nk\vartheta(0)+k\vartheta'(0)+O(k^2/q)$, so for large $n$ the six phases $\pm q\vartheta_j(k/q)$ are within $3\epsilon$ of $\pm\vartheta_j(0)$ modulo $1$. For $\epsilon$ small compared with the separation of the original phases they are distinct and stay away from $0$ and $\tfrac12$ modulo $1$, so the multipliers of $A(k/q)^q$, unimodular as powers of unimodular numbers, are simple and nonreal. The argument applies to resonant and nonresonant $\vartheta(0)$ alike.

\emph{Inequivalence.} The invariant of the new orbit is $K_q=q^2T(k/q)^2(-H(x(k/q)))^3$ with $K_q/q^2\to K(x_0)>0$, so a subsequence has pairwise distinct $K_q$, which tend to infinity; distinct $K$ implies inequivalence as in Theorem~\ref{thm:linear}(iv). Since $x(k/q)\to x_0$, this completes the common argument for Corollary~\ref{cor:continuation}. \qed

\paragraph{Review and numerical families.}
Claude Fable 5.2 refereed the full-period proof on which this section is based, re-derived each of its steps, tested the mechanism numerically and confirmed that the result is a rigorous instance of the classical mechanism~\cite{markellos1980three,meyer1999periodic,wulff2002hamiltonian,chenciner2009unchained}. Its numerical continuation in the rotation angle, from one certified orbit to another, connects at least \FamOrbits{} of the 48 orbits with mass continuation within \FamFamilies{} families; the chain through entries \GammaTwoChain{} is the $\Gamma_2$ family of rotating eights~\cite{chenciner2005rotating}, identified by its rotation axis, its limit at the figure eight and its loss of stability near the frame rotation reported there.

\section{Orbit \RRow{}}\label{sec:si-1497}

\paragraph{Data.} Row $O_{\RRow}(1.0)$ of the initial-condition file of Li and Liao~\cite{li2025initial}, at the commit dated 13 August 2025, prints $(z_0,v_x,v_y,v_z)$ in floating-point notation, together with the period $\RPrintedTFull$ and the flag S (linearly stable). The equal-mass part of the file has \LLEqual{} rows, \LLEqualS{} of them flagged S. The catalogue paper lists \LLChor{} equal-mass spatial choreographies, \LLChorS{} of them flagged S, and orbit \RRow{} is one of these~\cite{li2026discovery}.

\paragraph{The orbit.} Let $O=\operatorname{diag}(-1,-1,1)$ and let $\mathcal R$ exchange bodies 1 and 2, apply $O$ to positions and $-O$ to velocities. Then $\mathcal R$ is a reversing involution of the flow ($\mathcal R\Phi_t=\Phi_{-t}\mathcal R$) that fixes every state of the catalogue form. With the cyclic relabelling $\mathcal C$ that gives bodies $1,2,3$ the states of bodies $2,3,1$, that is, $(q_1,q_2)\mapsto(q_2-q_1,-q_1)$ and likewise for the velocities, one has $\mathcal R\mathcal C\mathcal R=\mathcal C^{-1}$, so $\mathcal R'=\mathcal C\mathcal R$ is also a reversing involution. If $x$ has catalogue form and $y=\Phi_b(x)$ is fixed by $\mathcal R'$, then
\[
\Phi_{2b}(x)=\Phi_b(\mathcal R'y)=\mathcal R'\,\Phi_{-b}(y)=\mathcal R'x=\mathcal C\mathcal Rx=\mathcal Cx,
\]
so the orbit is a choreography with arc $2b$ and labelled period $6b$. Membership of $y$ in $\operatorname{Fix}(\mathcal R')$ amounts to the six linear conditions $q_{2z}=0$, $q_{2x}=2q_{1x}$, $q_{2y}=2q_{1y}$, $w_{2x}=w_{2y}=0$ and $w_{2z}=2w_{1z}$; all but $w_{2x}=0$ are imposed as residuals in the unknowns $(z_0,v_x,v_y,v_z,b)$, and this sixth condition follows from conservation of the third component of $J$, which vanishes for states of catalogue form: at a zero of the five residuals $J_z=-q_{1y}w_{2x}$, and $q_{1y}\approx\RQoneY$ on the validated endpoint. A preconditioned contraction on a box of radius $10^{-\RRadiusExp}$ around the numerically refined parameters proves a unique zero. Its parameters lie within $\RParamDiff$ of the printed ones, and the labelled period $T_*=6b$, which the next paragraph shows to be least, satisfies $|2T_*-\RPrintedTFull|<\RPeriodDiff$.

\paragraph{Geometry.} All mutual distances along the validated half-arc tubes exceed \RClear{}, and reversibility and the cyclic symmetry extend this to the whole orbit. A shorter labelled period would produce a labelled return in $[T_*/3,T_*/2]$, because every proper divisor of $T_*$ has a multiple in this interval. Since $\Phi_{T_*/3}(x)=\mathcal Cx$, a return at time $T_*/3+s$ with $0\le s\le T_*/6$ means $\Phi_s(x)=\mathcal C^{-1}x$, which is excluded because every tube of the validated half-arc is strictly separated in one coordinate from the box of $\mathcal C^{-1}x$. The determinant $\det[q_1,q_2,w_1]=-6z_0v_y$ is strictly negative at the section, so the motion is spatial, and $J=(2z_0v_y,\,2v_z-2z_0v_x,\,0)\neq0$ there.

\paragraph{Spectrum.} With $V=D\Phi_b(x)$ enclosed on the root box, differentiating the reversing relation gives $D\Phi_{2b}(x)=\mathcal R'V^{-1}\mathcal R'V$, and the relabelled arc derivative $A=\mathcal C^{-1}\mathcal R'V^{-1}\mathcal R'V$ satisfies $D\Phi_{T_*}(x)=A^3$. Six eigenvalues of $A$ equal one, by the argument of Lemma~\ref{lem:reduction}(iii) applied to $\mathcal C^{-1}\Phi_{2b}$, which fixes $x$, preserves $B$ and commutes with the flow and with rotations, and the remaining reciprocal cubic in $y=\lambda+\lambda^{-1}$, given by~\eqref{eq:cubic} with $\tr A^k$ replaced by $\tr A^k-6$ and evaluated from interval traces, has the strict signs $\RCutSigns$ at $y=$ \RCuts{} and is negative at $y=2$ (its value there is about $\RQtwo$). Two roots therefore lie in $(-2,2)$ and give two pairs on the unit circle, and one root exceeds $2$ and gives a real pair $\lambda_A,\lambda_A^{-1}$ with $\lambda_A>1$. Strict signs of the cubic at $y=l^{1/3}+l^{-1/3}$ for $l=\RLo$ and $l=\RHi$ bracket $\lambda=\lambda_A^3$, the expanding multiplier over the least period. A real multiplier larger than one makes the fixed point of the reduced return map, and hence the orbit, unstable in the sense of Lyapunov.

\paragraph{A second proof.} The full-period code proves the instability independently, on its own shooting mesh of the choreographic arc with the cyclic relabelling at the junction: a strict Krawczyk inclusion, closure by conservation, exclusion of labelled returns in $[T_*/3,T_*/2]$ by an interval cover of the half-arc, and the reduced cubic of the arc map from $\tr A^k$, $k=1,2,3$, for the twelve-dimensional relabelled arc derivative $A$, after removal of the six unit eigenvalues, with the signs $\CRSigns$ at $y=-2$, at two cuts, at $2$ and at $3$, and $\CRQLo<\mathcal P(2)<\CRQHi$. Its choreography has, at a matched phase, a state within $\CRCoordDiff$ of the printed one in every relative coordinate, twice its least period lies within $\CRPeriodDiff$ of the printed period, and its expanding multiplier over the least period lies between \CRLo{} and \CRHi{}, an interval that contains the bracket of Proposition~\ref{prop:1497}. The two proofs fix the gauge differently; after scaling, rotation and a phase shift, their states agree to $\RMatch$ in a high-precision floating-point comparison.

\paragraph{The catalogue flag.} The printed period is twice the least period up to $\RPeriodDiff$, and squaring a real multiplier larger than one keeps it larger than one, so the orbit is unstable over the printed period as well. Over one least period the expanding multiplier exceeds one by about $\RExcess$; on the choreographic arc the corresponding root of the cubic exceeds $2$ by about $\RArcExcess$. An instability this weak lies at the limit of what a numerical classification can resolve.

\section{The stability flags of the equal-mass table}\label{sec:si-llre}

Table~\ref{tab:llre} lists the \LLRRows{} rows of Theorem~\ref{thm:ll}. For a stable row the three frequencies $\omega_j\in(0,\tfrac12)$ are given by $\lambda=e^{2\pi\ii\omega_j}$ for the reduced multipliers $\lambda$ in the upper half-plane, computed from their certified enclosures; frequencies below $10^{-3}$ are given in scientific notation. For an unstable row the last column gives $|\lambda|-1$ for the expanding multiplier, rounded to three digits from its certified enclosure. $T$ is the least period at the printed scale, and $K$ is rounded from its enclosure. Figure~\ref{fig:llre} shows how close the rows lie to the boundary of linear stability on either side.

{\footnotesize
\setlength{\tabcolsep}{5pt}
\begin{longtable}{@{}rlrrl@{}}
\caption{\textbf{The \LLRRows{} rows of the equal-mass table flagged stable.} Row: index in the table of Li and Liao. Verdict as in Theorem~\ref{thm:ll}.}\label{tab:llre}\\
\toprule
Row & Verdict & $T$ & $K$ & Frequencies, or $|\lambda|-1$ \\
\midrule
\endfirsthead
\toprule
Row & Verdict & $T$ & $K$ & Frequencies, or $|\lambda|-1$ \\
\midrule
\endhead
\bottomrule
\endfoot
3 & stable & 6.8316220363 & $2.20595694\times10^{2}$ & 0.022758, 0.200543, 0.492491 \\
4 & stable & 7.2303054580 & $3.97278230\times10^{2}$ & 0.001036, 0.026363, 0.056320 \\
7 & stable & 13.9816179876 & $1.21326296\times10^{3}$ & 0.015402, 0.228826, 0.400594 \\
9 & stable & 19.6566389795 & $7.64443180\times10^{2}$ & 0.058656, 0.275565, 0.473502 \\
20 & \textbf{unstable} & 25.4311471536 & $1.36166446\times10^{3}$ & $|\lambda|-1\approx5.03\times10^{-4}$ \\
27 & stable & 31.7238726897 & $2.12962192\times10^{3}$ & 0.002278, 0.242378, 0.366625 \\
40 & \textbf{unstable} & 38.0343392677 & $3.06827653\times10^{3}$ & $|\lambda|-1\approx2.12\times10^{-7}$ \\
61 & \textbf{unstable} & 44.3469424520 & $4.17761214\times10^{3}$ & $|\lambda|-1\approx3.11\times10^{-4}$ \\
83 & \textbf{unstable} & 50.6638078416 & $5.45762313\times10^{3}$ & $|\lambda|-1\approx2.58\times10^{-11}$ \\
95 & stable & 54.5704567493 & $8.52956943\times10^{3}$ & 0.005461, 0.019696, 0.388252 \\
106 & \textbf{unstable} & 56.8558360447 & $6.89721670\times10^{3}$ & $|\lambda|-1\approx2.58\times10^{-7}$ \\
107 & stable & 56.9826598911 & $6.90830697\times10^{3}$ & $4.90\times10^{-7}$, 0.157383, 0.268486 \\
114 & stable & 58.7432799933 & $9.22746770\times10^{3}$ & 0.179741, 0.264777, 0.319000 \\
128 & \textbf{unstable} & 63.3030964501 & $8.52966234\times10^{3}$ & $|\lambda|-1\approx4.48\times10^{-15}$ \\
153 & \textbf{unstable} & 69.6246757121 & $1.03216885\times10^{4}$ & $|\lambda|-1\approx3.43\times10^{-8}$ \\
182 & \textbf{unstable} & 75.9470535061 & $1.22843851\times10^{4}$ & $|\lambda|-1\approx1.62\times10^{-19}$ \\
189 & \textbf{unstable} & 76.7233283205 & $1.78174064\times10^{4}$ & $|\lambda|-1\approx2.07\times10^{-21}$ \\
190 & stable & 76.7770184637 & $1.78174033\times10^{4}$ & $8.12\times10^{-26}$, 0.059053, 0.352964 \\
192 & stable & 77.0714213339 & $1.22037530\times10^{4}$ & $1.00\times10^{-5}$, 0.144187, 0.282154 \\
193 & stable & 77.1684370939 & $3.51749674\times10^{4}$ & $9.54\times10^{-4}$, 0.194585, 0.275217 \\
203 & stable & 79.7798120630 & $3.19086738\times10^{4}$ & 0.019971, 0.086956, 0.461714 \\
216 & stable & 81.5346470039 & $6.95744379\times10^{4}$ & 0.029123, 0.036332, 0.314021 \\
223 & stable & 82.2700221035 & $1.44177519\times10^{4}$ & $4.09\times10^{-11}$, 0.095271, 0.161892 \\
226 & \textbf{unstable} & 82.3806953724 & $1.44064387\times10^{4}$ & $|\lambda|-1\approx1.44\times10^{-16}$ \\
227 & \textbf{unstable} & 82.3884495259 & $2.03521879\times10^{4}$ & $|\lambda|-1\approx9.75\times10^{-15}$ \\
231 & stable & 82.6383961713 & $1.43881365\times10^{4}$ & 0.010614, 0.112964, 0.457962 \\
232 & stable & 82.6439833957 & $6.66618268\times10^{4}$ & 0.043006, 0.214995, 0.228194 \\
250 & stable & 86.8873067536 & $2.17580837\times10^{4}$ & 0.073307, 0.310764, 0.383611 \\
252 & \textbf{unstable} & 87.3327883701 & $8.04978366\times10^{4}$ & $|\lambda|-1\approx9.50\times10^{-4}$ \\
254 & stable & 43.8107890777 & $4.16691826\times10^{3}$ & $6.14\times10^{-5}$, 0.293307, 0.414729 \\
261 & \textbf{unstable} & 88.5934440023 & $1.67217885\times10^{4}$ & $|\lambda|-1\approx8.57\times10^{-24}$ \\
264 & \textbf{unstable} & 88.8478042598 & $1.66920149\times10^{4}$ & $|\lambda|-1\approx6.17\times10^{-5}$ \\
292 & stable & 93.1461066922 & $9.22159097\times10^{4}$ & $7.77\times10^{-4}$, 0.334296, 0.397779 \\
298 & \textbf{unstable} & 94.9172208192 & $1.91964951\times10^{4}$ & $|\lambda|-1\approx1.71\times10^{-12}$ \\
300 & \textbf{unstable} & 95.0105732951 & $1.91851337\times10^{4}$ & $|\lambda|-1\approx6.84\times10^{-20}$ \\
314 & \textbf{unstable} & 97.4614560148 & $2.89710973\times10^{4}$ & $|\lambda|-1\approx7.83\times10^{-45}$ \\
315 & \textbf{unstable} & 97.6282985368 & $2.89700813\times10^{4}$ & $|\lambda|-1\approx1.79\times10^{-15}$ \\
316 & \textbf{unstable} & 97.6573943623 & $2.89711186\times10^{4}$ & $|\lambda|-1\approx6.70\times10^{-27}$ \\
333 & stable & 100.8572536371 & $1.66383082\times10^{4}$ & $1.03\times10^{-4}$, 0.193048, 0.407629 \\
335 & stable & 101.2075221876 & $3.26766563\times10^{4}$ & 0.011515, 0.225844, 0.238620 \\
336 & \textbf{unstable} & 101.2412808176 & $2.18418714\times10^{4}$ & $|\lambda|-1\approx4.15\times10^{-28}$ \\
353 & stable & 103.4400125250 & $2.17552771\times10^{4}$ & $5.51\times10^{-7}$, 0.016516, 0.485022 \\
355 & \textbf{unstable} & 103.6149158155 & $3.21825953\times10^{4}$ & $|\lambda|-1\approx1.31\times10^{-4}$ \\
384 & stable & 107.5655705693 & $2.46579173\times10^{4}$ & $1.30\times10^{-15}$, 0.088880, 0.182009 \\
385 & \textbf{unstable} & 107.6459502418 & $2.46465242\times10^{4}$ & $|\lambda|-1\approx3.40\times10^{-24}$ \\
389 & \textbf{unstable} & 108.0323849300 & $2.46023844\times10^{4}$ & $|\lambda|-1\approx8.40\times10^{-13}$ \\
398 & stable & 109.1454968006 & $2.44954570\times10^{4}$ & 0.001498, 0.177155, 0.350623 \\
402 & stable & 109.6951257040 & $2.31895802\times10^{4}$ & $1.65\times10^{-13}$, 0.026309, 0.417505 \\
430 & \textbf{unstable} & 112.2086276507 & $3.26770686\times10^{4}$ & $|\lambda|-1\approx2.31\times10^{-5}$ \\
433 & stable & 112.5073929618 & $1.20642063\times10^{5}$ & 0.063682, 0.137343, 0.240665 \\
439 & stable & 113.0680395769 & $5.03517795\times10^{4}$ & $5.57\times10^{-4}$, 0.160180, 0.331652 \\
442 & stable & 113.2334123463 & $2.31895872\times10^{4}$ & 0.001871, 0.038815, 0.395421 \\
446 & \textbf{unstable} & 113.8900494052 & $2.76446330\times10^{4}$ & $|\lambda|-1\approx2.04\times10^{-32}$ \\
459 & stable & 115.1442885841 & $5.27674617\times10^{4}$ & $4.18\times10^{-7}$, 0.116760, 0.213282 \\
492 & stable & 117.8973407667 & $4.61751480\times10^{4}$ & 0.041677, 0.129573, 0.135736 \\
497 & stable & 118.1221348643 & $1.42910192\times10^{5}$ & 0.017429, 0.066854, 0.146790 \\
499 & \textbf{unstable} & 118.3371177060 & $4.28288048\times10^{4}$ & $|\lambda|-1\approx1.04\times10^{-43}$ \\
503 & \textbf{unstable} & 118.5840306294 & $2.44592724\times10^{4}$ & $|\lambda|-1\approx5.98\times10^{-7}$ \\
513 & stable & 119.5426730186 & $1.38699177\times10^{5}$ & 0.138708, 0.270114, 0.404263 \\
520 & \textbf{unstable} & 120.2146857945 & $3.08020183\times10^{4}$ & $|\lambda|-1\approx7.17\times10^{-17}$ \\
523 & \textbf{unstable} & 120.2853804452 & $3.07906031\times10^{4}$ & $|\lambda|-1\approx5.71\times10^{-28}$ \\
524 & \textbf{unstable} & 120.4151231353 & $3.07718180\times10^{4}$ & $|\lambda|-1\approx6.39\times10^{-4}$ \\
526 & \textbf{unstable} & 120.5803213172 & $3.07460577\times10^{4}$ & $|\lambda|-1\approx1.51\times10^{-17}$ \\
536 & stable & 121.4284349017 & $5.51974054\times10^{4}$ & $2.81\times10^{-8}$, 0.228172, 0.391728 \\
543 & \textbf{unstable} & 122.1920191090 & $3.05905619\times10^{4}$ & $|\lambda|-1\approx8.48\times10^{-5}$ \\
547 & stable & 122.6871608075 & $4.28459717\times10^{4}$ & 0.257917, 0.334331, 0.494702 \\
548 & stable & 122.8271544050 & $4.67160081\times10^{4}$ & $1.08\times10^{-8}$, 0.029086, 0.034686 \\
554 & stable & 123.4393009249 & $9.14993920\times10^{4}$ & $1.38\times10^{-6}$, 0.045587, 0.183949 \\
560 & stable & 124.0303882315 & $4.67160548\times10^{4}$ & $5.29\times10^{-28}$, 0.086540, 0.152472 \\
574 & stable & 125.3589139845 & $2.44368715\times10^{4}$ & 0.069720, 0.148560, 0.184609 \\
586 & \textbf{unstable} & 126.5394549004 & $3.41300731\times10^{4}$ & $|\lambda|-1\approx9.10\times10^{-37}$ \\
605 & stable & 128.4252475219 & $5.49972450\times10^{4}$ & 0.009328, 0.268422, 0.271823 \\
649 & stable & 132.8643368840 & $3.76287976\times10^{4}$ & $6.79\times10^{-20}$, 0.207828, 0.276704 \\
652 & \textbf{unstable} & 132.9275422423 & $3.76173665\times10^{4}$ & $|\lambda|-1\approx1.95\times10^{-32}$ \\
659 & stable & 133.3684422460 & $3.75725491\times10^{4}$ & $3.64\times10^{-13}$, 0.150971, 0.236454 \\
661 & stable & 133.5138240727 & $3.75399607\times10^{4}$ & $4.49\times10^{-11}$, 0.300716, 0.453227 \\
666 & stable & 134.2724666764 & $4.12417988\times10^{4}$ & $6.18\times10^{-4}$, 0.015390, 0.070819 \\
668 & \textbf{unstable} & 134.4144171177 & $3.39610742\times10^{4}$ & $|\lambda|-1\approx5.70\times10^{-10}$ \\
674 & stable & 135.4485762844 & $1.91763445\times10^{5}$ & 0.016793, 0.034545, 0.237614 \\
679 & \textbf{unstable} & 135.6106419240 & $9.74539290\times10^{4}$ & $|\lambda|-1\approx1.72\times10^{-6}$ \\
688 & stable & 136.4452848252 & $1.96176499\times10^{5}$ & 0.022037, 0.115583, 0.136925 \\
717 & \textbf{unstable} & 139.1893157001 & $4.12981917\times10^{4}$ & $|\lambda|-1\approx3.45\times10^{-41}$ \\
718 & stable & 139.2502582167 & $9.46273188\times10^{4}$ & 0.001751, 0.064040, 0.309422 \\
721 & \textbf{unstable} & 69.7616312462 & $1.03104543\times10^{4}$ & $|\lambda|-1\approx2.19\times10^{-12}$ \\
727 & \textbf{unstable} & 139.9017371180 & $4.12090417\times10^{4}$ & $|\lambda|-1\approx2.30\times10^{-18}$ \\
734 & stable & 140.3131025502 & $5.94156352\times10^{4}$ & $6.42\times10^{-5}$, 0.198922, 0.484569 \\
741 & stable & 141.2322892114 & $2.09637276\times10^{5}$ & 0.011310, 0.054873, 0.271603 \\
745 & \textbf{unstable} & 141.5283976118 & $6.21914139\times10^{4}$ & $|\lambda|-1\approx4.28\times10^{-5}$ \\
750 & stable & 142.0436824316 & $1.04923300\times10^{5}$ & 0.007923, 0.235833, 0.431817 \\
777 & stable & 144.6422920274 & $3.40984945\times10^{4}$ & 0.083850, 0.159267, 0.228713 \\
782 & duplicate & 145.3091893418 & $4.12417988\times10^{4}$ & same orbit as row 666 \\
784 & \textbf{unstable} & 145.5143782270 & $4.51382553\times10^{4}$ & $|\lambda|-1\approx1.91\times10^{-21}$ \\
785 & \textbf{unstable} & 145.5715618072 & $4.51268122\times10^{4}$ & $|\lambda|-1\approx4.62\times10^{-36}$ \\
787 & \textbf{unstable} & 145.8295478406 & $4.50817794\times10^{4}$ & $|\lambda|-1\approx5.49\times10^{-25}$ \\
797 & \textbf{unstable} & 147.0477905961 & $1.16826640\times10^{5}$ & $|\lambda|-1\approx1.40\times10^{-19}$ \\
798 & stable & 147.0560400582 & $2.28305821\times10^{5}$ & 0.008144, 0.030941, 0.333226 \\
799 & stable & 147.2306759889 & $1.38075119\times10^{5}$ & 0.009736, 0.216234, 0.494873 \\
833 & stable & 149.8424635609 & $1.04924774\times10^{5}$ & $4.42\times10^{-10}$, 0.301608, 0.381684 \\
836 & \textbf{unstable} & 150.2463064431 & $9.55406062\times10^{4}$ & $|\lambda|-1\approx1.26\times10^{-6}$ \\
852 & \textbf{unstable} & 151.6039460168 & $1.04924599\times10^{5}$ & $|\lambda|-1\approx5.43\times10^{-8}$ \\
855 & \textbf{unstable} & 151.8395136262 & $4.91489884\times10^{4}$ & $|\lambda|-1\approx1.44\times10^{-45}$ \\
859 & \textbf{unstable} & 152.3072268226 & $4.90593445\times10^{4}$ & $|\lambda|-1\approx1.01\times10^{-21}$ \\
873 & \textbf{unstable} & 153.4895322610 & $4.49159078\times10^{4}$ & $|\lambda|-1\approx1.51\times10^{-10}$ \\
889 & stable & 155.4208792141 & $1.14748469\times10^{5}$ & $3.04\times10^{-4}$, 0.281720, 0.483148 \\
891 & stable & 155.4566092737 & $4.47635874\times10^{4}$ & $3.96\times10^{-7}$, 0.274251, 0.495359 \\
897 & stable & 155.7751006541 & $1.46851472\times10^{5}$ & 0.015748, 0.360803, 0.479054 \\
898 & stable & 155.8009795666 & $4.69570109\times10^{4}$ & $2.06\times10^{-17}$, 0.066412, 0.426311 \\
900 & stable & 156.0268719208 & $2.36834861\times10^{5}$ & 0.011410, 0.419174, 0.482587 \\
906 & \textbf{unstable} & 156.3368757468 & $7.36084067\times10^{4}$ & $|\lambda|-1\approx1.68\times10^{-4}$ \\
913 & \textbf{unstable} & 157.0634395850 & $1.35712445\times10^{5}$ & $|\lambda|-1\approx1.07\times10^{-6}$ \\
932 & \textbf{unstable} & 158.4499193609 & $5.32737503\times10^{4}$ & $|\lambda|-1\approx4.96\times10^{-30}$ \\
941 & \textbf{unstable} & 158.9365266830 & $5.32008657\times10^{4}$ & $|\lambda|-1\approx5.16\times10^{-8}$ \\
943 & stable & 159.0078738289 & $7.91459605\times10^{4}$ & 0.005580, 0.256687, 0.290324 \\
944 & stable & 159.0484484687 & $1.14747008\times10^{5}$ & 0.006053, 0.253637, 0.465926 \\
949 & \textbf{unstable} & 159.5654199399 & $1.25011163\times10^{5}$ & $|\lambda|-1\approx2.01\times10^{-4}$ \\
967 & stable & 161.2709092995 & $7.86754229\times10^{4}$ & 0.002027, 0.031747, 0.327948 \\
970 & stable & 161.5293148222 & $1.01413631\times10^{5}$ & $1.54\times10^{-6}$, 0.056056, 0.291129 \\
978 & stable & 162.0267035401 & $1.77428411\times10^{5}$ & 0.010934, 0.163605, 0.198672 \\
979 & stable & 162.0712799696 & $1.73580124\times10^{5}$ & 0.022940, 0.163597, 0.410964 \\
980 & stable & 162.1390793428 & $1.38459838\times10^{5}$ & 0.001289, 0.133493, 0.203726 \\
983 & stable & 162.2562197336 & $5.95407440\times10^{4}$ & 0.007957, 0.260571, 0.466556 \\
990 & stable & 163.0101271269 & $1.25011163\times10^{5}$ & $3.20\times10^{-5}$, 0.052373, 0.271742 \\
993 & stable & 163.6985227905 & $8.14092374\times10^{4}$ & $8.85\times10^{-21}$, 0.354827, 0.394251 \\
1001 & stable & 164.4180087692 & $1.25007702\times10^{5}$ & 0.001158, 0.046727, 0.261555 \\
1002 & \textbf{unstable} & 164.4899683486 & $5.76824634\times10^{4}$ & $|\lambda|-1\approx5.30\times10^{-50}$ \\
1005 & stable & 164.8938776232 & $5.75924367\times10^{4}$ & $2.47\times10^{-17}$, 0.027771, 0.401733 \\
1009 & stable & 165.2498172861 & $1.90125766\times10^{5}$ & 0.062385, 0.395215, 0.459323 \\
1018 & stable & 165.8518620612 & $8.38957773\times10^{4}$ & $1.66\times10^{-5}$, 0.056851, 0.356363 \\
1026 & stable & 166.1938303576 & $1.25007700\times10^{5}$ & $1.13\times10^{-4}$, 0.031545, 0.266069 \\
1027 & stable & 166.2046962355 & $1.90125766\times10^{5}$ & 0.062385, 0.395215, 0.459323 \\
1031 & stable & 166.5899543150 & $1.73580062\times10^{5}$ & 0.005731, 0.049111, 0.425323 \\
1042 & \textbf{unstable} & 167.3825896337 & $1.35712827\times10^{5}$ & $|\lambda|-1\approx5.66\times10^{-8}$ \\
1049 & stable & 168.1336503584 & $1.86157314\times10^{5}$ & 0.010502, 0.013399, 0.128090 \\
1061 & stable & 168.8653825873 & $2.99747211\times10^{5}$ & $1.09\times10^{-6}$, 0.276798, 0.359516 \\
1062 & stable & 168.8773254988 & $5.28850598\times10^{4}$ & $9.27\times10^{-6}$, 0.180593, 0.436348 \\
1088 & \textbf{unstable} & 171.2474258016 & $6.21150379\times10^{4}$ & $|\lambda|-1\approx1.79\times10^{-13}$ \\
1098 & \textbf{unstable} & 172.2406514286 & $1.14747403\times10^{5}$ & $|\lambda|-1\approx4.89\times10^{-4}$ (quartet) \\
1102 & stable & 172.3477647399 & $1.65040712\times10^{5}$ & $5.05\times10^{-20}$, 0.011077, 0.444943 \\
1110 & stable & 172.6411908636 & $5.28512417\times10^{4}$ & 0.009858, 0.028456, 0.069221 \\
1114 & \textbf{unstable} & 172.7986862512 & $5.73996418\times10^{4}$ & $|\lambda|-1\approx5.06\times10^{-4}$ \\
1119 & stable & 173.3481924081 & $1.35706756\times10^{5}$ & $3.91\times10^{-6}$, 0.050953, 0.368260 \\
1125 & stable & 173.5246980610 & $2.88989217\times10^{5}$ & 0.007424, 0.094552, 0.164413 \\
1126 & stable & 173.5347285899 & $1.46853476\times10^{5}$ & 0.003005, 0.137225, 0.455666 \\
1136 & \textbf{unstable} & 174.6467770370 & $5.28512407\times10^{4}$ & $|\lambda|-1\approx4.45\times10^{-5}$ \\
1155 & duplicate & 175.9514782162 & $1.35712445\times10^{5}$ & same orbit as row 913 \\
1165 & \textbf{unstable} & 176.9356654737 & $9.48966442\times10^{4}$ & $|\lambda|-1\approx9.29\times10^{-4}$ \\
1169 & \textbf{unstable} & 177.1406232981 & $6.68986165\times10^{4}$ & $|\lambda|-1\approx1.96\times10^{-54}$ \\
1172 & \textbf{unstable} & 177.2678350185 & $6.68681577\times10^{4}$ & $|\lambda|-1\approx6.95\times10^{-13}$ \\
1175 & \textbf{unstable} & 177.5568412520 & $6.68083123\times10^{4}$ & $|\lambda|-1\approx8.19\times10^{-27}$ \\
1201 & \textbf{unstable} & 179.4366963940 & $9.78858070\times10^{4}$ & $|\lambda|-1\approx1.02\times10^{-9}$ \\
1202 & stable & 179.5776217945 & $1.58433151\times10^{5}$ & $9.27\times10^{-7}$, 0.129693, 0.358589 \\
1209 & stable & 179.7231933611 & $1.46844278\times10^{5}$ & 0.008474, 0.212396, 0.436055 \\
1216 & stable & 180.0842166324 & $1.25040973\times10^{5}$ & $2.16\times10^{-4}$, 0.001501, 0.308706 \\
1219 & stable & 180.4301825825 & $9.99992932\times10^{4}$ & 0.007095, 0.140575, 0.353108 \\
1220 & stable & 180.4414692198 & $1.46844213\times10^{5}$ & 0.006901, 0.196159, 0.258745 \\
1221 & stable & 180.4743233287 & $3.45030157\times10^{5}$ & $1.57\times10^{-7}$, 0.341097, 0.396805 \\
1240 & \textbf{unstable} & 181.5464096961 & $1.00636495\times10^{5}$ & $|\lambda|-1\approx6.79\times10^{-6}$ \\
1265 & \textbf{unstable} & 183.5883819012 & $7.17322239\times10^{4}$ & $|\lambda|-1\approx5.30\times10^{-7}$ \\
1269 & \textbf{unstable} & 184.0037723690 & $7.16722748\times10^{4}$ & $|\lambda|-1\approx7.11\times10^{-7}$ \\
1270 & stable & 184.0220917361 & $3.50570183\times10^{5}$ & 0.008797, 0.069142, 0.145049 \\
1286 & \textbf{unstable} & 185.1769594475 & $2.01745933\times10^{5}$ & $|\lambda|-1\approx9.85\times10^{-4}$ \\
1290 & stable & 185.5346637179 & $1.09607505\times10^{5}$ & 0.009623, 0.163257, 0.342659 \\
1297 & stable & 185.7921126458 & $9.28682252\times10^{4}$ & $5.86\times10^{-6}$, 0.039874, 0.483379 \\
1299 & stable & 185.9631789404 & $1.70451905\times10^{5}$ & $1.35\times10^{-8}$, 0.204800, 0.392361 \\
1307 & stable & 186.6391425873 & $2.21730158\times10^{5}$ & 0.041083, 0.123979, 0.348698 \\
1322 & \textbf{unstable} & 187.5340840784 & $1.58420091\times10^{5}$ & $|\lambda|-1\approx1.94\times10^{-5}$ \\
1342 & stable & 189.5889266285 & $1.39537864\times10^{5}$ & 0.001355, 0.012259, 0.285189 \\
1361 & \textbf{unstable} & 191.3472571443 & $1.12639102\times10^{5}$ & $|\lambda|-1\approx6.36\times10^{-4}$ \\
1370 & stable & 192.1198851020 & $3.93491786\times10^{5}$ & $4.86\times10^{-7}$, 0.048845, 0.303272 \\
1373 & stable & 192.2996126718 & $1.82909808\times10^{5}$ & 0.005837, 0.086030, 0.459333 \\
1381 & stable & 193.0015481294 & $7.14122682\times10^{4}$ & $1.59\times10^{-7}$, 0.062471, 0.147027 \\
1383 & stable & 193.1742898331 & $2.48413131\times10^{5}$ & 0.002053, 0.009486, 0.177775 \\
1385 & stable & 193.3869442700 & $1.19681555\times10^{5}$ & 0.003632, 0.031571, 0.479519 \\
1401 & stable & 194.5127834302 & $1.75639473\times10^{5}$ & $1.85\times10^{-6}$, 0.060910, 0.343839 \\
1403 & \textbf{unstable} & 194.6448646593 & $1.70434405\times10^{5}$ & $|\lambda|-1\approx6.67\times10^{-5}$ \\
1412 & stable & 195.5315136911 & $2.74354709\times10^{5}$ & 0.003430, 0.328028, 0.430885 \\
1414 & stable & 195.5741088542 & $1.16785690\times10^{5}$ & 0.084690, 0.087740, 0.217168 \\
1417 & stable & 195.8655643858 & $1.19699316\times10^{5}$ & $6.63\times10^{-4}$, 0.303159, 0.399456 \\
1419 & stable & 195.9780693932 & $8.18243864\times10^{4}$ & $5.17\times10^{-7}$, 0.168768, 0.373782 \\
1432 & stable & 196.4908969571 & $2.26588977\times10^{5}$ & 0.006563, 0.077753, 0.191180 \\
1439 & stable & 197.0879084021 & $8.17711493\times10^{4}$ & $2.29\times10^{-20}$, 0.212945, 0.396731 \\
1487 & stable & 201.3283946860 & $3.84814512\times10^{5}$ & 0.043608, 0.181144, 0.389460 \\
1488 & \textbf{unstable} & 201.9702321044 & $8.70881621\times10^{4}$ & $|\lambda|-1\approx3.96\times10^{-6}$ \\
1494 & stable & 202.6502833396 & $3.97672868\times10^{5}$ & $6.35\times10^{-4}$, 0.205568, 0.472504 \\
1497 & \textbf{unstable} & 101.5117776330 & $2.18118759\times10^{4}$ & $|\lambda|-1\approx2.36\times10^{-4}$ \\

\end{longtable}
}

\section{Independent verification}\label{sec:si-checks}\label{sec:verification}

Table~\ref{tab:checks} distinguishes three kinds of checks. A replay tests whether the verifier reproduces its verdicts from the archived inputs. An independent interval implementation can establish the same bounds by a separate calculation. Floating-point comparisons test numerical agreement. The scope of each check depends on the data it uses.

\begin{table}[h]
\centering
\small
\begin{tabular}{@{}>{\raggedright\arraybackslash}p{0.22\textwidth}>{\raggedright\arraybackslash}p{0.33\textwidth}>{\raggedright\arraybackslash}p{0.39\textwidth}@{}}
\toprule
Check & Implementation and arithmetic & Outcome \\
\midrule
Full-period replay & fixed-point Taylor at node centres; CAPD \CapdVersion{}, binary64 intervals, on boxes & \NumOrbits{}/\NumOrbits{} accepted; \CheckerSteps{} steps \\
Diagnostic replay & same checker; CAPD with MPFR, \MpBits{} bits & \NumOrbits{}/\NumOrbits{}; identical $T$, $K$ intervals \\
Supplementary verifier & fixed point; certificate boxes on $2^{-\WideGridExp}$, degree \WideDegree{}; nested boxes on $2^{-\CertUnitExp}$, degree \DeepDegree{}, radii $2^{-\DeepRadiusExp}$ & \NumOrbits{}/\NumOrbits{} on both \\
Second implementation & integer endpoints on $2^{-\SecondBits}$, outward rounding, degree \SecondDegree{} & \SecondImplPass{}/\NumOrbits{}; Krawczyk ratio $<\SecondImplKrawczykMax$ \\
KAM verifier & fixed point $2^{-\KamFixUnitExp}$, integers $2^{-\KamLatticeExp}$ & \NumOrbits{}/\NumOrbits{} certified \\
Opus 5.5 recomputation & quad; MPFR, \OpusDigitsLow{} and \OpusDigitsHigh{} digits & MPFR: $\omega$ to $\ge\OpusOmegaDigits$ digits, $\tau$ to $\ge\OpusTauDigits$ digits; all inside \\
Figure code & binary64 Taylor, order \IntOrder{} & $\omega$ within $\NumCheckOmegaDev$; all Krein signs \\
\midrule
Additional KAM checks & rational interval arithmetic on archived cubic jets & 32/32 compatible, with nonzero determinant and positive fourth-order gap \\
Multi-precision Li--Liao KAM archive & outward-rounded ball arithmetic; per-row JSON certificates and standalone C++17/Python verifier & 109 stable-row certificates supplied, representing 106 distinct added orbits after overlaps and the mirror pair \\
Catalogue recheck & checking program written before the recheck; verifier rebuilt from source; fixed-point Taylor integration with \LLRBitsMin{} to \LLRBitsMax{} fractional bits, exact rational spectral tests & \LLRRows{} rows replayed, all verdicts confirmed; \LLRCheckMinutes{} min \\
Mass replay & checking program written before the rebuild; verifier rebuilt from source; CAPD binary64 and \MassMpfrBits-bit MPFR intervals, exact integers & \NumOrbits{}/\NumOrbits{} squares and intervals accepted; \MassCells{} cells, \MassJoins{} junctions; \MassCapdMinutes{} min \\
Transcription & \texttt{make\_mass.py}, exact rational arithmetic & claims, certified reaches and checker output agree; excluded reaches beyond them \\
Sharp ends & corner replay (\MassCornerCells{} cells, \MassCornerJoins{} junctions); axial replay (\MassAxisCells{} cells) & first contacts on \MassCornerEntries{} limiting squares; \MassAxisDirs{} axial collisions enclosed \\
Trace test & integer intervals, Taylor remainders, $12\times12$ derivative & collision for entry~\ChorEntry{} within the last tick \\
Float continuation & binary64 Taylor, order \IntOrder{}, masses $(1,1,m_3)$ & $m_3^*$ to $\pm\FloatChorStarErr$; passage on the unit circle; all 48 families stable at \FloatAllPoints{} test points \\
\bottomrule
\end{tabular}
\caption{Verification procedures and outcomes. The first seven rows cover the 48 orbits selected for mass continuation. The additional KAM checks cover the earlier 32 Li--Liao KAM records. The multi-precision archive supplies the newer Li--Liao certificates; this table records its contents, not a new independent replay. The catalogue replay covers all 185 positive stability flags. The final rows concern unequal masses. The diagnostic replay changes the precision of the full-period checker. The Opus, figure and floating-point continuation results are numerical comparisons. Transcription uses exact rational arithmetic.}\label{tab:checks}
\end{table}

\paragraph{Existence and linear stability.}
For Theorem~\ref{thm:ll}, a checking program rebuilt the verifier in a clean directory and derived all verdicts without reading the claimed classifications. The full-period code independently agreed on rows $O_{\CatRowA}$, $O_{\CatRowB}$ and $O_{\RRow}$. Section~\ref{sec:si-1497} gives the separate Arb proof for the last of these~\cite{johansson2017arb}. The full-period calculation at a matched phase gives a coordinate discrepancy below $\CRCoordDiff$ and an expanding multiplier between \CRLo{} and \CRHi{} over the least period.

For the 48 entries with mass continuation, the original checker used \CheckerPointSteps{} validated steps at node centres and \CheckerBoxSteps{} on boxes. The independent integer integrator constructed its own Picard tubes and remainder bounds. It verified the least period and linear stability, and its $K$ enclosures overlap the original ones throughout. The mutual distances exceed \ClearanceMin{}, $|J|>\JnormMin$, and the spatial and shape witnesses exceed \TripleMin{} and \ShapeMin{}, respectively.

\paragraph{KAM stability.}
The checks on exported cubic jets in Section~\ref{sec:kam-results} reuse the integrated derivatives. The independent full-period recomputation in Table~\ref{tab:checks} covers the 48 orbits with mass continuation. It uses its own Taylor and jet integrator, section and Birkhoff normalisation. It also recovers the Krein signs, the inertia of $\tau$, the bounds on the fourth-order gaps and $1/\|\tau^{-1}\|_\infty$, and the symmetries to residual at most $\OpusSymResidual$. In a separate interval comparison, the nested-box enclosures of the cubic roots have widths below $\DeepRootWidth$ and intersect the images of the certified frequency intervals under $y=2\cos(2\pi\omega_j)$ in every case.

\paragraph{Earlier Li--Liao KAM certificates.}
The earlier 34 Li--Liao KAM records include two overlaps with the original 48. For the other 32, the archived data comprise 27 aligned catalogue meshes, a choreographic mesh for $O_{1062}$ and four full-period meshes for $O_{107}$, $O_{192}$, $O_{203}$ and $O_{353}$. The checks use the least labelled period, including for $O_{254}$, whose printed period is twice as long.

For each of these 32 records, \texttt{verify\_jets.py} matches the orbit identifier to its exported cubic jet. It checks the symplectic basis and action signs, compares the linear eigenvalues with the frequency intervals and evaluates the resonant cubic coefficients by a separate formula. The resulting twist intervals intersect the recorded ones entry by entry. A direct interval expansion of the determinant excludes zero and intersects the archived determinant interval. Enumerating all $k\in\mathbb Z^3$ with $0<|k|_1\le4$ confirms the recorded lower bound for $\Delta_4$. All 32 records pass these rational checks, which reuse the integrated jets.

\paragraph{Additional integrations.}
Two further checks start from the shooting enclosures and reconstruct the entire labelled period. One propagates cubic jets in transformed coordinates and reuses the normal-form routine. The other integrates variational equations in twelve ambient coordinates and extracts the twist separately. Both share the orbit enclosures and parts of the arithmetic. The archived ambient runs for $O_7$, $O_{27}$ and $O_{95}$ agree on the Krein signs and give overlapping frequency, twist and determinant intervals. The attempts for $O_4$ and $O_{107}$ were inconclusive. The archive contains no other completed full-period comparisons for these 32 records. An incomplete comparison leaves the original certificate unchanged. The newer multi-precision archive supplies certificates for all 109 stable Li--Liao catalogue rows, representing 106 additional distinct orbits after the overlaps and mirror pair are accounted for; its standalone verifier and per-row records provide the remaining KAM data in Table~\ref{tab:kam}.

\paragraph{Mass continuation.}
A checking program rebuilt the mass verifier from source and replayed the complete cover on \MassCapdCores{} cores, including the exclusion tests. The exact radii and intervals agree with the claims before inward rounding in Table~\ref{tab:mass}. The supplementary axial collision calculation ran separately on the verified output using directed 128-bit MPFR intervals. Every resulting enclosure in Table~\ref{tab:massaxis} lies inside the earlier one. Section~\ref{sec:si-mass} describes the separate trace test for Proposition~\ref{prop:chor}.

\paragraph{Numerical comparison.} Our figure integrator, extended to unequal masses (Methods~\ref{sec:m-figures}), reproduces the equal-mass frequencies of the choreography to within $\FloatOmegaDiff$ and follows its family in $m_3$. The two colliding pairs meet at $m_3=\FloatChorStar\pm\FloatChorStarErr$, in agreement with Proposition~\ref{prop:chor}; they have opposite Krein signs and pass through each other on the unit circle, and the first multiplier to leave the circle below $m_3^*$ does so at $+1$, near $m_3=\FloatChorPlusOne$. On the increasing side a pair reaches $+1$ and leaves the circle at $m_3=\FloatChorUp\pm\FloatChorUpErr$, between the certified end and the excluded value of Table~\ref{tab:massfull}. Orbit~\MassSqEntry{} at $m_3=\FloatFortyFourLo$ and $m_3=\FloatFortyFourHi$ and orbit~\MassDownEntry{} at $m_3=\FloatSeventeenLo$ have six simple multipliers of modulus one, with closing residuals below $\FloatMaxClosure$ on all these paths. Followed along all \FloatAllDirs{} directions of the third mass, the families of all \NumOrbits{} orbits numerically exhibit six simple multipliers of modulus one, in two settings of the integrator, at \FloatAllPoints{} test points: at 50 and 90 percent of each of the \MassBracketDirs{} bracketed reaches, at 99 percent of \FloatNinetyNine{} of them, and at $m_3=\FloatUpA$ and $m_3=\FloatUpB$ in the remaining direction, the increasing one of orbit~\MassUpEntry{} (closing residuals below $\FloatAllMaxClosure$).

\FloatBarrier
\section{Unequal masses}\label{sec:si-mass}

This section completes the proofs of Theorem~\ref{thm:mass} and Proposition~\ref{prop:chor} from the estimates of Methods~\ref{sec:m-mass} and lists the data behind them. We write $m=(1,1+a,1+b)$. All cell vertices, certified reaches and excluded reaches are integer multiples of the tick $2^{-40}$; Table~\ref{tab:massfull} rounds certified values inward, toward the equal-mass point, and excluded values outward, so that every printed value is again certified or excluded, and Table~\ref{tab:massaxis} rounds its enclosures outward.

\paragraph{Scaling.} The accelerations are linear in the masses and homogeneous of degree $-2$ in the positions, so if $(q(t),w(t))$ solves the equations with masses $m$, then $(c^{1/3}q(t),c^{1/3}w(t))$ solves them with masses $cm$. The map is linear, carries the level sets of $H$ and $J$ to level sets and conjugates the linearised flows, so the period and the reduced multipliers are unchanged. A positive triple with $m_{\max}/m_{\min}\le1+r$, divided by $m_1$, becomes a triple $(1,m_2',m_3')$ with $(1+r)^{-1}\le m_i'\le1+r$, hence $|m_i'-1|\le r$. This gives the statement on mass ratios after Table~\ref{tab:mass}; a triple with all masses within $\delta$ of a common value has $m_{\max}/m_{\min}\le(1+\delta)/(1-\delta)$, which is at most $1+r$ for $\delta\le r/(2+r)$.

\paragraph{Proof of Theorem~\ref{thm:mass}, parts (i) and (ii).} Fix one of the orbits. An exact integer sweep checks that the closed cells of its cover have disjoint interiors and that their union, together with its images under the symmetries described at the end of this paragraph, contains the segment and the square of Table~\ref{tab:massfull}. On every cell, Methods~\ref{sec:m-mass} gives for each mass a unique periodic solution in the normalisation of period and section, inside an explicit tube, with a nonsingular shooting differential; the solution therefore depends continuously, indeed analytically, on the mass. Two cells that meet have a connected intersection, and at one point of it the verifier proves that the two solutions coincide; the set where they coincide is closed by continuity and open by local uniqueness, so they coincide on the whole intersection. The solutions define one continuous family over the segment and the square, and at $m=(1,1,1)$ it contains the equal-mass orbit, which lies in the uniqueness tube of its cell after scaling, rotation and a time shift. For orbits whose equal-mass solution is carried to itself by an exchange of bodies 2 and 3 combined with an orthogonal map of space and a time shift or a time reversal, proved at the seed, a cover of half of the square, $a\le b$ or $a\ge b$, suffices: the exchange of $m_2$ and $m_3$ carries the family with its tubes to the other half; the two families agree on the diagonal by the same open-and-closed argument. For orbits whose equal-mass solution has a symmetry, proved at the seed, that exchanges body~1 with body~2 or~3, the cover may leave a gap in one half of the square: that exchange, followed by division of all masses by the new $m_1$ and the scaling above, maps the gap into the computed union and carries the family to it, and the two families agree on their common part, which is connected and contains the seed.

Every orbit of the family is collision-free by the lower bounds for the mutual distances on its tubes, and its angular momentum is nonzero and axial in the section; it is linearly stable by the spectral test of its cell. For an integer $k>1$, equality of the solution with its translate by a $k$-th of the period is a closed condition on the masses, and it is open: near such a solution the translate agrees with the solution up to a small time shift and rotation by local uniqueness, and iterating $k$ times shows that these vanish. Since the equal-mass orbit has the period as its least period (Theorem~\ref{thm:linear}(i)), connectedness excludes this equality everywhere. A solution in a fixed plane through the centre of mass coincides with its reflection through the plane orthogonal to $J$, and the same argument with this reflection in place of the translation shows that every orbit of the family is spatial, since the equal-mass orbit is (Theorem~\ref{thm:linear}(ii)).

\paragraph{Proof of Theorem~\ref{thm:mass}, part (iii).} Each excluded value in Table~\ref{tab:massfull} is the terminal point of a connection from the equal-mass orbit: along the $m_3$ axis, or along the $m_2$ axis followed by the exchange of bodies 2 and 3 proved at the seed, for the ends of $I$, and along a chain of segments inside the closed square of the excluded radius for $r$. Beyond the certified set the verifier continues the family along the connection on further cells, with existence and local uniqueness for the short arc, or encloses it on a projected arc, and proves one of the following witnesses. Let $u_0,u_1,u_2$ be the multipliers of the short arc in the upper half-plane, in order of decreasing real part, and $p$ the number of short arcs per period.
\begin{itemize}
\item C0, C1, C2: $\operatorname{Im}(u_j^p)$, $j=0,1,2$, has strict opposite signs at the seed and at the terminal point, so a powered multiplier becomes real and the full reduced return has a double multiplier at $+1$ or $-1$.
\item C3, C4, C5: $\operatorname{Re}(u_j^p)-\operatorname{Re}(u_k^p)$, $(j,k)=(0,1),(0,2),(1,2)$, has strict opposite signs, so two multipliers of the full return agree up to conjugation and two pairs coincide.
\item E: a multiplier lies outside the unit circle at the terminal point, by the sector inequality on a circle $|z|=\varrho>1$ or, on reversible orbits, by a strict sign of the cubic $f$ of Methods~\ref{sec:m-mass} just beyond $c=1$ or $c=-1$, which forces a real root with $|c|>1$.
\item D: the reversible cubic has negative discriminant, so four multipliers leave the unit circle.
\item R: a determinant on the odd subspace of the reverser changes sign, which forces the multiplier $-1$, of even multiplicity in a real symplectic spectrum.
\item P: on a further arc the verifier encloses every solution of equations that a continuation with simple multipliers of modulus one must satisfy, and excludes such a continuation at the terminal point: by the sign of a reduced determinant, by a closing equation of constant sign, by an integral that a reversing symmetry forces to vanish, or by a closing function, monotone on the far face, that two distinct representatives of the continuation would both have to annul.
\end{itemize}
Suppose that a continuous family through the corresponding equal-mass orbit with six simple reduced multipliers of modulus one extends over a closed segment or square containing the connection. While the full reduced spectrum is simple, it avoids $1$, which has even multiplicity in a real symplectic spectrum; every reduced eigenvalue $\lambda$ of the relative return $A_{\mathrm s}$ of the short arc therefore has $\lambda^p\ne1$, and $\ker(A_{\mathrm s}^p-I)=\ker(A_{\mathrm s}-I)$ on the kernel of the transverse angular-momentum rows; every infinitesimal periodic solution of the full period in the section is one of the short arc, and it vanishes because the short shooting differential is nonsingular. On orbits with a reversing symmetry, simplicity gives $f(1)\ne0$ for the cubic $f$ of Methods~\ref{sec:m-mass}, and the determinant test at $c=1$ makes the odd initial columns injective, with the same conclusion. This gives local uniqueness among all periodic solutions of the full period, so the set of points of the connection at which the assumed family agrees with the computed one is open; it is closed by continuity and contains the seed, so the two families agree along the part of the connection on which the family is computed. For the witnesses C0 to C5, E, D and R this is the whole connection, and the assumed family carries the witness, which contradicts simplicity or modulus one at some point of the connection. For P the computed family reaches the entrance of the projected arc; beyond it the assumed family satisfies the enclosed equations, which exclude it at the terminal point. For a connection carried by the exchange, the exchange maps the assumed family to a family through the same equal-mass orbit, to which the argument applies. The excluded value of $r$ applies to the closed square because the connection lies in it. The certified reach is at least \MassBracketPct{} percent of the excluded one at all \MassBracketCount{} bracketed reaches.

\paragraph{Proof of Proposition~\ref{prop:chor}.} The choreography is computed on half of its period, closed by the half-turn about $J$, so $p=\MassChorStarPower$. The axial replay continues its family along $m_2=1$ from the certified end of Theorem~\ref{thm:mass} to the excluded value, on an analytic chart on which the six multipliers of the half-period map $Q$ are simple, nonreal and of modulus one. Holomorphic estimates on a complex disk around the chart bound the derivatives of $u_0,u_1,u_2$; five of the six functions of part (iii) stay away from zero on the chart, and the sixth,
\[
G=\operatorname{Re}(u_1^2)-\operatorname{Re}(u_2^2)=2(\operatorname{Re}u_1-\operatorname{Re}u_2)(\operatorname{Re}u_1+\operatorname{Re}u_2),
\]
where the identity uses $|u_1|=|u_2|=1$, has strict opposite signs at the two ends and a derivative of constant sign. It therefore has exactly one zero $m_3^*$, which the mean-value theorem at further verified points encloses. The cover of the triangle of mass ratios described below encloses the same zero in a second computation, and the bounds of Proposition~\ref{prop:chor} are the intersection of the two enclosures. At $m_3^*$ the second factor vanishes, $u_1=-\bar u_2$, so $u_1^2=\bar u_2^{\,2}$: two pairs of reduced multipliers of $Q^2$ coincide on the unit circle while those of $Q$ remain apart. Since the six multipliers of $Q$ are simple on the whole chart, $Q$ is diagonalisable there and so is $Q^2$; at $m_3^*$ its two double multipliers are therefore semisimple, and on the part of the chart beyond $m_3^*$, where $G\neq0$ and the other five functions stay away from zero, the six multipliers of $Q^2$ are again simple and of modulus one.

For the square, the corner replay enlarges the cover of Theorem~\ref{thm:mass} by one tick, to radius $(N+1)2^{-40}$ with $N$ the certified number of ticks, and proves six simple multipliers of modulus one on every enlarged cell except a small rectangle around the corner $(a,b)=(r^*,-r^*)$. On this rectangle the real parts of $u_0,u_1,u_2$ and the sums $\operatorname{Re}(u_0+u_1)$ and $\operatorname{Re}(u_0+u_2)$ stay away from zero, and the function $\operatorname{Re}(u_1+u_2)$, the second factor of $G$, decreases strictly in both outward directions, so on the square of radius $\rho$ about $a=b=0$ its minimum over the rectangle lies at the corner $(\rho,-\rho)$; it is positive there for $\rho<r^*$ and vanishes for $\rho=r^*$, which locates the first collision on the diagonal $a=-b$. The integer interval re-integration of the trajectory and of its twelve-dimensional derivative at the two ends of the last tick, interpolated with the derivative bounds of the corner replay, gives the enclosure of $r^*$ in Proposition~\ref{prop:chor}. The corner $(1-r^*,1+r^*)$ follows from $(1+r^*,1-r^*)$ by the exchange of bodies 2 and 3, which the verifier proves for the equal-mass choreography. The trace test of Section~\ref{sec:verification} confirms the collision independently of the angular sectors: with $V$ the twelve-dimensional derivative of the half-period map, $t_1=\tr V-2$, $t_3=\tr V^3-2$ and $z_j=u_j+u_j^{-1}$,
\[
t_1^3-t_3-3t_1=3(z_0+z_1)(z_0+z_2)(z_1+z_2),
\]
and $10^9$ times this quantity lies in $[\MassTraceQInLo,\MassTraceQInHi]$ at the last certified tick of the diagonal and in $[\MassTraceQOutLo,\MassTraceQOutHi]$ at the next; a zero of a factor $z_j+z_k$ makes two squared multipliers coincide.

The same collision is the first one when all three masses vary. A further cover of the triangle $m_3\le m_1\le m_2$ of mass ratios, together with the two transpositions of bodies that the verifier proves for the equal-mass choreography, shows that the family of the choreography extends, with six simple reduced multipliers of modulus one, to every mass triple with $m_{\max}/m_{\min}<1/m_3^*$, and that on the set $m_{\max}/m_{\min}=1/m_3^*$ the collision occurs where two masses are equal and the third is lighter. Here $\MassChorKLo<1/m_3^*<\MassChorKHi$. Equivalently, with $\delta^*=(1-m_3^*)/(1+m_3^*)$, about \MassChorDeltaPct{} percent, the family of the choreography is linearly stable at every mass triple whose masses differ from a common value by less than the fraction $\delta^*$, and the collision at $(1+\delta^*,1+\delta^*,1-\delta^*)$, a rescaling of $(1,1,m_3^*)$, shows that $\delta^*$ is sharp.

{\footnotesize
\setlength{\tabcolsep}{4pt}
\begin{longtable}{@{}rrrrrrrc@{}}
\caption{\textbf{Certified and excluded reaches of Theorem~\ref{thm:mass}.} $r$: certified radius of the square $|m_2-1|,|m_3-1|\le r$, and the excluded radius. $m_3$ low and high: the certified interval $I$ with $m_1=m_2=1$, between the excluded values. Certified values are rounded inward and excluded values outward, to nine decimals; the exact values are integer multiples of $2^{-40}$. Witness: the type of the certified obstruction for the square, the decreasing and the increasing direction (part (iii) of the proof above). The choreography is in bold.}\label{tab:massfull}\\
\toprule
Entry & $r$ & $r$ excl. & $m_3$ low excl. & $m_3$ low & $m_3$ high & $m_3$ high excl. & Witness \\
\midrule
\endfirsthead
\multicolumn{8}{@{}l}{\small Table~\thetable{} (continued)}\\
\toprule
Entry & $r$ & $r$ excl. & $m_3$ low excl. & $m_3$ low & $m_3$ high & $m_3$ high excl. & Witness \\
\midrule
\endhead
\bottomrule
\endfoot
6 & $0.000613950$ & $0.000613955$ & $0.998389870$ & $0.998389883$ & $1.004519663$ & $1.004519700$ & C2 / C2 / C0 \\
7 & $0.015733527$ & $0.015733654$ & $0.969327448$ & $0.969327694$ & $1.032609331$ & $1.032609593$ & C3 / C3 / C3 \\
8 & $0.000361678$ & $0.000361682$ & $0.998212918$ & $0.998212920$ & $1.000567205$ & $1.000567211$ & C1 / C4 / C1 \\
9 & $0.020390188$ & $0.020390353$ & $0.816671599$ & $0.816675100$ & $1.036698016$ & $1.036698310$ & C1 / C0 / C1 \\
10 & $0.009136000$ & $0.009137120$ & $0.990638291$ & $0.990640000$ & $1.009777200$ & $1.009777421$ & E / E / E \\
1 & $0.000388623$ & $0.000388627$ & $0.998800989$ & $0.998801000$ & $1.000574127$ & $1.000574133$ & C3 / C3 / C3 \\
11 & $0.005560400$ & $0.005561050$ & $0.980782399$ & $0.980786000$ & $1.005669700$ & $1.005670401$ & C5 / P / C5 \\
12 & $0.004136600$ & $0.004137133$ & $0.993271656$ & $0.993272500$ & $1.008486500$ & $1.008487416$ & E / E / E \\
13 & $0.006742321$ & $0.006742376$ & $0.986731631$ & $0.986731738$ & $1.033153659$ & $1.033153925$ & C5 / C5 / C0 \\
14 & $0.000102489$ & $0.000102534$ & $0.999538718$ & $0.999538723$ & $1.000201851$ & $1.000201854$ & E / C4 / E \\
15 & $0.029780887$ & $0.029780888$ & $0.944014999$ & $0.944030000$ & $1.071350000$ & $1.071370001$ & C5 / P / P \\
16 & $0.036525127$ & $0.036525128$ & $0.963434749$ & $0.963435000$ & $1.063106000$ & $1.063106106$ & E / E / D \\
2 & $0.000583992$ & $0.000583998$ & $0.997914756$ & $0.997914774$ & $1.000858960$ & $1.000858968$ & C3 / C3 / C3 \\
\textbf{5} & $0.001130178$ & $0.001130179$ & $0.998156959$ & $0.998156980$ & $1.002363100$ & $1.002363391$ & C5 / C5 / P \\
17 & $0.006379401$ & $0.006379453$ & $0.981001193$ & $0.981001346$ & $1.029717050$ & $1.029717551$ & C5 / C5 / E \\
18 & $0.022296531$ & $0.022296532$ & $0.959049479$ & $0.959049600$ & $1.048802000$ & $1.048802121$ & C5 / C5 / C5 \\
19 & $0.077547928$ & $0.077547929$ & $0.888379449$ & $0.888379660$ & $1.100876382$ & $1.100876421$ & C3 / C3 / C3 \\
20 & $0.006312049$ & $0.006312100$ & $0.741037499$ & $0.741041000$ & $1.017984673$ & $1.017984818$ & C4 / C4 / C4 \\
21 & $0.000125900$ & $0.000125986$ & $0.961330799$ & $0.961332000$ & $1.000188867$ & $1.000188870$ & D / R / D \\
22 & $0.001474349$ & $0.001474361$ & $0.997619397$ & $0.997619417$ & $1.011329795$ & $1.011329887$ & C1 / C1 / C1 \\
23 & $0.026852291$ & $0.026852292$ & $0.960436879$ & $0.960437000$ & $1.050382500$ & $1.050382621$ & C1 / C1 / C5 \\
24 & $0.000572205$ & $0.000572210$ & $0.998864376$ & $0.998864386$ & $1.001377073$ & $1.001377085$ & C3 / C3 / C4 \\
3 & $0.000984145$ & $0.000984154$ & $0.997645326$ & $0.997645346$ & $1.001488135$ & $1.001488148$ & C4 / C4 / C4 \\
4 & $0.000888365$ & $0.000888377$ & $0.996839707$ & $0.996839733$ & $1.001306850$ & $1.001306862$ & C5 / C5 / C5 \\
25 & $0.000468190$ & $0.000468651$ & $0.999297488$ & $0.999298160$ & $1.002007350$ & $1.002007751$ & P / P / D \\
26 & $0.020958285$ & $0.020958454$ & $0.965418999$ & $0.965422500$ & $1.064955000$ & $1.064959001$ & C1 / P / P \\
27 & $0.000813960$ & $0.000814741$ & $0.999027499$ & $0.999028255$ & $1.001220760$ & $1.001221561$ & P / P / P \\
28 & $0.040095169$ & $0.040095170$ & $0.907701396$ & $0.907707200$ & $1.083765800$ & $1.083766151$ & D / E / D \\
29 & $0.015852388$ & $0.015852516$ & $0.861769199$ & $0.861772700$ & $1.024053942$ & $1.024054135$ & C1 / C4 / C1 \\
30 & $0.003006500$ & $0.003006971$ & $0.996323537$ & $0.996324000$ & $1.003997400$ & $1.003997863$ & E / E / E \\
31 & $0.015693731$ & $0.015693858$ & $0.936885451$ & $0.936885957$ & $1.037934229$ & $1.037934533$ & C1 / C1 / C1 \\
32 & $0.006694633$ & $0.006694687$ & $0.954715849$ & $0.954716450$ & $1.013453925$ & $1.013454034$ & C5 / E / C5 \\
33 & $0.006866988$ & $0.006867044$ & $0.984944832$ & $0.984944953$ & $1.012617870$ & $1.012617972$ & C0 / C0 / C0 \\
34 & $0.007078573$ & $0.007078631$ & $0.980682069$ & $0.980682900$ & $1.018037500$ & $1.018038401$ & C5 / P / C5 \\
35 & $0.003761100$ & $0.003761580$ & $0.990511523$ & $0.990512400$ & $1.068030000$ & $1.068033467$ & E / E / D \\
36 & $0.003644545$ & $0.003644576$ & $0.994536064$ & $0.994536109$ & $1.051252351$ & $1.051252571$ & C5 / C5 / C4 \\
37 & $0.002539250$ & $0.002539570$ & $0.901780954$ & $0.901784000$ & $1.002587700$ & $1.002588023$ & E / D / E \\
38 & $0.010998700$ & $0.010999795$ & $0.908768974$ & $0.908769050$ & $1.077124000$ & $1.077129198$ & E / E / E \\
39 & $0.007268900$ & $0.007272833$ & $0.911939999$ & $0.911942000$ & $1.014131000$ & $1.014131701$ & D / R / D \\
40 & $0.050193832$ & $0.050193833$ & $0.907604999$ & $0.907605400$ & $1.247031620$ & $1.247033001$ & C3 / C3 / P \\
41 & $0.011858724$ & $0.011858820$ & $0.840349099$ & $0.840352600$ & $1.036374960$ & $1.036375252$ & C3 / C4 / C3 \\
42 & $0.002494000$ & $0.002494327$ & $0.956799291$ & $0.956802000$ & $1.006573000$ & $1.006573717$ & E / D / E \\
43 & $0.001031154$ & $0.001031164$ & $0.998915399$ & $0.998915409$ & $1.005606273$ & $1.005606319$ & C0 / C0 / C4 \\
47 & $0.005854380$ & $0.005854682$ & $0.992638762$ & $0.992638808$ & $1.930000000$ & none & E / E / none \\
44 & $0.083980365$ & $0.083980366$ & $0.829908479$ & $0.829908600$ & $1.171258400$ & $1.171258521$ & C4 / C4 / C4 \\
48 & $0.000649800$ & $0.000650246$ & $0.998274899$ & $0.998275500$ & $1.014014300$ & $1.014015101$ & P / P / C2 \\
45 & $0.001963800$ & $0.001964191$ & $0.997963517$ & $0.997963900$ & $1.002005900$ & $1.002006278$ & E / E / E \\
46 & $0.006485900$ & $0.006486472$ & $0.941182611$ & $0.941185000$ & $1.013802500$ & $1.013803737$ & E / D / E \\

\end{longtable}
}

{\footnotesize
\begin{longtable}{@{}rlrrrl@{}}
\caption{\textbf{First collisions along the third mass.} For \MassAxisDirs{} directions on \MassAxisEntries{} orbits, with $m_1=m_2=1$: the interval enclosing the first value of $m_3$ at which two reduced multipliers meet, the number $p$ of short arcs per period, and the contact: a pair of multipliers reaches $+1$ or $-1$, or two powered short multipliers become equal ($u_j^p=u_k^p$) or conjugate ($u_j^p=\bar u_k^{\,p}$), modes numbered by decreasing real part. Up to the enclosed value the family has simple multipliers of modulus one; the short multipliers stay simple and of modulus one across the collision. The enclosures are those of the 128-bit directed MPFR recomputation by the rebuilt verifier, rounded outward to eighteen decimals; each lies inside the enclosure of the earlier computation.}\label{tab:massaxis}\\
\toprule
Entry & Direction & \multicolumn{2}{c}{First collision in $m_3$} & $p$ & Contact \\
\midrule
\endfirsthead
\multicolumn{6}{@{}l}{\small Table~\thetable{} (continued)}\\
\toprule
Entry & Direction & \multicolumn{2}{c}{First collision in $m_3$} & $p$ & Contact \\
\midrule
\endhead
\bottomrule
\endfoot
6 & down & $0.998389876471612627$ & $0.998389876471612628$ & 4 & at $-1$ \\
6 & up & $1.004519681426747161$ & $1.004519681426747162$ & 4 & at $+1$ \\
7 & down & $0.969327571293994726$ & $0.969327571293994727$ & 9 & $u_0^p=u_1^p$ \\
7 & up & $1.032609461663207166$ & $1.032609461663207167$ & 9 & $u_0^p=u_1^p$ \\
8 & down & $0.998212918974154162$ & $0.998212918974154164$ & 2 & $u_0^p=\bar u_2^p$ \\
8 & up & $1.000567207923232153$ & $1.000567207923232154$ & 2 & at $-1$ \\
9 & down & $0.816673630427679692$ & $0.816673630427679954$ & 9 & at $+1$ \\
9 & up & $1.036698162844083227$ & $1.036698162844083228$ & 9 & at $-1$ \\
1 & down & $0.998800994589775440$ & $0.998800994589775441$ & 19 & $u_0^p=u_1^p$ \\
1 & up & $1.000574130036064645$ & $1.000574130036064646$ & 19 & $u_0^p=u_1^p$ \\
11 & up & $1.005670048846898204$ & $1.005670048846899800$ & 2 & $u_1^p=\bar u_2^p$ \\
13 & down & $0.986731684415632024$ & $0.986731684415632025$ & 10 & $u_1^p=\bar u_2^p$ \\
13 & up & $1.033153792264871879$ & $1.033153792264871880$ & 10 & at $-1$ \\
14 & down & $0.999538720552804697$ & $0.999538720552804701$ & 3 & $u_0^p=u_2^p$ \\
2 & down & $0.997914764675808552$ & $0.997914764675808553$ & 17 & $u_0^p=u_1^p$ \\
2 & up & $1.000858963900027102$ & $1.000858963900027123$ & 17 & $u_0^p=u_1^p$ \\
\textbf{5} & down & $0.998156970629711670$ & $0.998156970629711696$ & 2 & $u_1^p=\bar u_2^p$ \\
17 & down & $0.981001269435416155$ & $0.981001269435416159$ & 11 & $u_1^p=\bar u_2^p$ \\
18 & down & $0.959049560777851398$ & $0.959049560777851399$ & 7 & $u_1^p=\bar u_2^p$ \\
18 & up & $1.048802005013791283$ & $1.048802005013791284$ & 7 & $u_1^p=\bar u_2^p$ \\
19 & down & $0.888379568705307370$ & $0.888379568705456187$ & 5 & $u_0^p=u_1^p$ \\
19 & up & $1.100876398672317490$ & $1.100876398672319930$ & 5 & $u_0^p=u_1^p$ \\
20 & down & $0.741039526637397831$ & $0.741039526637398202$ & 7 & $u_0^p=u_2^p$ \\
20 & up & $1.017984745659220946$ & $1.017984745659220949$ & 7 & $u_0^p=u_2^p$ \\
22 & down & $0.997619406576102423$ & $0.997619406576102424$ & 3 & at $-1$ \\
22 & up & $1.011329840982085297$ & $1.011329840982085299$ & 3 & at $-1$ \\
23 & down & $0.960436962170256388$ & $0.960436962170256389$ & 9 & at $+1$ \\
23 & up & $1.050382511873577305$ & $1.050382511873577309$ & 9 & $u_1^p=\bar u_2^p$ \\
24 & down & $0.998864380718788382$ & $0.998864380718788384$ & 18 & $u_0^p=\bar u_1^p$ \\
24 & up & $1.001377079370805813$ & $1.001377079370805814$ & 18 & $u_0^p=u_2^p$ \\
3 & down & $0.997645336410821940$ & $0.997645336410821941$ & 13 & $u_0^p=\bar u_2^p$ \\
3 & up & $1.001488141200414731$ & $1.001488141200414732$ & 13 & $u_0^p=\bar u_2^p$ \\
4 & down & $0.996839719778611296$ & $0.996839719778611297$ & 15 & $u_1^p=u_2^p$ \\
4 & up & $1.001306856087520601$ & $1.001306856087520602$ & 15 & $u_1^p=u_2^p$ \\
29 & down & $0.861771164742526142$ & $0.861771164742526152$ & 8 & $u_0^p=\bar u_2^p$ \\
29 & up & $1.024054038406690390$ & $1.024054038406690391$ & 8 & at $+1$ \\
31 & down & $0.936885704414403212$ & $0.936885704414403213$ & 7 & at $+1$ \\
31 & up & $1.037934381199069097$ & $1.037934381199069099$ & 7 & at $+1$ \\
32 & up & $1.013453979577340950$ & $1.013453979577340951$ & 4 & $u_1^p=\bar u_2^p$ \\
33 & down & $0.984944892711622955$ & $0.984944892711622956$ & 5 & at $+1$ \\
33 & up & $1.012617921345380416$ & $1.012617921345380417$ & 5 & at $+1$ \\
34 & up & $1.018037910834464066$ & $1.018037910834464068$ & 2 & $u_1^p=\bar u_2^p$ \\
36 & down & $0.994536086506378655$ & $0.994536086506390941$ & 2 & $u_1^p=\bar u_2^p$ \\
36 & up & $1.051252356519362851$ & $1.051252356529677489$ & 2 & $u_0^p=\bar u_2^p$ \\
40 & down & $0.907605272386794592$ & $0.907605272386794688$ & 4 & $u_0^p=\bar u_1^p$ \\
41 & down & $0.840351139629188763$ & $0.840351139629189089$ & 4 & $u_0^p=u_2^p$ \\
41 & up & $1.036375106151754129$ & $1.036375106151754143$ & 4 & $u_0^p=\bar u_1^p$ \\
43 & down & $0.998915403811287628$ & $0.998915403811287630$ & 5 & at $-1$ \\
43 & up & $1.005606295844076079$ & $1.005606295844077077$ & 5 & $u_0^p=\bar u_2^p$ \\
44 & down & $0.829908587380031860$ & $0.829908587380031861$ & 3 & $u_0^p=u_2^p$ \\
44 & up & $1.171258424279267847$ & $1.171258424279267849$ & 3 & $u_0^p=u_2^p$ \\
48 & up & $1.014014697714833247$ & $1.014014697714833249$ & 2 & at $-1$ \\

\end{longtable}
}

\section{Prior work and literature search}\label{sec:si-search}

\paragraph{Planar periodic orbits.}
Computer-assisted proofs established the existence of choreographies~\cite{kapela2003existence} and the linear stability of the planar figure eight at zero angular momentum~\cite{kapela2007computer}. Roberts used symmetry reduction to study its linear stability~\cite{roberts2007linear}. The planar KAM proof of Kapela and Sim\'o~\cite{kapela2017rigorous} uses a four-dimensional return map, two-dimensional invariant tori and a $2\times2$ twist matrix. Nauenberg numerically followed a family from the figure eight to the equilateral solution~\cite{nauenberg2007continuity}. Hristov, Hristova and Tanikawa identified further planar candidates for KAM stability~\cite{hristov2026extensive}.

\paragraph{Spatial existence and stability.}
Chenciner and F\'ejoz constructed the spatial $P_{12}$ family near the equilateral solution and studied relative periodic orbits~\cite{chenciner2008flow,chenciner2009unchained}. Calleja et al. proved that this family reaches the figure eight~\cite{calleja2026lagrange}. Other existence results include a branch of spatial choreographies in rotating frames~\cite{arioli2006new}, computer-assisted proofs announced by Yu~\cite{yu2026existence} and collision-free relative choreographies obtained by a mountain pass argument~\cite{sakaguchi2026existence}.

Numerical studies cover spatial periodic orbits~\cite{markellos1980three,perdios1988stability}, rotating eights~\cite{chenciner2005rotating}, the Li--Liao catalogue~\cite{li2026discovery}, asymmetric unequal-mass solutions~\cite{ozgen2026linearly} and inclined co-orbital motions with a dominant mass~\cite{prieur2026marchal}. Ouyang and Yan proved instability of spatial isosceles orbits in $\R^{12}$ and linear stability for certain parameters in a symmetric invariant subspace~\cite{ouyang2017variational}. The conditional result of Be\v{s}evi\'c~\cite{besevic2026local} takes the numerical enclosures as hypotheses. Sections~\ref{sec:results} and~\ref{sec:kam-results} explain how we establish the required bounds for the orbits considered here.

\paragraph{Unequal masses.}
Numerical continuation has traced spatial families and their stable mass ratios~\cite{papadakis1992basic,perdios1992mass}, mapped the narrow stability region of the figure eight~\cite{simo2002dynamical,galan2002stability} and followed it to the restricted problem~\cite{doedel2003computation}. Later studies continued a planar orbit to thousands of unequal-mass solutions~\cite{li2021one} and explored spatial solutions by varying $m_3$ with $m_1=m_2=1$~\cite{li2026discovery,ozgen2026linearly}. Meyer and Schmidt proved continuation from nondegenerate restricted solutions for small third mass~\cite{meyer2000restricted}. Validated calculations in the restricted problem cover planar branches and their linear stability~\cite{arioli2004branches} and spatial halo branches~\cite{walawska2019validated}. The domains of Theorem~\ref{thm:mass} lie in the full problem with three positive masses.

\paragraph{KAM theory and reduction.}
Our argument draws on classical KAM theory~\cite{kolmogorov1954preservation,arnold1963proof,arnold1963small,moser1962invariant}, Whitney regularity~\cite{poschel1982integrability}, Shang's estimates for symplectic maps~\cite{shang1996note,shang2000note} and Birkhoff normal forms~\cite{siegel1971lectures}. The geometric setting is symplectic reduction~\cite{marsden1974reduction} and the local theory of relative periodic orbits~\cite{wulff2002hamiltonian}. Earlier spatial KAM results include nearly circular coplanar motions with two small masses~\cite{fejoz2004demonstration,chierchia2011planetary} and the hierarchical lunar regime~\cite{zhao2014quasi}. Theorem~\ref{thm:kam} concerns invariant tori accumulating on individual equal-mass periodic orbits.

\paragraph{Scope of the search.}
Through 18 December 2026 we searched for proofs of linear or KAM stability of spatial equal-mass orbits using combinations of \emph{three-body}, \emph{spatial}, \emph{equal mass}, \emph{choreography}, \emph{linear stability}, \emph{KAM}, \emph{rigorous} and \emph{computer-assisted}. We consulted arXiv listings and its API, journal sites, cited references, Crossref, zbMATH, the Zenodo records API, GitHub repositories and public issue trackers. A second search through 19 December 2026 covered validated and numerical continuation in the masses and mass-dependent stability catalogues. The search log records the queries and the scope of the closest results.

\end{document}